\documentclass[reqno]{amsart}
\usepackage[margin=1in]{geometry}
\usepackage{microtype}
\usepackage{tocvsec2}
\usepackage{amssymb,mathtools}
\usepackage[shortlabels]{enumitem}
\usepackage{tikz-cd}
\usetikzlibrary{decorations.markings}
\usepackage[hidelinks]{hyperref}
\newtheorem{introtheorem}{Theorem}

\newtheorem{theorem}{Theorem}[section]
\newtheorem{proposition}[theorem]{Proposition}
\newtheorem{lemma}[theorem]{Lemma}
\newtheorem{corollary}[theorem]{Corollary}
\theoremstyle{definition}
\newtheorem{definition}[theorem]{Definition}
\newtheorem{example}[theorem]{Example}
\theoremstyle{remark}
\newtheorem{remark}[theorem]{Remark}

\begin{document}

\title{Lefschetz modules over noncommutative algebras}

\author{Yassine Ait Mohamed}
\address{D\'epartement de math\'ematiques, Universit\'e de Sherbrooke, 2500 boulevard de l'Universit\'e, Sherbrooke, QC, J1K 2R1, Canada}
\email{yassine.ait.mohamed@usherbrooke.ca}

\author{Asmae El-Baz}
\address{D\'epartement de math\'ematiques et de statistique, Universit\'e Laval, Qu\'ebec, QC, G1V 0A6, Canada}
\email{aselb@ulaval.ca}

\subjclass[2020]{Primary 14C30, 16W50; Secondary 05E14, 16S35, 16S36, 16W22, 17B10, 20F55}
\keywords{Lefschetz module, hard Lefschetz theorem, Hodge--Riemann relations, skew group algebra, Zhang twist, dual reflection group}

\begin{abstract}
We extend the decomposition theorem of Amini, Huh and Larson for Lefschetz modules to noncommutative algebras. For a graded algebra with an anti-involution which acts on a Lefschetz module, preserves the perverse filtration and commutes with a relative Lefschetz element, we prove that every indecomposable summand is a Lefschetz module with a unique invariant form, and that its endomorphism algebra is the real numbers, the complex numbers or the quaternions. For a finite group of symmetries, we prove an equivariant decomposition theorem and develop a Clifford theory in which the obstruction to extending a summand to its stabilizer is a cohomology class represented by isometries. We show that Zhang twists preserve the K\"ahler package and the decomposition package in a twisted form, and we establish these twisted packages for truncated quantum affine spaces with positive coboundary parameters, which are covariant rings of abelian dual reflection groups. Finally, we show that on the coinvariant algebra of a finite Coxeter group, the Demazure operator of a simple reflection induces a positive multiple of the lowering operator of the relative Lefschetz action.
\end{abstract}

\maketitle

\section{Introduction}

The hard Lefschetz theorem and the Hodge--Riemann relations describe the action of a K\"ahler class on the cohomology of a compact K\"ahler manifold, and the positivity of the intersection form on primitive classes \cite[Chapter 3]{Huy05}. For a morphism of projective varieties, the decomposition theorem refines these statements to a relative version, in which the cohomology of the source splits into pieces governed by the geometry of the target. Over the last thirty years, the same package of properties has been established for rings attached to objects without an underlying space, such as convex polytopes, Coxeter groups through Soergel bimodules \cite{EW14}, and matroids, and it has led to the solution of long-standing combinatorial conjectures. We refer to \cite[Example 1.1]{AHL} for these examples.

Amini, Huh and Larson recently isolated the algebraic structure behind these results \cite{AHL}. Let $A$ be a finite-dimensional commutative graded $\mathbb{R}$-algebra, let $K_A$ be a nonempty open convex cone in $A^1$, and let $M$ be a finite-dimensional graded $A$-module with an $A$-invariant symmetric bilinear form $Q$. The pair $(M,Q)$ is a Lefschetz module of degree $d$ over $(A,K_A)$ if it satisfies Poincar\'e duality in degree $d$, the hard Lefschetz property and the Hodge--Riemann relations for every element of $K_A$. Let $B$ be a subalgebra of $A$ generated by elements of the closure of $K_A$, and let $K_B$ be the interior in $B^1$ of the intersection of $B^1$ with the closure of $K_A$. The module $M$ carries a canonical filtration $P_0\subseteq P_1\subseteq\cdots\subseteq P_{2d}=M$ by graded $B$-submodules, called the perverse filtration, with associated graded $\mathrm{Gr}$. The main theorems of \cite{AHL} state that every indecomposable graded $B$-module summand of $M$ is, up to a shift, a Lefschetz module over $(B,K_B)$ with a unique invariant form, that its endomorphism algebra is $\mathbb{R}$, $\mathbb{C}$ or $\mathbb{H}$, and that $\mathrm{Gr}$ satisfies a relative hard Lefschetz theorem and relative Hodge--Riemann relations with respect to the cone $K_{A/B}=K_A+B^1$. This decomposition package recovers the top-heavy conjecture for matroids, the unimodality of local $h$-vectors and the Hodge theory of the decomposition theorem for complex projective varieties \cite[Section 3]{AHL}.

The theory of \cite{AHL} is commutative, and for a precise reason. If an algebra $C$ acts on $M$ and $Q(cx,y)=Q(x,cy)$ for all $c\in C$, then $Q(x,aby)=Q(bax,y)=Q(x,bay)$ for all $a,b\in C$, and Poincar\'e duality forces $ab$ and $ba$ to act in the same way. On the other hand, the natural symmetries of a Lefschetz module are not commutative. A finite group of symmetries, such as the automorphism group of a matroid or a group acting on a projective variety, makes $M$ a module over a skew group algebra. Zhang twists \cite{Zha96} turn commutative graded algebras into noncommutative ones with the same category of graded modules, and they produce skew polynomial rings and their quotients. The covariant rings of dual reflection groups \cite{KKZ17} are noncommutative Frobenius algebras which play the role of coinvariant algebras in noncommutative invariant theory. Finally, the Demazure operators of Bernstein, Gelfand and Gelfand \cite{BGG73} and of Demazure \cite{Dem74} are twisted derivations of the cohomology of a flag variety, and together with multiplications they generate the nil Hecke ring of Kostant and Kumar \cite{KK86}. These examples raise three questions.
\begin{enumerate}[label=(Q\arabic*)]
\item Which noncommutative algebras of operators on $M$ admit a decomposition package, and which invariance of $Q$ replaces the invariance under $A$?
\item A Zhang twist preserves graded modules but changes the powers of an element. Do the K\"ahler package and the decomposition package survive this change?
\item Which operators of nonzero degree are compatible with the perverse filtration, and which operator lowers the relative Lefschetz action in the examples?
\end{enumerate}
The goal of this paper is to answer these questions.

For the first question, the invariance of $Q$ must be taken with respect to an anti-involution. Let $C$ be a graded $\mathbb{R}$-algebra with a graded anti-involution $\theta$, that is, a degree-preserving linear map with $\theta(ab)=\theta(b)\theta(a)$ and $\theta^2=\mathrm{id}$. A bilinear form $R$ on a $C$-module is $\theta$-invariant if $R(cx,y)=R(x,\theta(c)y)$ for all $c\in C$. Suppose that $C$ acts on $M$ with $C^pM^i\subseteq M^{i+p}$, and that this action restricts to the action of $B$ along a homomorphism of graded algebras $B\to C$. We consider the following conditions.
\begin{enumerate}[label=(A\arabic*)]
\item The form $Q$ is $\theta$-invariant.
\item $\theta$ fixes the image of $B$ in $C$.
\item $cP_j\subseteq P_j$ for all $c\in C$ and all $j$.
\item There is $\eta\in K_{A/B}$ such that $c\,\eta x=\eta\,cx$ for all $c\in C$ and $x\in M$.
\end{enumerate}
Under (A3), the associated graded $\mathrm{Gr}$ is a graded $C$-module.

\begin{introtheorem}\label{YAMintroA}
Assume (A1)--(A4). Then $M$ and $\mathrm{Gr}$ are isomorphic as graded $C$-modules. Every indecomposable graded $C$-module summand $L$ of $M$ is, up to a shift, a Lefschetz module over $(B,K_B)$ for a $\theta$-invariant symmetric form, and this form is unique up to a nonzero scalar among the $\theta$-invariant symmetric forms on $L$ which satisfy the degree orthogonality relations. Moreover, $\mathrm{Hom}_C(L,L)$ is isomorphic to $\mathbb{R}$, $\mathbb{C}$ or $\mathbb{H}$.
\end{introtheorem}

For $C=B$, this is the decomposition package of \cite{AHL}. For a graded subalgebra $C$ of $A$ which contains $B$ and preserves the perverse filtration, we have $\theta=\mathrm{id}$ and (A4) is automatic, and we recover the conclusions of \cite[Theorem 1.12]{AHL} with respect to the cone $K_B$. Condition (A3) is necessary for the conclusions of Theorem \ref{YAMintroA}. Condition (A4) is not, but we show by an example that the conclusions can fail when it is dropped. The proof follows the semisimplicity argument of \cite[Section 6]{AHL}. The new points are the role of the anti-involution in the duality of graded modules, and a form of the splitting argument of Deligne \cite{Del94} which is linear over $C$, where (A4) enters.

The main example is a finite group of symmetries. Let $G$ be a finite group acting on $A$ by graded algebra automorphisms and on $M$ by graded linear automorphisms, such that $g(ax)=g(a)g(x)$, $Q(gx,gy)=Q(x,y)$, $g(K_A)=K_A$ and $g(B)=B$ for all $g\in G$. Then $M$ is a graded module over the skew group algebra $B\rtimes G$, and $\theta(bg)=g^{-1}(b)g^{-1}$ is a graded anti-involution of $B\rtimes G$. For a graded $B$-module $N$ and $g\in G$, we write ${}^gN$ for the module $N$ on which $b\in B$ acts by $g^{-1}(b)$.

\begin{introtheorem}\label{YAMintroB}
In this situation, the following hold.
\begin{enumerate}[label=(\arabic*)]
\item The algebra $B\rtimes G$ satisfies (A1)--(A4). Hence the conclusions of Theorem \ref{YAMintroA} hold for $C=B\rtimes G$, with forms which are $B$-invariant and $G$-invariant.
\item Let $N$ be an indecomposable graded $B$-module summand of $M$ with $\mathrm{Hom}_B(N,N)=\mathbb{R}$, and let $H$ be the group of the elements $h\in G$ with ${}^hN\simeq N$. The isomorphisms ${}^hN\to N$ can be chosen to be isometries of the invariant form of $N$, and they define a class $c$ in $H^2(H,\{\pm1\})$. The module $N$ extends to a graded $B\rtimes H$-module if and only if $c=1$. The indecomposable graded $B\rtimes G$-modules whose underlying $B$-module is a direct sum of modules ${}^gN$ correspond to the simple modules over the twisted group algebra $\mathbb{R}^{c^{-1}}[H]$, and this correspondence preserves endomorphism algebras.
\end{enumerate}
\end{introtheorem}

The isomorphism between $M$ and $\mathrm{Gr}$ depends on the choice of a $G$-invariant element of $K_{A/B}$. Part (2) is a Clifford theory in the sense of Dade \cite{Dad80,Dad86}, in which the Lefschetz property replaces the simplicity of the module. When $N$ extends to a graded $B\rtimes H$-module, the multiplicity spaces of $N$ in $\mathrm{Gr}$ are representations of $H$, and the relative Lefschetz maps between them are $H$-equivariant and injective up to the middle degree. This refines the unimodality of the multiplicities proved in \cite[Corollary 1.8]{AHL}. The division algebras attached to $B\rtimes G$ are not determined by those attached to $B$. For the graded M\"obius algebra of the Fano plane, three isomorphic $B$-summands fuse into a single indecomposable $B\rtimes G$-summand, and summands with endomorphism algebra $\mathbb{C}$ appear although all the endomorphism algebras over $B$ are $\mathbb{R}$. We also give an example in which the class $c$ is not trivial.

We now turn to the second question. For a graded automorphism $\tau$ of $A$, the Zhang twist $A^\tau$ is the graded vector space $A$ with the product $a\star b=a\tau^{|a|}(b)$, where $|a|$ is the degree of $a$. It is noncommutative in general, and for $\ell\in A^1$ the power $\ell^{\star e}$ is the product $\ell\,\tau(\ell)\cdots\tau^{e-1}(\ell)$ of distinct elements of $A$. A graded $A$-module $M$ becomes a graded $A^\tau$-module $M_\tau$ for the action $a\triangleright m=\tau^{-|a|-|m|}(a)m$, and this identifies the two categories of graded modules. We say that $(M',Q')$ is a $\tau$-twisted Lefschetz module if $Q'(a\triangleright x,y)=Q'(x,\tau^{|y|-|x|}(a)\triangleright y)$, Poincar\'e duality holds, and the hard Lefschetz property and the Hodge--Riemann relations hold for the twisted powers $\ell^{\star e}$ of the elements $\ell$ of the cone.

\begin{introtheorem}\label{YAMintroC}
Let $\tau$ be a graded automorphism of $A$ with $\tau(K_A)=K_A$ and $\tau(B)=B$. Then $(M_\tau,Q)$ is a $\tau$-twisted Lefschetz module of degree $d$ over $A^\tau$. Every indecomposable graded $B^\tau$-module summand of $M_\tau$ is, up to a twisted shift, a $\tau$-twisted Lefschetz module over $B^\tau$ with a form which is unique up to a nonzero scalar, and its endomorphism algebra is $\mathbb{R}$, $\mathbb{C}$ or $\mathbb{H}$. The perverse filtration of $M$ over $B$ is given on $M_\tau$ by the twisted powers of any element of $K_B$, and its associated graded satisfies a twisted relative hard Lefschetz theorem.
\end{introtheorem}

The decomposition of $M_\tau$ is transported from that of $M$ by an isomorphism of categories. The new point is that the Lefschetz properties survive, although the twisted powers are products of distinct elements of the cone. This rests on the mixed hard Lefschetz theorem and the mixed Hodge--Riemann relations of Cattani \cite{Cat08}. The condition $\tau(K_A)=K_A$ is sufficient for the twisted K\"ahler package, and we show that it is not necessary.

The main application concerns truncated quantum affine spaces. For integers $r_1,\ldots,r_n\geq2$ and nonzero real parameters $q_{ij}$ with $i<j$, let
\begin{align*}
A_q=\mathbb{R}\langle x_1,\ldots,x_n\rangle/\big(x_jx_i-q_{ij}x_ix_j\ (i<j),\ x_1^{r_1},\ldots,x_n^{r_n}\big).
\end{align*}
This is a Frobenius algebra of dimension $r_1\cdots r_n$, and it is the covariant ring of the dual reflection group $\mathbb{Z}/r_1\times\cdots\times\mathbb{Z}/r_n$ of the skew polynomial ring with the same parameters, in the sense of Kirkman, Kuzmanovich and Zhang \cite{KKZ17}. For $q_{ij}=1$, it is the cohomology ring of a product of projective spaces. We say that $q$ is a positive coboundary if $q_{ij}>0$ and $q_{ij}q_{jl}=q_{il}$ for all $i<j<l$. This holds for every positive $q$ when $n=2$.

\begin{introtheorem}\label{YAMintroD}
Let $K$ be the cone of positive linear combinations of $x_1,\ldots,x_n$ in $A_q^1$.
\begin{enumerate}[label=(\arabic*)]
\item If $q$ is a positive coboundary, then $A_q$ is a twisted Lefschetz module over $K$, and the conclusions of Theorem \ref{YAMintroC} hold over the subalgebra generated by any subset of the variables.
\item If there are real numbers $\lambda_2,\ldots,\lambda_n\notin\{0,-1\}$ with $q_{ij}=\lambda_j$ for all $i<j$, then every linear combination of $x_1,\ldots,x_n$ with nonzero coefficients satisfies the hard Lefschetz property on $A_q$.
\end{enumerate}
\end{introtheorem}

Part (1) follows from Theorem \ref{YAMintroC}, because $A_q$ is a Zhang twist of a commutative algebra exactly when $q$ is a coboundary. Part (2) covers parameters which are not coboundaries when $n\geq3$. Its proof adjoins one variable at a time and uses the representation theory of the quantum enveloping algebra of $\mathfrak{sl}_2$. When all the $\lambda_j$ are equal to $1$, part (2) is the tensor product theorem of Harima and Watanabe \cite[Proposition 3.4]{HW07}. For the nonabelian dual reflection group of order $8$ of \cite[Example 3.7]{KKZ17}, the covariant ring is still a Zhang twist of a commutative algebra, but the twist preserves no cone over which this commutative algebra is a Lefschetz module, and the twisted Hodge--Riemann relations fail for some parameters.

For the third question, we first make the relative Lefschetz action explicit. The associated graded of the perverse filtration is bigraded, $\mathrm{Gr}=\bigoplus_{i,j}\mathrm{Gr}^{i,j}$, where $i$ is the degree in $M$ and $j$ is the index of the filtration. An element $\eta\in A^1$ induces an operator $\eta*$ of bidegree $(1,2)$ on $\mathrm{Gr}$ \cite[Section 1]{AHL}. Let $h$ be the operator acting on $\mathrm{Gr}^{\bullet,j}$ by $j-d$. For every $\eta\in K_{A/B}$, the Jacobson--Morozov argument of Looijenga and Lunts \cite[Section 1]{LL97}, applied to the relative hard Lefschetz theorem of \cite{AHL}, gives a unique operator $f_\eta$ of bidegree $(-1,-2)$ on $\mathrm{Gr}$ such that $\eta*$, $h$ and $f_\eta$ form an $\mathfrak{sl}_2$-triple. We show that this triple commutes with $B$, so that $\mathrm{Gr}$ is isomorphic, as a module over $B\otimes U(\mathfrak{sl}_2)$, to the direct sum of the primitive subspaces tensored with irreducible $\mathfrak{sl}_2$-modules. In the main example, the lowering operator $f_\eta$ is a classical operator.

\begin{introtheorem}\label{YAMintroE}
Let $M$ be the coinvariant algebra of a finite Coxeter group $W$, which is a Lefschetz module over itself for the open dominant cone by \cite{EW14}. Let $s$ be a simple reflection with Demazure operator $\partial_s$, and let $B$ be the subalgebra generated by the facet of the closed dominant cone orthogonal to the simple coroot $\alpha_s^\vee$. Then $\partial_s$ shifts the perverse filtration by $-2$, and it induces the operator $\langle\eta,\alpha_s^\vee\rangle f_\eta$ on $\mathrm{Gr}$ for every $\eta\in K_{A/B}$. The multiplications and $\partial_s$ generate a subalgebra of $\mathrm{End}_{\mathbb{R}}(M)$ isomorphic to $M[t;s,\partial_s]/(t^2)$.
\end{introtheorem}

Theorem \ref{YAMintroE} holds for every finite Coxeter group, including the noncrystallographic ones, for which no flag variety is available. For a Weyl group, it is an algebraic form of the fact that $\partial_s$ is given, up to sign, by pushforward and pullback along the $\mathbb{P}^1$-bundle from the full flag variety to a partial flag variety. We also characterize the operators which shift the perverse filtration, in terms of a twisted commutator with a single element of $K_B$. The full nil Hecke action leaves no room for a decomposition theory, since the multiplications and all the Demazure operators generate $\mathrm{End}_{\mathbb{R}}(M)$.

\subsection*{Organization of the paper}
In Section \ref{YAMnibyyu}, we recall the decomposition package of \cite{AHL}, prove the mixed K\"ahler package and fix our conventions. In Section \ref{YAMa3x9qd}, we develop the decomposition package for graded algebras with an anti-involution and prove Theorem \ref{YAMintroA}. Section \ref{YAMj4rfgy} treats finite groups of symmetries and proves Theorem \ref{YAMintroB}, with examples on the Fano plane. In Section \ref{YAMb054nz}, we prove Theorem \ref{YAMintroC}. Section \ref{YAMb9j1ic} studies truncated quantum affine spaces and covariant rings of dual reflection groups and proves Theorem \ref{YAMintroD}. Finally, Section \ref{YAMcsect0} studies the relative $\mathfrak{sl}_2$-action, the operators which shift the perverse filtration and the Demazure operators, and proves Theorem \ref{YAMintroE}.

\subsection*{Acknowledgments}
We thank the Institut des sciences mathématiques (ISM) for financial support.

\section{Background and notation}\label{YAMnibyyu}

In this section, we recall the Lefschetz modules and the decomposition package of \cite{AHL}, and we fix the notation used in the rest of the paper. We also prove the mixed form of the K\"ahler package, which is needed for Zhang twists, and we recall our conventions on Ore extensions.

\subsection{Lefschetz modules}

Throughout the paper, $A=\bigoplus_{k\geq0}A^k$ is a finite-dimensional commutative graded $\mathbb{R}$-algebra and $K_A\subseteq A^1$ is a nonempty open convex cone. All modules are finite-dimensional graded left modules, and homomorphisms preserve degrees. For a graded module $M$ and an integer $k$, the shift $M[k]$ has components $M[k]^i=M^{i+k}$. We write $|x|$ for the degree of a homogeneous element $x$, and all elements to which $|\cdot|$ is applied are tacitly assumed homogeneous.

Let $M$ be a nonnegatively graded $A$-module with a symmetric bilinear form $Q$ which is $A$-invariant, that is, $Q(ax,y)=Q(x,ay)$ for all $a\in A$. Following \cite[Section 1]{AHL}, the pair $(M,Q)$ is a \emph{Lefschetz module of degree $d$ over $(A,K_A)$} if it satisfies the following three properties, called the K\"ahler package, for every $\eta\in K_A$ and every $0\leq k\leq d/2$.
\begin{enumerate}
\item[(PD)] The form $Q\colon M^i\times M^j\to\mathbb{R}$ is nondegenerate if $i+j=d$ and zero if $i+j\neq d$.
\item[(HL)] The map $M^k\to M^{d-k}$, $x\mapsto\eta^{d-2k}x$, is an isomorphism.
\item[(HR)] The form $(x_1,x_2)\mapsto(-1)^kQ(x_1,\eta^{d-2k}x_2)$ is positive definite on the kernel of $\eta^{d-2k+1}\colon M^k\to M^{d-k+1}$.
\end{enumerate}
The second half of (PD) is called the degree orthogonality relations. The kernel in (HR) is the primitive subspace of $M^k$ with respect to $\eta$.

\subsection{The decomposition package}\label{YAMil65b4}

Let $(M,Q)$ be a Lefschetz module of degree $d$ over $(A,K_A)$, and let $B$ be an $\mathbb{R}$-subalgebra of $A$ generated by a subset of the closure of $K_A$. Let $K_B$ be the interior of $\overline{K_A}\cap B^1$ in $B^1$, and let $K_{A/B}=K_A+B^1$. Choose a decomposition into indecomposable graded $B$-modules
\begin{align}\label{YAMfj4hbi}
M\simeq\bigoplus_\alpha\bigoplus_kN_\alpha[-k]^{\oplus m(\alpha,k)},
\end{align}
where $N_\alpha=N_\alpha^0\oplus\cdots\oplus N_\alpha^{d(\alpha)}$ with $N_\alpha^0\neq0$ and $N_\alpha^{d(\alpha)}\neq0$, and $N_\alpha\not\simeq N_\beta$ for $\alpha\neq\beta$. This is \cite[(1.1)]{AHL}. By \cite[Theorems 1.2--1.5]{AHL}, the algebra $D_\alpha=\mathrm{Hom}_B(N_\alpha,N_\alpha)$ is isomorphic to $\mathbb{R}$, $\mathbb{C}$ or $\mathbb{H}$, there is a nonzero $B$-invariant symmetric form $Q_\alpha$ on $N_\alpha$ satisfying the degree orthogonality relations in degree $d(\alpha)$, which is unique up to a nonzero scalar, and there is a unique sign $\epsilon_\alpha=\pm1$ such that $(N_\alpha,\epsilon_\alpha Q_\alpha)$ is a Lefschetz module of degree $d(\alpha)$ over $(B,K_B)$.

The \emph{perverse filtration} of $M$ over $B$ is the filtration by the graded $B$-submodules
\begin{align}\label{YAMqjlvhk}
P_j=\bigoplus_{d(\alpha)+2k\leq j}N_\alpha[-k]^{\oplus m(\alpha,k)},\qquad 0\leq j\leq 2d,
\end{align}
which does not depend on the decomposition \cite[(1.3)]{AHL}. For every $\ell\in K_B$, it is given by the formula \cite[(1.2)]{AHL}
\begin{align}\label{YAMwpo2dr}
P_j\cap M^k=\sum_{c=0}^{k}\operatorname{im}\big(M^c\xrightarrow{\ell^{k-c}}M^k\big)\cap\ker\big(M^k\xrightarrow{\ell^{j-c+1-k}}M^{j-c+1}\big),
\end{align}
where the kernel of $\ell^e$ is zero by convention when $e\leq0$. The right-hand side does not depend on $\ell$ by \cite[Proposition 4.2]{AHL}. We set $P_j=0$ for $j<0$ and $P_j=M$ for $j>2d$, and we write
\begin{align*}
\mathrm{Gr}=\bigoplus_{i,j}\mathrm{Gr}^{i,j},\qquad\mathrm{Gr}^{i,j}=(P_j\cap M^i)/(P_{j-1}\cap M^i).
\end{align*}
We have $A^pP_j\subseteq P_{j+2p}$ and $bP_j\subseteq P_j$ for $b\in B$ \cite[Lemma 4.1 and Corollary 4.3]{AHL}. Hence $B$ acts on $\mathrm{Gr}$ with $B^p\mathrm{Gr}^{i,j}\subseteq\mathrm{Gr}^{i+p,j}$, and $A$ acts on $\mathrm{Gr}$ by a second action $a*x$ with $A^p*\mathrm{Gr}^{i,j}\subseteq\mathrm{Gr}^{i+p,j+2p}$. The two actions commute, since both are induced by multiplication in the commutative algebra $A$. The form $Q$ induces a nondegenerate symmetric form $\overline{Q}$ on $\mathrm{Gr}$, which pairs $\mathrm{Gr}^{i,j}$ with $\mathrm{Gr}^{d-i,2d-j}$ and is invariant for both actions \cite[Section 4.4 and Proposition 4.8]{AHL}. For $x\in P_j\cap M^i$ and $y\in P_{2d-j}\cap M^{d-i}$ with classes $[x]$ and $[y]$, it is given by $\overline{Q}([x],[y])=Q(x,y)$.

For $\ell\in K_B$ and $0\leq2i\leq j\leq2d$, the map $\ell^{j-2i}\colon\mathrm{Gr}^{i,j}\to\mathrm{Gr}^{j-i,j}$ is an isomorphism \cite[Corollary 4.4]{AHL}. The relative hard Lefschetz theorem \cite[Theorem 1.7]{AHL} states that, for $\eta\in K_{A/B}$ and $0\leq j\leq d$, the map
\begin{align*}
\mathrm{Gr}^{\bullet,j}\longrightarrow\mathrm{Gr}^{\bullet+d-j,2d-j},\qquad x\longmapsto\eta^{d-j}*x,
\end{align*}
is an isomorphism. We use the primitive subspaces of \cite[Section 1]{AHL}. For $\eta\in K_{A/B}$, $\ell\in K_B$, $0\leq j\leq d$, $i\leq j/2$ and $0\leq k\leq d$, they are
\begin{align*}
\mathrm{Prim}^{\bullet,j}_\eta&=\ker\big(\eta^{d-j+1}*\colon\mathrm{Gr}^{\bullet,j}\to\mathrm{Gr}^{\bullet+d-j+1,2d-j+2}\big),\\
\mathrm{Prim}^{\bullet,[k]}_\ell&=\ker\big(\ell^{k+1}\colon\mathrm{Gr}^{\bullet,2\bullet+k}\to\mathrm{Gr}^{\bullet+k+1,2\bullet+k}\big),\\
\mathrm{Prim}^{i,j}_{\eta,\ell}&=\mathrm{Prim}^{i,j}_\eta\cap\ker\big(\ell^{j-2i+1}\colon\mathrm{Gr}^{i,j}\to\mathrm{Gr}^{j-i+1,j}\big).
\end{align*}
By \cite[(6.2)]{AHL}, we have the decomposition
\begin{align}\label{YAMkauk7v}
\mathrm{Gr}=\bigoplus_{0\leq j\leq d}\ \bigoplus_{0\leq i\leq d-j}\eta^i*\mathrm{Prim}^{\bullet,j}_\eta.
\end{align}
The module $\mathrm{Prim}^{\bullet,j}_\eta$ with the form $\overline{Q}(x_1,\eta^{d-j}*x_2)$ is a Lefschetz module of degree $j$ over $(B,K_B)$ \cite[Corollary 1.10]{AHL}, and $\mathrm{Prim}^{\bullet,[k]}_\ell$ with the form $\overline{Q}(x_1,\ell^kx_2)$ is a Lefschetz module of degree $d-k$ over $(A,K_{A/B})$ for the action $*$ \cite[Corollary 1.11]{AHL}.

Finally, let $V_\alpha^k=\mathrm{Hom}_B(N_\alpha[-k],\mathrm{Gr}^{\bullet,d(\alpha)+2k})$. By \cite[Corollaries 1.6 and 1.8]{AHL}, evaluation gives a canonical decomposition
\begin{align}\label{YAMvwzzut}
\mathrm{Gr}^{\bullet,j}=\bigoplus_{d(\alpha)+2k=j}V_\alpha^k\otimes_{D_\alpha}N_\alpha[-k],\qquad\dim_{D_\alpha}V_\alpha^k=m(\alpha,k),
\end{align}
and for $\eta\in K_{A/B}$ and $0\leq k\leq(d-d(\alpha))/2$, the map $\varphi\mapsto\eta^{d-d(\alpha)-2k}*\varphi$ is an isomorphism from $V_\alpha^k$ to $V_\alpha^{d-d(\alpha)-k}$. In particular, the sequence $m(\alpha,k)$ is symmetric and unimodal in $k$.

\subsection{The mixed K\"ahler package}\label{YAMb0o2ra}

The powers of an element of a Zhang twist are products of distinct elements of the original algebra, so we need the K\"ahler package for such products. The mixed hard Lefschetz theorem and the mixed Hodge--Riemann relations are due to Timorin \cite{Tim98} in the linear setting and to Dinh and Nguyen \cite{DN06} for compact K\"ahler manifolds. Cattani proved them for polarized Hodge--Lefschetz modules \cite{Cat08}, and they are stated for complex Lefschetz modules in \cite[Remark 4.3]{Hu26}. For the Lefschetz modules of \cite{AHL}, they follow from the descent lemma, and we include the short argument. For $a\in A^1$, let $M_a=M/\mathrm{ann}(a)$, where $\mathrm{ann}(a)=\{x\in M:ax=0\}$, and let $Q_a$ be the form on $M_a$ induced by $(x_1,x_2)\mapsto Q(x_1,ax_2)$. The descent lemma \cite[Lemma 4.5]{AHL} states that, if $(M,Q)$ is a Lefschetz module of degree $d$ over $(A,K_A)$ and $\gamma$ lies in the closure of $K_A$, then $(M_\gamma,Q_\gamma)$ is a Lefschetz module of degree $d-1$ over $(A,K_A)$.

\begin{lemma}\label{YAMof4qkk}
Let $(M,Q)$ be a Lefschetz module of degree $d$ over $(A,K_A)$, let $0\leq k\leq d/2$, set $c=d-2k$, let $\eta_0,\eta_1,\dots,\eta_c\in K_A$ and set $E=\eta_1\cdots\eta_c$. Then
\begin{align}
&E\colon M^k\to M^{d-k}\text{ is an isomorphism,}\label{YAMbmhl01}\\
&(-1)^kQ(x,Ex)>0\text{ for every nonzero }x\in M^k\text{ with }\eta_0Ex=0.\label{YAMbmhr01}
\end{align}
\end{lemma}

\begin{proof}
We prove \eqref{YAMbmhl01} by induction on $c$, for all Lefschetz modules at once. For $c=0$ there is nothing to prove. Let $c\geq1$ and let $x\in M^k$ with $Ex=0$. Set $\gamma=\eta_c$. By the descent lemma, $(M_\gamma,Q_\gamma)$ is a Lefschetz module of degree $d-1$ over $(A,K_A)$. The class of $x$ in $M_\gamma^k$ is annihilated by $\eta_1\cdots\eta_{c-1}$, a product of $(d-1)-2k$ elements of $K_A$, so it vanishes by the induction hypothesis. Hence $\gamma x=0$. Since $k<d/2$, the map $\gamma^{d-2k}\colon M^k\to M^{d-k}$ is bijective by (HL), so $\gamma$ is injective on $M^k$ and $x=0$. By (PD), $\dim M^k=\dim M^{d-k}$, which proves \eqref{YAMbmhl01}.

For \eqref{YAMbmhr01}, let $\Omega=K_A^{c+1}$, which is convex, hence connected. For $\omega=(\eta_0,\dots,\eta_c)\in\Omega$, write $E_\omega=\eta_1\cdots\eta_c$, $R_\omega(x_1,x_2)=Q(x_1,E_\omega x_2)$ and $\Pi_\omega=\ker(\eta_0E_\omega)\cap M^k$. The form $R_\omega$ on $M^k$ is symmetric since $A$ is commutative, and it is nondegenerate by \eqref{YAMbmhl01} and (PD). If $k=0$, then $\Pi_\omega=M^0$ because $M^{d+1}=0$. If $k\geq1$, the map $\eta_0E_\omega\eta_0\colon M^{k-1}\to M^{d-k+1}$ is a product of $d-2(k-1)$ elements of $K_A$, so it is bijective by \eqref{YAMbmhl01}. Hence $\eta_0$ is injective on $M^{k-1}$ and $\Pi_\omega\cap\eta_0M^{k-1}=0$. Since $\dim\Pi_\omega\geq\dim M^k-\dim M^{d-k+1}=\dim M^k-\dim M^{k-1}$, we get
\begin{align*}
M^k=\Pi_\omega\oplus\eta_0M^{k-1}.
\end{align*}
This decomposition is orthogonal for $R_\omega$, because $Q(x,E_\omega\eta_0y)=Q(\eta_0E_\omega x,y)=0$ for $x\in\Pi_\omega$. So $R_\omega$ is nondegenerate on $\Pi_\omega$, and $\dim\Pi_\omega=\dim M^k-\dim M^{k-1}$ does not depend on $\omega$. The subspaces $\Pi_\omega$ are the kernels of a continuous family of linear maps of constant rank, so they form a continuous vector bundle over $\Omega$, on which $(-1)^kR_\omega$ is a continuous family of nondegenerate symmetric forms. Its signature is therefore constant on $\Omega$. For $\eta_0=\cdots=\eta_c$, it is positive definite by (HR), which proves \eqref{YAMbmhr01}.
\end{proof}

The proof only uses the descent lemma and the K\"ahler package. Lemma \ref{YAMof4qkk} therefore applies to the Lefschetz modules $(N_\alpha,\epsilon_\alpha Q_\alpha)$ over $(B,K_B)$ and to the Lefschetz modules $\mathrm{Prim}^{\bullet,[k]}_\ell$ over $(A,K_{A/B})$ of Subsection \ref{YAMil65b4}.

\subsection{Ore extensions}\label{YAMzkw95r}

For a ring $S$, an automorphism $\sigma$ of $S$ and a $\sigma$-derivation $\delta$ of $S$, that is, an additive map with $\delta(ab)=\delta(a)b+\sigma(a)\delta(b)$, the Ore extension $S[t;\sigma,\delta]$ is the ring which is a free left $S$-module with basis $1,t,t^2,\dots$ and in which $ta=\sigma(a)t+\delta(a)$ for $a\in S$ \cite[Chapter 2]{GW04}. We write $S[t;\sigma]$ when $\delta=0$. If $\varphi\colon S\to T$ is a ring homomorphism and $y\in T$ satisfies $y\varphi(a)=\varphi(\sigma(a))y+\varphi(\delta(a))$ for all $a\in S$, then $\sum_na_nt^n\mapsto\sum_n\varphi(a_n)y^n$ is a ring homomorphism from $S[t;\sigma,\delta]$ to $T$. We refer to this as the universal property of Ore extensions. Let $S$ be $\mathbb{Z}$-graded and let $\gamma\in\mathbb{Z}$. If $\sigma$ preserves degrees and $\delta$ raises degrees by $\gamma$, then the grading of $S$ extends uniquely to a grading of $S[t;\sigma,\delta]$ with $t$ homogeneous of degree $\gamma$ \cite[Theorem A]{AM26b}. For differential polynomial rings, this is \cite[Proposition 2.1]{AM26a}. All the Ore extensions below are graded in this way.

\section{Lefschetz modules over algebras with an anti-involution}\label{YAMa3x9qd}

In this section, we extend the decomposition package of \cite{AHL} to graded algebras with an anti-involution which act on a Lefschetz module and satisfy (A1)--(A4), and we prove Theorem \ref{YAMintroA}. We first show that the Lefschetz modules over an algebra with an anti-involution form a semisimple category. We then split the perverse filtration over the algebra and deduce the decomposition package. Finally, we discuss the conditions (A3) and (A4).

\subsection{Semisimplicity}

Throughout this subsection, $C=\bigoplus_{k\in\mathbb{Z}}C^k$ is a graded $\mathbb{R}$-algebra with a graded anti-involution $\theta$, and $K$ is a nonempty subset of $C^1$ with $\theta(\eta)=\eta$ for all $\eta\in K$. Let $\mathrm{Mod}_C$ be the category of finite-dimensional graded left $C$-modules and degree-preserving $C$-module homomorphisms.

\begin{definition}\label{YAMaq81zv}
A \emph{Lefschetz module of degree $d$ over $(C,K)$} is a pair $(M,Q)$, where $M$ is a nonnegatively graded object of $\mathrm{Mod}_C$ and $Q$ is a $\theta$-invariant symmetric bilinear form on $M$ satisfying (PD), (HL) and (HR) for every $\eta\in K$. We write $\mathcal{L}^d(C,K)$ for the full subcategory of $\mathrm{Mod}_C$ consisting of those $M$ which admit such a form. For $M$ in $\mathrm{Mod}_C$, we write $S^d_M$ for the space of $\theta$-invariant symmetric bilinear forms $Q$ on $M$ with $Q(M^i,M^j)=0$ whenever $i+j\neq d$, and $S^{d,+}_M\subseteq S^d_M$ for the subset of those $Q$ for which $(M,Q)$ is a Lefschetz module of degree $d$ over $(C,K)$.
\end{definition}

When $C=A$, $\theta=\mathrm{id}$ and $K=K_A$, these are the notions of \cite[Section 6]{AHL}. The condition $\theta(\eta)=\eta$ makes the form $(x_1,x_2)\mapsto Q(x_1,\eta^{d-2k}x_2)$ in (HR) symmetric. No commutativity, convexity or openness of $K$ is needed below.

The graded dual of $M$ in $\mathrm{Mod}_C$ is $M^\vee=\bigoplus_{k}(M^k)^*[k]$ with the module structure $(c\cdot f)(m)=f(\theta(c)m)$. This is a left module because $\theta$ is an anti-automorphism, the natural map $M\to M^{\vee\vee}$ is $C$-linear because $\theta^2=\mathrm{id}$, and the transpose of a morphism of $\mathrm{Mod}_C$ is a morphism of $\mathrm{Mod}_C$. If $(M,Q)$ is a Lefschetz module of degree $d$ over $(C,K)$, then $x\mapsto Q(x,-)$ is an isomorphism $M\to M^\vee[-d]$ in $\mathrm{Mod}_C$ by Poincar\'e duality and $\theta$-invariance.

\begin{proposition}\label{YAMam4c7t}
The category $\mathcal{L}^d(C,K)$ is a semisimple abelian subcategory of $\mathrm{Mod}_C$.
\end{proposition}

\begin{proof}
We follow the proof of \cite[Proposition 6.1]{AHL} and explain the points where the anti-involution enters. Direct sums are clear. Let $\varphi\colon M\to N$ be a morphism between objects of $\mathcal{L}^d(C,K)$, let $Y$ be its kernel, and choose $Q$ such that $(M,Q)$ is a Lefschetz module of degree $d$ over $(C,K)$. Fix $\eta\in K$. The argument of \cite[Proposition 6.1]{AHL} shows that the restriction of $Q$ to $Y$ is nondegenerate. It uses the Lefschetz decompositions of $M$ and $N$ with respect to $\eta$, the identity $\varphi\eta=\eta\varphi$, which holds because $\varphi$ is $C$-linear, and the orthogonality of the primitive Lefschetz summands. For the last point, let $y_k\in M^k$ and $y_j\in M^j$ be annihilated by $\eta^{d-2k+1}$ and $\eta^{d-2j+1}$ respectively, with $k\neq j$. Since $\theta(\eta)=\eta$, we have
\begin{align*}
Q(\eta^{i-k}y_k,\eta^{d-i-j}y_j)=Q(y_k,\eta^{d-k-j}y_j)=Q(\eta^{d-k-j}y_k,y_j),
\end{align*}
which vanishes because $d-k-j\geq d-2j+1$ if $k<j$ and $d-k-j\geq d-2k+1$ if $k>j$. Since $Y$ is a graded $C$-submodule and $Q|_Y$ is $\theta$-invariant, symmetric and nondegenerate, the properties (HL) and (HR) for $(M,Q)$ imply those for $(Y,Q|_Y)$, so $Y$ is in $\mathcal{L}^d(C,K)$.

For the cokernel, choose $R$ such that $(N,R)$ is a Lefschetz module of degree $d$ over $(C,K)$, and define $\psi\colon N\to M$ by $Q(x,\psi(y))=R(\varphi(x),y)$. For $c\in C$, we have
\begin{align*}
Q(x,\psi(cy))=R(\theta(c)\varphi(x),y)=R(\varphi(\theta(c)x),y)=Q(\theta(c)x,\psi(y))=Q(x,c\,\psi(y)),
\end{align*}
using $\theta^2=\mathrm{id}$ in the last step. Thus $\psi$ is a morphism of $\mathrm{Mod}_C$. Under the isomorphisms $M\simeq M^\vee[-d]$ and $N\simeq N^\vee[-d]$ given by $Q$ and $R$, the map $\psi$ corresponds to $\varphi^\vee[-d]$. Hence $\ker\psi\simeq(\mathrm{coker}\,\varphi)^\vee[-d]$, and so $\mathrm{coker}\,\varphi\simeq(\ker\psi)^\vee[-d]\simeq\ker\psi$ in $\mathrm{Mod}_C$. By the first part, $\ker\psi$ is in $\mathcal{L}^d(C,K)$.

Finally, let $Y^\perp$ be the orthogonal complement of $Y=\ker\varphi$ in $M$. If $z\in Y^\perp$ and $c\in C$, then $Q(cz,y)=Q(z,\theta(c)y)=0$ for all $y\in Y$ because $\theta(c)Y\subseteq Y$. Thus $Y^\perp$ is a graded $C$-submodule, and $M=Y\oplus Y^\perp$ because $Q|_Y$ is nondegenerate.
\end{proof}

The formal consequences (1)--(4) listed after \cite[Proposition 6.1]{AHL} hold for $\mathcal{L}^d(C,K)$ with the same proofs. In particular, an object of $\mathcal{L}^d(C,K)$ is simple in $\mathcal{L}^d(C,K)$ if and only if it is indecomposable in $\mathrm{Mod}_C$, and every graded $C$-module summand of an object of $\mathcal{L}^d(C,K)$ is in $\mathcal{L}^d(C,K)$.

\begin{proposition}\label{YAMab2w5n}
Let $M$ be in $\mathcal{L}^d(C,K)$.
\begin{enumerate}[label=(\arabic*)]
\item If $M$ is indecomposable, then $\mathrm{Hom}_C(M,M)\simeq\mathbb{R}$, $\mathbb{C}$ or $\mathbb{H}$, and $\mathrm{Hom}_C(M,N)=0$ for every indecomposable $N$ in $\mathcal{L}^d(C,K)$ not isomorphic to $M$.
\item If $M$ is indecomposable, then $\dim S^d_M=1$. Hence there is a unique sign $\epsilon=\pm1$ such that $S^{d,+}_M=\{t\,\epsilon\,Q_M : t>0\}$ for any nonzero $Q_M\in S^d_M$.
\item If $k\in\mathbb{Z}$ and $M[-k]$ is nonnegatively graded, then $M[-k]$ is in $\mathcal{L}^{d+2k}(C,K)$.
\item If $N$ is in $\mathcal{L}^e(C,K)$ and $d<e$, then $\mathrm{Hom}_C(M,N)=0$.
\end{enumerate}
\end{proposition}

\begin{proof}
For (1), $M$ is simple in the semisimple abelian category $\mathcal{L}^d(C,K)$ by Proposition \ref{YAMam4c7t}, so Schur's lemma and Frobenius' theorem on finite-dimensional real division algebras apply as in \cite[Corollary 6.2]{AHL}.

For (2), we adapt the proof of \cite[Proposition 6.3]{AHL}. Let $U\subseteq S^d_M$ be the open subset of forms satisfying (PD). Fix $\eta\in K$ and $k\leq d/2$. For $Q'\in U$, the form $Q'(-,\eta^{d-2k}-)$ on $M^k$ is nondegenerate, because $\eta^{d-2k}\colon M^k\to M^{d-k}$ is bijective by (HL), which only depends on the module $M$. The Lefschetz decomposition $M^k=\bigoplus_{j\leq k}\eta^{k-j}\ker(\eta^{d-2j+1}|_{M^j})$ is orthogonal for this form by the computation in the proof of Proposition \ref{YAMam4c7t}. Hence (HR) for $Q'$ and $\eta$ is equivalent to the statement that, for each $k\leq d/2$, the signature of $Q'(-,\eta^{d-2k}-)$ on $M^k$ equals $\sum_{j\leq k}(-1)^j(\dim M^j-\dim M^{j-1})$, and this number does not depend on $Q'$ or $\eta$. Let $Q\in S^{d,+}_M$ and let $W\subseteq U$ be an open ball around $Q$. For each $\eta\in K$, the signature of $Q'(-,\eta^{d-2k}-)$ is constant on the connected set $W$, so $W\subseteq S^{d,+}_M$. Thus $S^{d,+}_M$ is open in $S^d_M$. If $Q$ is in the closure of $S^{d,+}_M$ and satisfies (PD), then for each $\eta$ and $k$ the form $(-1)^kQ(-,\eta^{d-2k}-)$ on $\ker(\eta^{d-2k+1}|_{M^k})$ is a limit of positive definite forms and is nondegenerate, so it is positive definite and $Q\in S^{d,+}_M$. The set $S^{d,+}_M$ is a convex cone, because the primitive subspaces do not depend on the form and the same orthogonality shows that (HL) and (HR) imply (PD). Moreover $S^{d,+}_M\cap -S^{d,+}_M=\emptyset$. Indeed, fix $\eta\in K$ and let $k$ be the lowest degree with $M^k\neq0$. Then $k\leq d/2$ and $M^{d-k+1}=0$ by Poincar\'e duality, so $\ker(\eta^{d-2k+1}|_{M^k})=M^k$. A form in $S^{d,+}_M\cap -S^{d,+}_M$ would make $(-1)^kQ(-,\eta^{d-2k}-)$ both positive and negative definite on $M^k\neq0$.

Suppose that $\dim S^d_M\geq2$. Choose $Q_0\in S^{d,+}_M$ and $R\in S^d_M$ not proportional to $Q_0$, and set $\gamma(t)=\cos(\pi t)Q_0+\sin(\pi t)R$ for $t\in[0,1]$. Then $\gamma(t)\neq0$ for all $t$, $\gamma(0)\in S^{d,+}_M$ and $\gamma(1)=-Q_0\notin S^{d,+}_M$. Let $t_0$ be the supremum of the $t$ with $\gamma([0,t])\subseteq S^{d,+}_M$. Since $S^{d,+}_M$ is open, $Q=\gamma(t_0)$ is a nonzero element of the closure of $S^{d,+}_M$ not in $S^{d,+}_M$, so $Q$ fails (PD). The map $\varphi\colon M\to M^\vee[-d]$, $x\mapsto Q(x,-)$, is a nonzero morphism of $\mathrm{Mod}_C$ because $Q$ is $\theta$-invariant, and it is not injective. Composing with the inverse of the isomorphism $M\simeq M^\vee[-d]$ given by $Q_0$, we obtain a nonzero noninjective endomorphism of $M$ in $\mathcal{L}^d(C,K)$. Its kernel is a nonzero proper graded $C$-module summand of $M$ by Proposition \ref{YAMam4c7t}, which contradicts the indecomposability of $M$. The last assertion of (2) follows because $S^{d,+}_M$ is a nonempty open convex cone in the line $S^d_M$ that does not meet its opposite.

The proofs of \cite[Propositions 6.4 and 6.5]{AHL} give (3) and (4) verbatim. They use the form $(-1)^kQ[-k]$, which is $\theta$-invariant, the property (HL) for a single $\eta\in K$, and the identity $\varphi\eta=\eta\varphi$ for morphisms $\varphi$ of $\mathrm{Mod}_C$.
\end{proof}

\subsection{The decomposition package}\label{YAMn34o5o}

We return to the setting of Subsection \ref{YAMil65b4}. So $(M,Q)$ is a Lefschetz module of degree $d$ over $(A,K_A)$ and $B$ is an $\mathbb{R}$-subalgebra of $A$ generated by a subset of the closure of $K_A$. Let $C$ be a graded $\mathbb{R}$-algebra with a graded anti-involution $\theta$. Let $\rho\colon C\to\mathrm{End}_{\mathbb{R}}(M)$ be a homomorphism of algebras with $\rho(C^p)M^i\subseteq M^{i+p}$, and let $\iota\colon B\to C$ be a homomorphism of graded algebras with $\rho(\iota(b))x=bx$ for $b\in B$ and $x\in M$. We write $cx$ for $\rho(c)x$, and we consider the conditions (A1)--(A4) of the Introduction, where (A2) reads $\theta(\iota(b))=\iota(b)$ for all $b\in B$.

We write $\iota K_B=\iota(K_B)\subseteq C^1$. By (A2), the elements of $\iota K_B$ are fixed by $\theta$, so the results of the previous subsection apply to $(C,\iota K_B)$. An object of $\mathcal{L}^e(C,\iota K_B)$ is a Lefschetz module of degree $e$ over $(B,K_B)$ in the sense of \cite{AHL}, with a $C$-module structure for which the form is $\theta$-invariant.

If $C$ is a graded subalgebra of $\mathrm{End}_{\mathbb{R}}(M)$ which contains the image of $B$ and is stable under the adjoint $c\mapsto c^\dagger$ defined by $Q(cx,y)=Q(x,c^\dagger y)$, then (A1) and (A2) hold with $\theta=\dagger$, because $Q$ is $B$-invariant. In this case, only (A3) and (A4) are conditions on $C$. When $C$ is a graded $B$-subalgebra of $A$ as in \cite[Theorem 1.12]{AHL}, we have $\theta=\mathrm{id}$, (A3) is the hypothesis of \cite[Theorem 1.12]{AHL}, and (A4) holds for every $\eta$ because $A$ is commutative.

Under (A3), the associated graded $\mathrm{Gr}$ is a graded $C$-module with $C^p\mathrm{Gr}^{i,j}\subseteq\mathrm{Gr}^{i+p,j}$. If $\eta$ is as in (A4), then the maps $\eta*\colon\mathrm{Gr}^{i,j}\to\mathrm{Gr}^{i+1,j+2}$ induced by $\eta$ are $C$-linear. In particular, $\mathrm{Prim}^{\bullet,j}_\eta$ is a graded $C$-submodule of $\mathrm{Gr}^{\bullet,j}$, and each summand $\eta^i*\mathrm{Prim}^{\bullet,j}_\eta$ of the decomposition \eqref{YAMkauk7v} of $\mathrm{Gr}$ is a graded $C$-submodule.

The following lemma isolates the argument of Deligne \cite{Del94} used in the proof of \cite[Proposition 6.6]{AHL}, in a form where the linearity of all the maps is visible.

\begin{lemma}\label{YAMaf6h0r}
Let $V$ be an object of $\mathrm{Mod}_C$ with a filtration $0=F_{-1}\subseteq F_0\subseteq\cdots\subseteq F_{2d}=V$ by graded $C$-submodules, and set $F_j=V$ for $j>2d$. For $0\leq r\leq d$, let $T_r\colon V\to V$ be a $C$-linear map with $T_r(V^i)\subseteq V^{i+d-r}$ and $T_r(F_j)\subseteq F_{j+2(d-r)}$ for all $i$ and $j$, such that the induced map $F_r/F_{r-1}\to F_{2d-r}/F_{2d-r-1}$ is bijective. Then there are graded $C$-submodules $S_0,\ldots,S_{2d}$ of $V$ with $F_j=S_0\oplus\cdots\oplus S_j$ for all $j$. In particular, $V\simeq\bigoplus_jF_j/F_{j-1}$ in $\mathrm{Mod}_C$.
\end{lemma}

\begin{proof}
We argue by induction on $d$. If $d=0$, then $V=F_0$ and we take $S_0=V$. Let $d\geq1$, write $\mathrm{Gr}_j=F_j/F_{j-1}$, let $\pi\colon V\to\mathrm{Gr}_{2d}$ be the quotient map, and let $\overline{T}_0\colon F_0=\mathrm{Gr}_0\to\mathrm{Gr}_{2d}$ be the bijection induced by $T_0$. The map $s=\overline{T}_0^{-1}\circ\pi\circ T_0\colon V\to F_0$ is $C$-linear, preserves degrees, and restricts to the identity on $F_0$. Hence $V=F_0\oplus V'$ with $V'=\ker s$. The map $t=(\mathrm{id}-s)\circ T_0\circ\overline{T}_0^{-1}\colon\mathrm{Gr}_{2d}\to V'$ is $C$-linear and satisfies $\pi\circ t=\mathrm{id}$, because $s$ takes values in $F_0\subseteq F_{2d-1}$. We set $S_0=F_0$, $S_{2d}=t(\mathrm{Gr}_{2d})$ and $V''=V'\cap F_{2d-1}$. Since $\pi$ vanishes on $F_0$, it maps $V'$ onto $\mathrm{Gr}_{2d}$ with kernel $V''$, and $t$ is a section of $\pi|_{V'}$. Hence $V'=V''\oplus S_{2d}$ and $V=F_0\oplus V''\oplus S_{2d}$. For $0\leq j\leq 2d-1$, the projection $\mathrm{id}-s$ onto $V'$ maps $F_j$ into $F_j\cap V'=F_j\cap V''$, because $s(F_j)\subseteq F_0\subseteq F_j$. Hence $F_j=F_0\oplus(V''\cap F_j)$.

Let $p\colon V\to V''$ be the projection along $F_0\oplus S_{2d}$, and set $F''_j=V''\cap F_j$ for $j\leq 2d-1$ and $F''_j=V''$ for $j\geq2d-1$. For $1\leq r\leq d$, the map $T''_r=p\circ T_r|_{V''}$ is $C$-linear of degree $d-r$, and $T''_r(F''_j)\subseteq F''_{j+2(d-r)}$ because $p(F_k)=F''_k$ for $k\leq 2d-1$. For $x\in F''_r$, we have $T_rx\in F_{2d-r}=F_0\oplus F''_{2d-r}$, so $T''_rx\equiv T_rx$ modulo $F_0\subseteq F_{2d-r-1}$. Since the inclusion induces isomorphisms $F''_j/F''_{j-1}\simeq\mathrm{Gr}_j$ for $1\leq j\leq 2d-1$, the map $F''_r/F''_{r-1}\to F''_{2d-r}/F''_{2d-r-1}$ induced by $T''_r$ is bijective. After shifting the indices of the filtration by one, the induction hypothesis applies to $V''$, the filtration $F''_1\subseteq\cdots\subseteq F''_{2d-1}$ and the maps $T''_1,\ldots,T''_d$. It gives graded $C$-submodules $S_1,\ldots,S_{2d-1}$ of $V''$ with $F''_j=S_1\oplus\cdots\oplus S_j$, and hence $F_j=S_0\oplus\cdots\oplus S_j$ for all $j$.
\end{proof}

\begin{proposition}\label{YAMar5k8e}
Assume (A3) and let $\eta$ be as in (A4). Then there are graded $C$-submodules $S_0,\ldots,S_{2d}$ of $M$ with $P_j=S_0\oplus\cdots\oplus S_j$ for all $j$. In particular, there is an isomorphism of graded $C$-modules $M\simeq\mathrm{Gr}$, which depends on $\eta$.
\end{proposition}

\begin{proof}
Apply Lemma \ref{YAMaf6h0r} to $V=M$, $F_j=P_j$ and $T_r=\eta^{d-r}$. The $P_j$ are graded $C$-submodules by (A3), the maps $\eta^{d-r}$ are $C$-linear by (A4), and $\eta^{d-r}P_j\subseteq P_{j+2(d-r)}$ by \cite[Lemma 4.1]{AHL}. The induced map $\mathrm{Gr}^{\bullet,r}\to\mathrm{Gr}^{\bullet+d-r,2d-r}$ is $\eta^{d-r}*$, which is bijective by \cite[Theorem 1.7]{AHL}.
\end{proof}

\begin{lemma}\label{YAMav3j1s}
Assume (A1), (A2) and (A3), and let $\eta$ be as in (A4). For each $0\leq j\leq d$, the module $\mathrm{Prim}^{\bullet,j}_\eta$ with the form $R_j(x_1,x_2)=\overline{Q}(x_1,\eta^{d-j}*x_2)$ is a Lefschetz module of degree $j$ over $(C,\iota K_B)$.
\end{lemma}

\begin{proof}
By \cite[Corollary 1.10]{AHL}, $(\mathrm{Prim}^{\bullet,j}_\eta,R_j)$ is a Lefschetz module of degree $j$ over $(B,K_B)$, and the elements of $\iota K_B$ act through $\iota$ as the elements of $K_B$. It is a graded $C$-submodule of $\mathrm{Gr}$ by (A4). It remains to check that $R_j$ is $\theta$-invariant. Let $c\in C^p$, $x\in M^i\cap P_j$ and $y\in M^{d-i-p}\cap P_{2d-j}$. By (A3), the elements $cx$ and $\theta(c)y$ lie in $P_j$ and $P_{2d-j}$, so by (A1) and the definition of $\overline{Q}$ in \cite[Section 4.4]{AHL},
\begin{align*}
\overline{Q}(c[x],[y])=Q(cx,y)=Q(x,\theta(c)y)=\overline{Q}([x],\theta(c)[y]).
\end{align*}
Since $\eta*$ commutes with $\theta(c)\in C$, we get $R_j(cx_1,x_2)=\overline{Q}(x_1,\theta(c)\,\eta^{d-j}*x_2)=R_j(x_1,\theta(c)x_2)$.
\end{proof}

Choose a decomposition of $M$ in $\mathrm{Mod}_C$
\begin{align*}
M\simeq\bigoplus_\alpha\bigoplus_kL_\alpha[-k]^{\oplus\mu(\alpha,k)},
\end{align*}
where $L_\alpha=L_\alpha^0\oplus\cdots\oplus L_\alpha^{e(\alpha)}$ are indecomposable objects of $\mathrm{Mod}_C$ with $L_\alpha^0\neq0$, $L_\alpha^{e(\alpha)}\neq0$, and $L_\alpha\not\simeq L_\beta$ for $\alpha\neq\beta$. By the Krull--Schmidt theorem for $\mathrm{Mod}_C$ \cite{Ati56}, the classes of the $L_\alpha$ and the multiplicities $\mu(\alpha,k)$ do not depend on the decomposition.

\begin{theorem}\label{YAMat7n4c}
Assume (A1)--(A4). Then, for each $\alpha$, the following hold.
\begin{enumerate}[label=(\arabic*)]
\item Up to a nonzero real multiple, there is a unique nonzero $\theta$-invariant symmetric bilinear form $Q_\alpha$ on $L_\alpha$ with $Q_\alpha(L_\alpha^i,L_\alpha^j)=0$ unless $i+j=e(\alpha)$, and there is a unique $\epsilon_\alpha=\pm1$ such that $(L_\alpha,\epsilon_\alpha Q_\alpha)$ is a Lefschetz module of degree $e(\alpha)$ over $(C,\iota K_B)$.
\item There is an isomorphism of $\mathbb{R}$-algebras $\mathrm{Hom}_C(L_\alpha,L_\alpha)\simeq\mathbb{R}$, $\mathbb{C}$ or $\mathbb{H}$.
\item If $\alpha=\beta$ and $k>0$, or if $\alpha\neq\beta$ and $e(\alpha)\leq e(\beta)+2k$, then $\mathrm{Hom}_C(L_\alpha,L_\beta[-k])=0$.
\end{enumerate}
\end{theorem}

\begin{proof}
Let $\eta$ be as in (A4). By Proposition \ref{YAMar5k8e} and the decomposition \eqref{YAMkauk7v}, we have isomorphisms of graded $C$-modules
\begin{align*}
M\simeq\mathrm{Gr}=\bigoplus_{0\leq j\leq d}\ \bigoplus_{0\leq i\leq d-j}\eta^i*\mathrm{Prim}^{\bullet,j}_\eta\simeq\bigoplus_{0\leq j\leq d}\ \bigoplus_{0\leq i\leq d-j}\mathrm{Prim}^{\bullet,j}_\eta[-i],
\end{align*}
where the last isomorphism is given by the maps $\eta^i*$, which are $C$-linear by (A4) and injective on $\mathrm{Prim}^{\bullet,j}_\eta$ by \cite[Theorem 1.7]{AHL}. By Lemma \ref{YAMav3j1s} and Proposition \ref{YAMab2w5n}(3), the module $\mathrm{Prim}^{\bullet,j}_\eta[-i]$ is in $\mathcal{L}^{j+2i}(C,\iota K_B)$. By Proposition \ref{YAMam4c7t}, it is a direct sum of indecomposable objects of $\mathcal{L}^{j+2i}(C,\iota K_B)$. If $\mu(\alpha,k)>0$, the Krull--Schmidt theorem shows that $L_\alpha[-k]$ is isomorphic to one of these summands for some $i$ and $j$. Thus $L_\alpha[-k]$ is in $\mathcal{L}^{j+2i}(C,\iota K_B)$. Its lowest and highest nonzero degrees are $k$ and $k+e(\alpha)$, so Poincar\'e duality gives $j+2i=e(\alpha)+2k$. By Proposition \ref{YAMab2w5n}(3) applied with the shift $-k$, the module $L_\alpha$ is in $\mathcal{L}^{e(\alpha)}(C,\iota K_B)$. Now (1) follows from Proposition \ref{YAMab2w5n}(2) and (2) from Proposition \ref{YAMab2w5n}(1).

For (3), suppose first that $k\geq0$. Then $L_\beta[-k]$ is in $\mathcal{L}^{e(\beta)+2k}(C,\iota K_B)$. If $e(\alpha)<e(\beta)+2k$, the vanishing follows from Proposition \ref{YAMab2w5n}(4). Otherwise $\alpha\neq\beta$ and $e(\alpha)=e(\beta)+2k$. Then $L_\alpha$ and $L_\beta[-k]$ are indecomposable objects of $\mathcal{L}^{e(\alpha)}(C,\iota K_B)$, and they are not isomorphic, because $\alpha\neq\beta$ if $k=0$ and their degree zero parts differ if $k>0$. Proposition \ref{YAMab2w5n}(1) gives the vanishing. Suppose now that $k<0$, so that $\alpha\neq\beta$. Then $\mathrm{Hom}_C(L_\alpha,L_\beta[-k])=\mathrm{Hom}_C(L_\alpha[k],L_\beta)$, the module $L_\alpha[k]$ is in $\mathcal{L}^{e(\alpha)-2k}(C,\iota K_B)$ and $e(\alpha)-2k\leq e(\beta)$. The same two arguments apply, with the degree zero parts of $L_\alpha[k]$ and $L_\beta$ in the case of equality.
\end{proof}

In particular, every indecomposable graded $C$-module summand of $M$ is, up to a shift, a Lefschetz module over $(B,K_B)$ whose form is invariant in the sense of $\theta$. For $C$ a graded $B$-subalgebra of $A$ which preserves the perverse filtration, Theorem \ref{YAMat7n4c} gives the conclusions of \cite[Theorem 1.12]{AHL} without the assumption that $C^1$ is generated by a subset of $K_A$, with the Lefschetz property with respect to $K_B$ instead of the cone $K_C$ of \cite[Section 1]{AHL}. A decomposition package in a category with additional structure already appears in \cite[Theorem 3.13]{AHL}, for graded modules with Hodge structures.

\begin{proof}[\normalfont\bfseries Proof of Theorem \ref{YAMintroA}]
The first assertion is Proposition \ref{YAMar5k8e}. Let $L$ be an indecomposable graded $C$-module summand of $M$. By the Krull--Schmidt theorem, $L\simeq L_\alpha[-k]$ for some $\alpha$ and $k$ with $\mu(\alpha,k)>0$. The remaining assertions are parts (1) and (2) of Theorem \ref{YAMat7n4c}.
\end{proof}

We now describe the perverse filtration and the associated graded in terms of $C$-modules. Let $\ell\in K_B$, and let $X$ be a graded $\mathbb{R}[\ell]$-module concentrated in degrees $0,\ldots,e$ such that $\ell^{e-2i}\colon X^i\to X^{e-i}$ is bijective for $i\leq e/2$. Consider a decomposition of $X$ into cyclic graded $\mathbb{R}[\ell]$-modules, and a summand with nonzero degrees $a,a+1,\ldots,b$. If $a\leq e/2$, the injectivity of $\ell^{e-2a}$ on $X^a$ gives $b\geq e-a$. If $b\geq e/2$, the surjectivity of $\ell^{2b-e}\colon X^{e-b}\to X^b$ gives $a\leq e-b$. If $a>e/2$, then $b>e/2$ and $a\leq e-b<e/2$, a contradiction, and similarly $b<e/2$ is impossible. Hence $a+b=e$ for every summand. This is the argument which derives \eqref{YAMqjlvhk} from \cite[Theorem 1.4]{AHL}.

\begin{proposition}\label{YAMai9d2u}
Assume (A1)--(A4).
\begin{enumerate}[label=(\arabic*)]
\item For every decomposition $M=\bigoplus_tL_t$ into indecomposable graded $C$-submodules, we have $P_j=\bigoplus_{e_t\leq j}L_t$, where $e_t$ is the sum of the lowest and highest nonzero degrees of $L_t$.
\item For each $j$, the graded $C$-module $\mathrm{Gr}^{\bullet,j}$ is in $\mathcal{L}^j(C,\iota K_B)$, and there is a canonical decomposition of graded $C$-modules
\begin{align*}
\mathrm{Gr}^{\bullet,j}=\bigoplus_{e(\alpha)+2k=j}W_\alpha^k\otimes_{E_\alpha}L_\alpha[-k],\qquad\text{where }W_\alpha^k=\mathrm{Hom}_C(L_\alpha[-k],\mathrm{Gr}^{\bullet,j})\text{ and }E_\alpha=\mathrm{Hom}_C(L_\alpha,L_\alpha),
\end{align*}
with $\dim_{E_\alpha}W_\alpha^k=\mu(\alpha,k)$.
\item Let $\eta$ be as in (A4). For each $\alpha$ and $0\leq k\leq(d-e(\alpha))/2$, the map $W_\alpha^k\to W_\alpha^{d-e(\alpha)-k}$, $\varphi\mapsto\eta^{d-e(\alpha)-2k}*\varphi$, is an isomorphism, and $\varphi\mapsto\eta*\varphi$ is injective from $W_\alpha^k$ to $W_\alpha^{k+1}$ if $k<(d-e(\alpha))/2$. In particular, the sequence $\mu(\alpha,k)$ is symmetric and unimodal in $k$.
\end{enumerate}
\end{proposition}

\begin{proof}
By Theorem \ref{YAMat7n4c} and Proposition \ref{YAMab2w5n}(3), each $L_t$ is in $\mathcal{L}^{e_t}(C,\iota K_B)$, so it satisfies the hypothesis of the preceding paragraph for $\ell\in K_B$ and $e=e_t$. Combining decompositions of the $L_t$ into cyclic graded $\mathbb{R}[\ell]$-modules gives such a decomposition of $M$ in which every summand of $L_t$ is counted in $P_{e_t}$ and not in $P_{e_t-1}$. Since $P_j$ can be computed from any such decomposition \cite[Section 4]{AHL}, this proves (1).

Choose a decomposition $M=\bigoplus_tL_t$ as in (1), in which $L_\alpha[-k]$ occurs $\mu(\alpha,k)$ times. By (1), $\mathrm{Gr}^{\bullet,j}\simeq\bigoplus_{e_t=j}L_t$ in $\mathrm{Mod}_C$, and every $L_t\simeq L_\alpha[-k]$ with $e_t=j$ is in $\mathcal{L}^j(C,\iota K_B)$. Hence $\mathrm{Gr}^{\bullet,j}$ is in $\mathcal{L}^j(C,\iota K_B)$, and its indecomposable summands are the $L_\alpha[-k]$ with $e(\alpha)+2k=j$, which are pairwise nonisomorphic, with multiplicities $\mu(\alpha,k)$. In a semisimple abelian category with finite-dimensional Hom spaces, an object $X$ is the direct sum of its isotypic components, and for a simple object $S$ with $E=\mathrm{Hom}(S,S)$, the evaluation map $\mathrm{Hom}(S,X)\otimes_ES\to X$ is injective with image the $S$-isotypic component. This gives (2).

For (3), the map $\eta^{d-j}*\colon\mathrm{Gr}^{\bullet,j}\to\mathrm{Gr}^{\bullet+d-j,2d-j}$ is bijective by \cite[Theorem 1.7]{AHL} and $C$-linear by (A4). For $j=e(\alpha)+2k$, post-composition with it is therefore a bijection from $W_\alpha^k$ onto $\mathrm{Hom}_C(L_\alpha[-(d-e(\alpha)-k)],\mathrm{Gr}^{\bullet,2d-j})=W_\alpha^{d-e(\alpha)-k}$, which is $E_\alpha$-linear. If $k<(d-e(\alpha))/2$, this bijection factors through $\varphi\mapsto\eta*\varphi$, which is thus injective.
\end{proof}

\subsection{The conditions (A3) and (A4)}

Condition (A3) cannot be removed from Theorem \ref{YAMat7n4c}.

\begin{proposition}\label{YAMan0p6x}
Let $(C,\theta)$, $\rho$ and $\iota$ be as above, without assuming (A1)--(A4). If every indecomposable graded $C$-module summand of $M$, viewed as a graded $B$-module through $\iota$, is in $\mathcal{L}^e(B,K_B)$ for some $e$, then (A3) holds.
\end{proposition}

\begin{proof}
Let $M=\bigoplus_tL_t$ be a decomposition into indecomposable graded $C$-submodules. If $L_t$ is in $\mathcal{L}^e(B,K_B)$, then $e=e_t$ by Poincar\'e duality. The proof of Proposition \ref{YAMai9d2u}(1) only uses that each $L_t$ is in $\mathcal{L}^{e_t}(B,K_B)$, and it shows that $P_j=\bigoplus_{e_t\leq j}L_t$. Hence $P_j$ is a graded $C$-submodule.
\end{proof}

Conditions (A1)--(A3) are not sufficient for the conclusions of Theorem \ref{YAMat7n4c}, as the next example shows.

\begin{example}\label{YAMae4m8g}
Let $A=\mathbb{R}[x_1,x_2]/(x_1^2,x_2^2)$, let $M=A$, let $Q(x,y)$ be the coefficient of $x_1x_2$ in $xy$, and let $K_A$ be the cone of positive combinations of $x_1$ and $x_2$. Then $(M,Q)$ is a Lefschetz module of degree $2$ over $(A,K_A)$. Let $B=\mathbb{R}$, so that $K_B=\{0\}$ and $P_j=\bigoplus_{2i\leq j}M^i$. Let $c$ be the endomorphism of $M$ with $c(x_2)=x_1$ and $c(1)=c(x_1)=c(x_1x_2)=0$, and let $C=\mathbb{R}[c]\simeq\mathbb{R}[t]/(t^2)$, graded in degree $0$, with $\theta=\mathrm{id}$. Since $Q(cx_2,x_2)=Q(x_1,x_2)=Q(x_2,cx_2)$ and $Q(cx,y)=0=Q(x,cy)$ for the other pairs of basis vectors, (A1) holds. Conditions (A2) and (A3) are clear. An element $a_1x_1+a_2x_2$ commutes with $c$ if and only if $a_2=0$, so (A4) fails. The summand $M^1$ of $M$ is an indecomposable graded $C$-module with $\mathrm{Hom}_C(M^1,M^1)=\mathbb{R}[c]$, which is not a division algebra. Moreover, if $S$ is a $C$-invariant symmetric bilinear form on $M^1$, then $S(cx,cx)=S(x,c^2x)=0$ for all $x$, so $S$ is not definite and $M^1$ is not in $\mathcal{L}^2(C,\iota K_B)$. The space of $C$-invariant symmetric bilinear forms on $M^1$ is $2$-dimensional.
\end{example}

\begin{example}\label{YAMay2s7b}
Condition (A4) is not necessary. Let $A$, $M$, $Q$, $K_A$ and $B=\mathbb{R}$ be as in Example \ref{YAMae4m8g}, and let $G=\{1,g\}$ act on $A=M$ by the algebra automorphism $g(x_i)=-x_i$. Then $Q$ is $G$-invariant and $g(K_A)=-K_A$. Let $C=\mathbb{R}G$ with $\theta(g)=g^{-1}$. Conditions (A1)--(A3) hold, and no nonzero element of $A^1$ commutes with $g$ on $M$, so (A4) fails. The indecomposable graded $C$-module summands of $M$ are lines in a single degree on which $g$ acts by $\pm1$, and they satisfy the conclusions of Theorem \ref{YAMat7n4c}. In this example, $g\eta=-\eta g$ on $M$ for every $\eta\in A^1$, so the elements of $A^1$ commute with $C$ up to the automorphism $g\mapsto-g$ of $C$. We do not know whether (A4) can be replaced by such a twisted commutation in Theorem \ref{YAMat7n4c}.
\end{example}
\section{Finite groups of symmetries}\label{YAMj4rfgy}

In this section, we apply Theorem \ref{YAMat7n4c} to a Lefschetz module with a finite group of symmetries and prove Theorem \ref{YAMintroB}. We first show that the skew group algebra $B\rtimes G$ satisfies (A1)--(A4). We then compare the decompositions of $M$ over $B$ and over $B\rtimes G$ by a Clifford theory. We end with examples on the Fano plane and an example in which the obstruction class is not trivial. Throughout, $(M,Q)$, $B$ and the notation are as in Subsection \ref{YAMil65b4}.

\subsection{Skew group algebras}

Let $G$ be a finite group acting on $A$ by graded algebra automorphisms and on $M$ by graded linear automorphisms, such that
\begin{align*}
g(ax)=g(a)g(x),\qquad Q(gx,gy)=Q(x,y),\qquad g(K_A)=K_A,\qquad g(B)=B
\end{align*}
for all $g\in G$, $a\in A$ and $x,y\in M$. The skew group algebra $B\rtimes G$ is the vector space $\bigoplus_{g\in G}Bg$ with the product $(bg)(b'h)=b\,g(b')\,gh$, graded by $\deg(bg)=\deg b$. It acts on $M$ by $(bg)x=b\,g(x)$, and we set $\theta(bg)=g^{-1}(b)g^{-1}$ and $\iota(b)=b\cdot1$. A graded $B\rtimes G$-module is a graded $B$-module with a $G$-action by graded linear maps satisfying $g(bx)=g(b)g(x)$.

\begin{lemma}\label{YAMak1u9f}
In this setting, the following hold.
\begin{enumerate}[label=(\arabic*)]
\item The map $\theta$ is a graded anti-involution of $B\rtimes G$, and (A1) and (A2) hold for $C=B\rtimes G$.
\item We have $g(K_B)=K_B$ and $g(K_{A/B})=K_{A/B}$ for all $g\in G$. For every $\eta_0\in K_{A/B}$, the element $\eta=|G|^{-1}\sum_{g\in G}g(\eta_0)$ is a $G$-invariant element of $K_{A/B}$.
\item We have $g(P_j)=P_j$ for all $g\in G$ and all $j$. Hence (A3) holds for $C=B\rtimes G$.
\item Every $G$-invariant $\eta\in K_{A/B}$ satisfies (A4) for $C=B\rtimes G$.
\end{enumerate}
\end{lemma}

\begin{proof}
For (1), the action is associative because $(bg)((b'h)x)=b\,g(b')\,g(h(x))$. The map $\theta$ preserves degrees, and $\theta(\theta(bg))=g(g^{-1}(b))g=bg$. Since $gb'=g(b')g$ in $B\rtimes G$, we have
\begin{align*}
\theta((bg)(b'h))=(gh)^{-1}(b\,g(b'))\,(gh)^{-1}=h^{-1}(b')\,h^{-1}g^{-1}(b)\,h^{-1}g^{-1}=\theta(b'h)\theta(bg),
\end{align*}
where the middle equality uses the commutativity of $B$. Moreover,
\begin{align*}
Q((bg)x,y)=Q(g(x),by)=Q(x,g^{-1}(by))=Q(x,g^{-1}(b)\,g^{-1}(y))=Q(x,\theta(bg)y),
\end{align*}
which is (A1), and $\theta(b\cdot1)=b\cdot1$ is (A2).

For (2), each $g$ is a linear automorphism of $A^1$ preserving $K_A$, hence its closure, and $B^1$. It therefore preserves the interior of $\overline{K_A}\cap B^1$ in $B^1$, which is $K_B$, and $K_A+B^1=K_{A/B}$. The set $K_{A/B}$ is convex, as the sum of a convex cone and a linear subspace, so it contains the average of the elements $g(\eta_0)$.

For (3), let $\ell\in K_B$. The relation $g(ax)=g(a)g(x)$ gives $g\circ\ell^e=g(\ell)^e\circ g$ on $M$, so $g$ maps the images and kernels in the description \eqref{YAMwpo2dr} of $P_j$ computed with $\ell$ onto those computed with $g(\ell)$. Since $g(\ell)\in K_B$ by (2), and $P_j$ does not depend on the choice of $\ell\in K_B$ by \cite[Proposition 4.2]{AHL}, we get $g(P_j)=P_j$. Together with \cite[Corollary 4.3]{AHL}, this gives (A3).

For (4), if $g(\eta)=\eta$, then $(bg)(\eta x)=b\,g(\eta)g(x)=\eta\,b\,g(x)=\eta\,(bg)x$, since $A$ is commutative.
\end{proof}

A bilinear form on a graded $B\rtimes G$-module is $\theta$-invariant if and only if it is $B$-invariant and $G$-invariant. By Lemma \ref{YAMak1u9f}(3), the spaces $\mathrm{Gr}^{i,j}$ are representations of $G$, $\mathrm{Gr}$ is a graded $B\rtimes G$-module, and $g(a*x)=g(a)*g(x)$ for $a\in A$ and $x\in\mathrm{Gr}$. Choose a decomposition $M\simeq\bigoplus_\alpha\bigoplus_kL_\alpha[-k]^{\oplus\mu(\alpha,k)}$ into indecomposable graded $B\rtimes G$-modules as before Theorem \ref{YAMat7n4c}.

\begin{theorem}\label{YAMag5t2l}
In this setting, the following hold.
\begin{enumerate}[label=(\arabic*)]
\item Let $\eta\in K_{A/B}$ be $G$-invariant. There are graded $B\rtimes G$-submodules $S_0,\ldots,S_{2d}$ of $M$ with $P_j=S_0\oplus\cdots\oplus S_j$, so that $M\simeq\mathrm{Gr}$ as graded $B\rtimes G$-modules. For each $j\leq d$, the map $\eta^{d-j}*\colon\mathrm{Gr}^{\bullet,j}\to\mathrm{Gr}^{\bullet+d-j,2d-j}$ is $G$-equivariant, and $\mathrm{Prim}^{\bullet,j}_\eta$ with the form $\overline{Q}(x_1,\eta^{d-j}*x_2)$ is a Lefschetz module of degree $j$ over $(B,K_B)$ with a $G$-invariant form.
\item For each $\alpha$, up to a nonzero real multiple, there is a unique nonzero $B$-invariant and $G$-invariant symmetric bilinear form $Q_\alpha$ on $L_\alpha$ with $Q_\alpha(L_\alpha^i,L_\alpha^j)=0$ unless $i+j=e(\alpha)$. There is a unique $\epsilon_\alpha=\pm1$ such that $(L_\alpha,\epsilon_\alpha Q_\alpha)$ is a Lefschetz module of degree $e(\alpha)$ over $(B,K_B)$.
\item For each $\alpha$, we have $\mathrm{Hom}_{B\rtimes G}(L_\alpha,L_\alpha)\simeq\mathbb{R}$, $\mathbb{C}$ or $\mathbb{H}$. If $\alpha=\beta$ and $k>0$, or if $\alpha\neq\beta$ and $e(\alpha)\leq e(\beta)+2k$, then $\mathrm{Hom}_{B\rtimes G}(L_\alpha,L_\beta[-k])=0$.
\end{enumerate}
\end{theorem}

\begin{proof}
By Lemma \ref{YAMak1u9f}, the algebra $C=B\rtimes G$ satisfies (A1)--(A3), and every $G$-invariant $\eta\in K_{A/B}$ satisfies (A4). Such elements exist by Lemma \ref{YAMak1u9f}(2). Hence (1) follows from Proposition \ref{YAMar5k8e}, \cite[Theorem 1.7]{AHL} and Lemma \ref{YAMav3j1s}, and (2) and (3) follow from Theorem \ref{YAMat7n4c}.
\end{proof}

Proposition \ref{YAMai9d2u} applies to $C=B\rtimes G$. Thus $\mathrm{Gr}^{\bullet,j}$ has a canonical isotypic decomposition as a graded $B\rtimes G$-module, and the multiplicities $\mu(\alpha,k)$ are symmetric and unimodal in $k$. In Example \ref{YAMax1n8d}, the splitting of Proposition \ref{YAMar5k8e} for $C=B$ obtained from an element of $K_{A/B}$ which is not $G$-invariant is not $G$-stable. For $G=\{1\}$, parts (2) and (3) of Theorem \ref{YAMag5t2l} are \cite[Theorems 1.2--1.5]{AHL}, and part (1) is \cite[Proposition 6.6 and Corollary 1.10]{AHL}.

The multiplicity spaces of \cite[Corollary 1.8]{AHL} are representations of the stabilizers of the $N_\alpha$ whenever the corresponding $B$-module structure extends.

\begin{proposition}\label{YAMau8c4o}
Let $\eta\in K_{A/B}$ be $G$-invariant, let $H$ be a subgroup of $G$, and let $N$ be a graded $B\rtimes H$-module whose underlying graded $B$-module is isomorphic to $N_\alpha$. For each $k$, the space $U^k=\mathrm{Hom}_B(N[-k],\mathrm{Gr}^{\bullet,d(\alpha)+2k})$ is a real representation of $H$ by $h\cdot\varphi=h\circ\varphi\circ h^{-1}$. For $0\leq k\leq(d-d(\alpha))/2$, the map $\varphi\mapsto\eta^{d-d(\alpha)-2k}*\varphi$ is an $H$-equivariant isomorphism $U^k\to U^{d-d(\alpha)-k}$, and $\varphi\mapsto\eta*\varphi$ is an $H$-equivariant injection $U^k\to U^{k+1}$ if $k<(d-d(\alpha))/2$.
\end{proposition}

\begin{proof}
For $\varphi\in U^k$, $h\in H$, $b\in B$ and $x\in N$, we have $h\varphi h^{-1}(bx)=h\big(h^{-1}(b)\varphi(h^{-1}x)\big)=b\,h\varphi h^{-1}(x)$, so $h\cdot\varphi$ is in $U^k$, and this defines a representation of $H$. Since $\eta$ is $G$-invariant, $\eta*$ commutes with the action of $G$ on $\mathrm{Gr}$, so post-composition with powers of $\eta*$ is $H$-equivariant. Choosing an isomorphism $N\simeq N_\alpha$ of graded $B$-modules identifies $U^k$ with $V_\alpha^k$ compatibly with post-composition, and \cite[Corollary 1.8]{AHL} gives the bijectivity. The injectivity follows as in the proof of Proposition \ref{YAMai9d2u}(3).
\end{proof}

For $B=\mathbb{R}$, we have $N_\alpha=\mathbb{R}$, $H=G$ and $U^k=\mathrm{Gr}^{k,2k}=M^k$. Proposition \ref{YAMau8c4o} then says that $\eta^{d-2k}\colon M^k\to M^{d-k}$ is an isomorphism of representations of $G$, and that $\eta\colon M^k\to M^{k+1}$ is an injection of representations of $G$ for $k<d/2$. For the Chow ring of a matroid with a group of automorphisms, these injections are \cite[Corollary 2.30]{ANR25}.

\subsection{Clifford theory}

We compare the indecomposable graded $B$-summands $N_\alpha$ of $M$ with the indecomposable graded $B\rtimes G$-summands $L_\alpha$. For ungraded modules over skew group algebras of Artin algebras, the relation between restriction and induction is due to Reiten and Riedtmann \cite[Section 1]{RR85}. Clifford theory for group-graded rings is due to Dade, first for strongly graded rings, which include skew group algebras \cite{Dad80}, and then for arbitrary group-graded rings \cite{Dad86}. In his setting the module is simple. Here it is only indecomposable, and the vanishing of $\mathrm{Hom}_B(N,{}^gN)$ for ${}^gN\not\simeq N$, given by the Lefschetz property through \cite[Corollary 6.2]{AHL}, replaces simplicity. We give complete proofs in our graded setting. Recall that, for a graded $B$-module $X$ and $g\in G$, the module ${}^gX$ is the graded vector space $X$ on which $b\in B$ acts by $g^{-1}(b)$. Then ${}^h({}^gX)={}^{hg}X$, the module ${}^gX$ is indecomposable if $X$ is, and $({}^gX,Q')$ is a Lefschetz module over $(B,K_B)$ whenever $(X,Q')$ is, because $g^{-1}(K_B)=K_B$. If $L$ is a graded $B\rtimes G$-module and $X\subseteq L$ is a graded $B$-submodule, then $x\mapsto gx$ is an isomorphism of graded $B$-modules ${}^gX\to g(X)$. Applied to $X=L$, this shows that $L\simeq{}^gL$ as graded $B$-modules.

Since $M\simeq{}^gM$ as graded $B$-modules, the Krull--Schmidt theorem gives an action of $G$ on the set of indices $\alpha$ such that ${}^gN_\alpha\simeq N_{g\alpha}$. It satisfies $d(g\alpha)=d(\alpha)$ and $m(g\alpha,k)=m(\alpha,k)$. Moreover, $g$ maps the $N_\alpha[-k]$-isotypic component of $\mathrm{Gr}^{\bullet,j}$ in the canonical decomposition of \cite[Corollary 1.6]{AHL} onto the $N_{g\alpha}[-k]$-isotypic component. We write $G_\alpha$ for the stabilizer of $\alpha$.

\begin{proposition}\label{YAMac7r1m}
Let $L$ be an indecomposable graded $B\rtimes G$-module which is isomorphic to $L_\beta$ for some $\beta$. Then there are an index $\alpha$ and an integer $r_\beta\geq1$ with $d(\alpha)=e(\beta)$ and an isomorphism of graded $B$-modules
\begin{align*}
L\simeq\bigoplus_{gG_\alpha\in G/G_\alpha}N_{g\alpha}^{\oplus r_\beta}.
\end{align*}
The orbit $G\alpha$ is determined by $\beta$, and $m(\alpha,k)=\sum_{\beta}r_\beta\,\mu(\beta,k)$, where the sum runs over the indices $\beta$ attached in this way to the orbit $G\alpha$.
\end{proposition}

\begin{proof}
Write $L\simeq\bigoplus_iX_i$ with indecomposable graded $B$-modules $X_i$. The multiplication map $(B\rtimes G)\otimes_BL\to L$ has the $B\rtimes G$-linear section $x\mapsto|G|^{-1}\sum_{g}g\otimes g^{-1}x$. Indeed, for $h\in G$ the substitution $g\mapsto hg$ shows that the section commutes with $h$, and for $b\in B$ we have $g\otimes g^{-1}(bx)=g\,g^{-1}(b)\otimes g^{-1}x=b\,g\otimes g^{-1}x$. Hence $L$ is a summand of $\bigoplus_i(B\rtimes G)\otimes_BX_i$, and by the Krull--Schmidt theorem it is a summand of $(B\rtimes G)\otimes_BX_i$ for some $i$. As a graded $B$-module, $(B\rtimes G)\otimes_BX_i=\bigoplus_{g}g\otimes X_i$ with $g\otimes X_i\simeq{}^gX_i$, since $b(g\otimes x)=g\otimes g^{-1}(b)x$. Therefore every $X_j$ is isomorphic to some ${}^gX_i$, and since $L\simeq{}^gL$, the multiplicity of ${}^gX_i$ in $L$ does not depend on $g$.

By Theorem \ref{YAMag5t2l}, $L$ is in $\mathcal{L}^{e(\beta)}(B,K_B)$, so each $X_j$ is in $\mathcal{L}^{e(\beta)}(B,K_B)$ by \cite[Proposition 6.1]{AHL}. Since $L_\beta[-k]$ is a summand of $M$ for some $k$, the Krull--Schmidt theorem gives $X_j\simeq N_{\gamma}[-k_j]$ for some $\gamma$, with $d(\gamma)+2k_j=e(\beta)$, where $k_j\geq0$ is the lowest degree of $X_j$. All the $X_j$ are twists of $X_i$, so they have the same lowest degree, and this degree is $0$ since $L^0\neq0$. Hence $X_i\simeq N_\alpha$ for some $\alpha$ with $d(\alpha)=e(\beta)$, and the first assertion follows. The last assertion follows from the decomposition of $M$ into the $L_\beta[-k]$ and the Krull--Schmidt theorem for graded $B$-modules.
\end{proof}

For an index $\alpha$, set $N=N_\alpha$ and $H=G_\alpha$. For a graded $B$-module $X$ which is a direct sum of modules isomorphic to the ${}^gN$, we write $X_N$ for its $N$-isotypic component, the sum of the images of all morphisms $N\to X$. Such an $X$ is in $\mathcal{L}^{d(\alpha)}(B,K_B)$, and $X=\bigoplus_{gH\in G/H}X_{{}^gN}$ by \cite[Proposition 6.1 and Corollary 6.2]{AHL}, since the ${}^gN$ for distinct cosets $gH$ are pairwise nonisomorphic objects of $\mathcal{L}^{d(\alpha)}(B,K_B)$. We write $\mathrm{Ind}\,Y=(B\rtimes G)\otimes_{B\rtimes H}Y$ for a graded $B\rtimes H$-module $Y$.

\begin{proposition}\label{YAMah2e9w}
Let $N=N_\alpha$ and $H=G_\alpha$.
\begin{enumerate}[label=(\arabic*)]
\item Let $L$ be a graded $B\rtimes G$-module whose underlying $B$-module is a direct sum of modules isomorphic to the ${}^gN$. Then $L_N$ is a graded $B\rtimes H$-submodule of $L$, and the multiplication map $\mathrm{Ind}\,L_N\to L$ is an isomorphism.
\item Let $Y$ be a graded $B\rtimes H$-module whose underlying $B$-module is isomorphic to $N^{\oplus r}$. Then $\mathrm{Ind}\,Y\simeq\bigoplus_{gH}({}^gN)^{\oplus r}$ as graded $B$-modules, $(\mathrm{Ind}\,Y)_N=1\otimes Y$, and restriction to $1\otimes Y$ is an isomorphism of algebras $\mathrm{Hom}_{B\rtimes G}(\mathrm{Ind}\,Y,\mathrm{Ind}\,Y)\simeq\mathrm{Hom}_{B\rtimes H}(Y,Y)$.
\end{enumerate}
In particular, $L\mapsto L_N$ and $Y\mapsto\mathrm{Ind}\,Y$ are inverse bijections between the isomorphism classes of indecomposable modules of the two kinds, and they preserve endomorphism algebras.
\end{proposition}

\begin{proof}
For (1), let $g\in G$ and let $\varphi\colon N\to L$ be a morphism of graded $B$-modules. Then $g\circ\varphi$ is a morphism ${}^gN\to L$, so $g(L_N)=L_{{}^gN}$. For $h\in H$, we have ${}^hN\simeq N$, hence $h(L_N)=L_N$. Thus $L_N$ is a graded $B\rtimes H$-submodule and $L=\bigoplus_{gH}g(L_N)$. The multiplication map $\mathrm{Ind}\,L_N\to L$ is a surjective morphism of graded $B\rtimes G$-modules. Since $B\rtimes G$ is a free right $B\rtimes H$-module with basis a set of representatives of $G/H$, both sides have dimension $[G:H]\dim L_N$, and the map is an isomorphism.

For (2), we have $\mathrm{Ind}\,Y=\bigoplus_{gH}g\otimes Y$ and $g\otimes Y\simeq{}^gY\simeq({}^gN)^{\oplus r}$ as graded $B$-modules, as in the proof of Proposition \ref{YAMac7r1m}. Hence $(\mathrm{Ind}\,Y)_N=1\otimes Y$. Let $Y'=\bigoplus_{gH\neq H}g\otimes Y$, which is a graded $B\rtimes H$-submodule. Since ${}^gN\not\simeq N$ for $g\notin H$, \cite[Corollary 6.2]{AHL} gives $\mathrm{Hom}_B(Y,Y')=0$. Every $f\in\mathrm{Hom}_{B\rtimes G}(\mathrm{Ind}\,Y,\mathrm{Ind}\,Y)$ therefore maps $1\otimes Y$ into itself, and it is determined by its restriction to $1\otimes Y$, since $f(g\otimes y)=g\,f(1\otimes y)$. Conversely, every morphism of graded $B\rtimes H$-modules $Y\to Y$ extends to $\mathrm{Ind}\,Y$ by the universal property of the tensor product. This proves (2). The last assertion follows from (1) and (2), since an object of $\mathrm{Mod}_{B\rtimes G}$ or $\mathrm{Mod}_{B\rtimes H}$ is indecomposable if and only if its endomorphism algebra is local.
\end{proof}

Assume now that $D_\alpha=\mathrm{Hom}_B(N_\alpha,N_\alpha)$ is $\mathbb{R}$, and keep $N=N_\alpha$ and $H=G_\alpha$. For $h\in H$, the space of degree-preserving linear maps $u\colon N\to N$ with $u(bx)=h(b)u(x)$ is $\mathrm{Hom}_B({}^hN,N)$, which is a line spanned by an isomorphism $u_h$. We choose $u_1=\mathrm{id}$. For $g,h\in H$, the map $u_gu_hu_{gh}^{-1}$ is in $D_\alpha=\mathbb{R}$, so $u_gu_h=c(g,h)u_{gh}$ with $c(g,h)\in\mathbb{R}^\times$. Comparing $(u_fu_g)u_h$ and $u_f(u_gu_h)$ shows that $c$ is a $2$-cocycle, and another choice of the $u_h$ changes $c$ by a coboundary. Let $[c]\in H^2(H,\mathbb{R}^\times)$ be its class and let $\mathbb{R}^{c'}[H]$ denote the twisted group algebra with basis $(t_h)_{h\in H}$ and product $t_gt_h=c'(g,h)t_{gh}$.

\begin{proposition}\label{YAMaz4b0k}
Assume that $D_\alpha=\mathbb{R}$, and let $N=N_\alpha$ and $H=G_\alpha$.
\begin{enumerate}[label=(\arabic*)]
\item The $u_h$ can be chosen to preserve $Q_\alpha$, and then $c$ takes values in $\{1,-1\}$.
\item The graded $B$-module $N$ admits a structure of graded $B\rtimes H$-module if and only if $[c]=1$.
\item The functor $Y\mapsto\mathrm{Hom}_B(N,Y)$, with $t_h\varphi=h\circ\varphi\circ u_h^{-1}$, is an equivalence from the category of graded $B\rtimes H$-modules whose underlying $B$-module is isomorphic to a direct sum of copies of $N$ to the category of finite-dimensional modules over $\mathbb{R}^{c^{-1}}[H]$. A quasi-inverse sends $U$ to $N\otimes U$, with $b$ acting on $N$ and $h$ acting by $u_h\otimes t_h$.
\end{enumerate}
Consequently, the isomorphism classes of indecomposable graded $B\rtimes G$-modules $L$ whose underlying $B$-module is a direct sum of modules isomorphic to the ${}^gN$ correspond bijectively to the isomorphism classes of simple $\mathbb{R}^{c^{-1}}[H]$-modules $U$, with $\mathrm{Hom}_{B\rtimes G}(L,L)\simeq\mathrm{Hom}_{\mathbb{R}^{c^{-1}}[H]}(U,U)$ and $r_\beta=\dim U$ in Proposition \ref{YAMac7r1m}. If $[c]\neq1$, then $r_\beta\geq2$ for every $\beta$ attached to the orbit of $\alpha$.
\end{proposition}

\begin{proof}
For (1), let $h\in H$. The form $Q'(x,y)=Q_\alpha(u_hx,u_hy)$ is symmetric, $B$-invariant, since $Q'(bx,y)=Q_\alpha(h(b)u_hx,u_hy)=Q'(x,by)$, and satisfies the degree orthogonality relations. By \cite[Theorem 1.3]{AHL}, $Q'=\lambda_hQ_\alpha$ with $\lambda_h\neq0$. The map $u_h$ sends the primitive subspaces for $\ell\in K_B$ onto those for $h(\ell)\in K_B$, so $\epsilon_\alpha Q'$ satisfies the Hodge--Riemann relations by \cite[Theorem 1.5]{AHL}. By Proposition \ref{YAMab2w5n}(2) for $C=B$, this forces $\lambda_h>0$, and $\lambda_h^{-1/2}u_h$ preserves $Q_\alpha$. If all $u_h$ preserve $Q_\alpha$, then so does $c(g,h)u_{gh}$, hence $c(g,h)^2=1$.

For (2), a structure of graded $B\rtimes H$-module on $N$ is given by maps $h\mapsto\lambda_hu_h$ with $\lambda_h\in\mathbb{R}^\times$ and $\lambda_g\lambda_hc(g,h)=\lambda_{gh}$, which exist if and only if $c$ is a coboundary.

For (3), the map $t_h\varphi$ is $B$-linear because $u_h^{-1}(bx)=h^{-1}(b)u_h^{-1}(x)$, and $t_g(t_h\varphi)=gh\,\varphi\,(u_gu_h)^{-1}=c(g,h)^{-1}t_{gh}\varphi$. So $\mathrm{Hom}_B(N,Y)$ is a module over $\mathbb{R}^{c^{-1}}[H]$. Similarly, the maps $u_h\otimes t_h$ define a graded $B\rtimes H$-module structure on $N\otimes U$, since the scalars $c(g,h)$ and $c(g,h)^{-1}$ cancel. The evaluation map $N\otimes\mathrm{Hom}_B(N,Y)\to Y$ is $H$-equivariant, since $h\varphi u_h^{-1}(u_hx)=h\varphi(x)$, and it is a $B$-linear isomorphism because $Y\simeq N^{\oplus r}$ and $\mathrm{Hom}_B(N,N)=\mathbb{R}$. The map $U\to\mathrm{Hom}_B(N,N\otimes U)$, $v\mapsto(x\mapsto x\otimes v)$, is an isomorphism of $\mathbb{R}^{c^{-1}}[H]$-modules for the same reason. This proves (3).

The algebra $\mathbb{R}^{c^{-1}}[H]$ is semisimple by the averaging argument of Maschke, applied to $p\mapsto|H|^{-1}\sum_ht_hpt_h^{-1}$. Combining (3) with Proposition \ref{YAMah2e9w} gives the bijection and the isomorphism of endomorphism algebras. Since $\mathrm{Hom}_B(N,L_N)$ corresponds to $U$ and $L_N\simeq N^{\oplus r_\beta}$, we have $r_\beta=\dim U$. A $1$-dimensional $\mathbb{R}^{c^{-1}}[H]$-module $\mathbb{R}v$ with $t_hv=\lambda_hv$ gives $\lambda_g\lambda_h=c(g,h)^{-1}\lambda_{gh}$, so it exists only if $[c]=1$.
\end{proof}

Since $\mathbb{R}^\times\simeq\{\pm1\}\times\mathbb{R}_{>0}$ and $H^2(H,\mathbb{R}_{>0})=0$ for a finite group $H$, every class in $H^2(H,\mathbb{R}^\times)$ is represented by a cocycle with values in $\{\pm1\}$. Part (1) of Proposition \ref{YAMaz4b0k} gives such a representative by isometries of $Q_\alpha$.

\begin{proof}[\normalfont\bfseries Proof of Theorem \ref{YAMintroB}]
Part (1) follows from Lemma \ref{YAMak1u9f} and Theorem \ref{YAMag5t2l}. For (2), we have $N\simeq N_\alpha[-k]$ for some $\alpha$ and $k$, and $H=G_\alpha$. Since shifts commute with all the constructions above, we may assume that $N=N_\alpha$. By Proposition \ref{YAMaz4b0k}(1), the maps $u_h$ can be chosen to preserve $Q_\alpha$. Such a choice is unique up to signs, so the cocycle $c$ has values in $\{\pm1\}$ and its class in $H^2(H,\{\pm1\})$ is well defined. This class is trivial if and only if its image in $H^2(H,\mathbb{R}^\times)$ is trivial, by the previous paragraph. The remaining assertions are Proposition \ref{YAMaz4b0k}(2) and the last part of Proposition \ref{YAMaz4b0k}.
\end{proof}

Let $\mathcal{M}_G(N)$ be the category of graded $B\rtimes G$-modules whose underlying $B$-module is a direct sum of modules isomorphic to the ${}^gN$ with $g\in G$, and let $\mathcal{M}_H(N)$ be the category of graded $B\rtimes H$-modules whose underlying $B$-module is a direct sum of copies of $N$. When $D_\alpha=\mathbb{R}$, Propositions \ref{YAMah2e9w} and \ref{YAMaz4b0k} relate these categories to the modules over the twisted group algebra $\mathbb{R}^{c^{-1}}[H]$ (Figure \ref{YAMfig2clif}). The pair $(-)_N$, $\mathrm{Ind}$ gives inverse bijections between the isomorphism classes of indecomposable objects which preserve endomorphism algebras, and the pair $\mathrm{Hom}_B(N,-)$, $N\otimes-$ is an equivalence of categories.

\begin{figure}[ht]
\centering
\begin{tikzcd}[column sep=6em,row sep=2.5em]
\mathcal{M}_G(N) \arrow[r,shift left=1.2,"(-)_N"] & \mathcal{M}_H(N) \arrow[l,shift left=1.2,"\mathrm{Ind}"] \arrow[r,shift left=1.2,"{\mathrm{Hom}_B(N,-)}"] & \mathrm{mod}\,\mathbb{R}^{c^{-1}}[H] \arrow[l,shift left=1.2,"N\otimes-"]
\end{tikzcd}
\caption{The Clifford correspondence for an index $\alpha$ with $D_\alpha=\mathbb{R}$, $N=N_\alpha$ and $H=G_\alpha$.}
\label{YAMfig2clif}
\end{figure}

\begin{remark}\label{YAMal6g5p}
If $D_\alpha$ is $\mathbb{C}$ or $\mathbb{H}$, the same construction gives semilinear maps $u_h$ with $u_gu_h=c(g,h)u_{gh}$ for some $c(g,h)\in D_\alpha^\times$, and conjugation by $u_h$ is an automorphism of $D_\alpha$. The space $\mathrm{Hom}_B(N_\alpha,Y)$ is then a module over a crossed product of $D_\alpha$ by $H$. We do not develop this case. In Example \ref{YAMax1n8d} below, all $D_\alpha$ are $\mathbb{R}$ while some $\mathrm{Hom}_{B\rtimes G}(L_\beta,L_\beta)$ are $\mathbb{C}$, so the division algebras of Theorem \ref{YAMag5t2l} are not determined by those of \cite[Theorem 1.2]{AHL}.
\end{remark}

\subsection{Examples}

Let $A$ be the graded M\"obius algebra of the Fano plane $F_7$, with $M=A$, $Q$ and $K_A$ as in \cite[Example 2.1]{AHL}. The group $\mathrm{Aut}(F_7)$ of permutations of the seven points preserving the set of lines has order $168$. It acts on $A$ by graded algebra automorphisms permuting the $y_i$ and the $y_L$ and fixing $y_\emptyset$ and $y_E$. This action preserves $Q$ and $K_A$. A subgroup $G$ preserves the subalgebra $B$ generated by $\{y_i\}_{i\in S}$ if $G$ preserves the set $S$. In Examples \ref{YAMax1n8d} and \ref{YAMao9f3a}, we take the $G$-invariant element $\eta=y_1+\cdots+y_7\in K_A$, and all the assertions were verified by exact computations over $\mathbb{Q}$.

\begin{example}\label{YAMax1n8d}
Let $B$ be generated by $y_1$, so that $B=\mathbb{R}\oplus\mathbb{R}y_1$ and $K_B$ is the set of positive multiples of $y_1$. The indecomposable graded $B$-modules are, up to shift, $N_1=B$ and $N_2=\mathbb{R}=B/(y_1)$, with $d(1)=1$ and $d(2)=0$. We have
\begin{align*}
M\simeq N_1\oplus N_1[-1]^{\oplus3}\oplus N_1[-2]\oplus N_2[-1]^{\oplus3}\oplus N_2[-2]^{\oplus3},
\end{align*}
and $\dim P_j=0,2,5,11,14,16,16$ for $j=0,\ldots,6$. The graded pieces are $\mathrm{Gr}^{\bullet,1}\simeq N_1$, $\mathrm{Gr}^{\bullet,2}\simeq N_2[-1]^{\oplus3}$, $\mathrm{Gr}^{\bullet,3}\simeq N_1[-1]^{\oplus3}$, $\mathrm{Gr}^{\bullet,4}\simeq N_2[-2]^{\oplus3}$ and $\mathrm{Gr}^{\bullet,5}\simeq N_1[-2]$. Here $\mathrm{Gr}^{1,2}$ is spanned by the classes of $y_2-y_3$, $y_4-y_7$, $y_5-y_6$, the space $\mathrm{Gr}^{1,3}$ by those of $y_2$, $y_4$, $y_5$, and $\mathrm{Gr}^{2,4}$ by those of $y_{257}-y_{246}$, $y_{345}-y_{246}$, $y_{367}-y_{246}$.

Let $G$ be the stabilizer of the point $1$. It acts faithfully on the four lines not containing $1$, which identifies $G$ with the symmetric group $S_4$. Since $G$ fixes $y_1$, it acts trivially on $B$, the modules $N_1$ and $N_2$ are $B\rtimes G$-modules with the trivial action of $G$, and in Proposition \ref{YAMaz4b0k} we have $H=G$ and $[c]=1$. The indecomposable graded $B\rtimes G$-modules over $N_i$ are thus $N_i\otimes V$ with $V$ an irreducible real representation of $S_4$, and $\mathrm{Hom}_{B\rtimes G}(N_i\otimes V,N_i\otimes V)\simeq\mathrm{Hom}_G(V,V)$. The spaces $U^k$ of Proposition \ref{YAMau8c4o} are $U^0=\mathrm{Gr}^{0,1}$, $U^1=\mathrm{Gr}^{1,3}$ and $U^2=\mathrm{Gr}^{2,5}$ for $N_1$, and $U^1=\mathrm{Gr}^{1,2}$ and $U^2=\mathrm{Gr}^{2,4}$ for $N_2$. Computing characters, $\mathrm{Gr}^{1,3}$ is isomorphic, through multiplication by $y_1$, to the permutation representation on the span of $y_{123}$, $y_{147}$, $y_{156}$, which is isomorphic to $\mathbf{1}\oplus V_2$ with $V_2$ the $2$-dimensional irreducible representation, and $\mathrm{Gr}^{1,2}\simeq\mathrm{Gr}^{2,4}$ is the standard $3$-dimensional representation $V_3$. Hence
\begin{align*}
M\simeq N_1\oplus N_1[-1]\oplus(N_1\otimes V_2)[-1]\oplus N_1[-2]\oplus(N_2\otimes V_3)[-1]\oplus(N_2\otimes V_3)[-2]
\end{align*}
as graded $B\rtimes G$-modules, where the summands lie in the perverse degrees $1$, $3$, $3$, $5$, $2$ and $4$ (Figure \ref{YAMfig1fano}, with the action of $y_1$ in solid arrows and the maps $\eta*$ in dashed arrows). The summand $(N_2\otimes V_3)[-1]$ is indecomposable over $B\rtimes G$, while it is a sum of three isomorphic modules over $B$. The map $\eta*\colon\mathrm{Gr}^{1,2}\to\mathrm{Gr}^{2,4}$ is a $G$-equivariant isomorphism, and $\eta*\colon\mathrm{Gr}^{0,1}\to\mathrm{Gr}^{1,3}$ is a $G$-equivariant injection, as predicted by Proposition \ref{YAMau8c4o}. Each of the six summands carries a unique $B$-invariant and $G$-invariant symmetric form with the degree orthogonality relations, and exactly one of its two signs satisfies the K\"ahler package for $K_B$. The splitting of Proposition \ref{YAMar5k8e} for $C=B$ obtained from $\eta$ is $G$-stable, but the one obtained from the element $y_1+y_2+2y_3+3y_4+5y_5+7y_6+11y_7$ of $K_A$ is not.

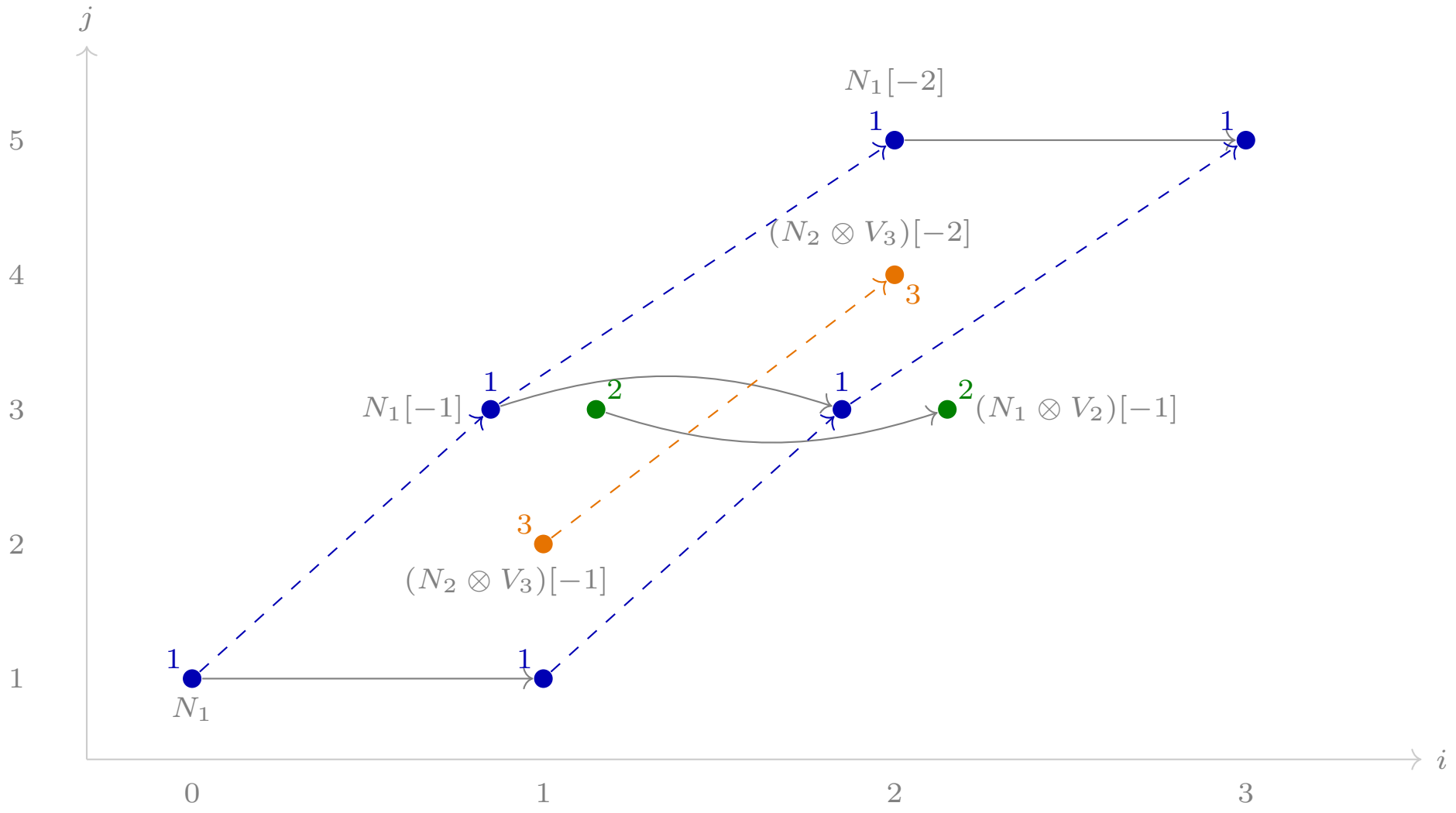
\begin{figure}[ht]
\centering
\begin{tikzpicture}[x=3cm,y=1.15cm,
  v/.style={circle,fill,inner sep=1.6pt},
  lab/.style={font=\scriptsize},
  nm/.style={font=\scriptsize,text=gray}]
\colorlet{cA}{blue!70!black}\colorlet{cB}{green!50!black}\colorlet{cC}{orange!90!black}
\draw[gray!40,->] (-0.3,0.4)--(3.5,0.4) node[right,text=gray,font=\scriptsize]{$i$};
\draw[gray!40,->] (-0.3,0.4)--(-0.3,5.7) node[above,text=gray,font=\scriptsize]{$j$};
\foreach \i in {0,1,2,3} \node[text=gray,font=\scriptsize] at (\i,0.15) {$\i$};
\foreach \j in {1,...,5} \node[text=gray,font=\scriptsize] at (-0.5,\j) {$\j$};
\node[v,cA] (a01) at (0,1) {}; \node[v,cA] (a11) at (1,1) {};
\node[v,cA] (a13) at (0.85,3) {}; \node[v,cA] (a23) at (1.85,3) {};
\node[v,cA] (a25) at (2,5) {}; \node[v,cA] (a35) at (3,5) {};
\node[v,cB] (b13) at (1.15,3) {}; \node[v,cB] (b23) at (2.15,3) {};
\node[v,cC] (c12) at (1,2) {}; \node[v,cC] (c24) at (2,4) {};
\draw[->,gray] (a01)--(a11); \draw[->,gray] (a25)--(a35);
\draw[->,gray] (a13) to[bend left=18] (a23); \draw[->,gray] (b13) to[bend right=18] (b23);
\draw[->,dashed,cA] (a01)--(a13); \draw[->,dashed,cA] (a11)--(a23);
\draw[->,dashed,cA] (a13)--(a25); \draw[->,dashed,cA] (a23)--(a35);
\draw[->,dashed,cC] (c12)--(c24);
\foreach \p in {a01,a11,a25,a35} \node[lab,text=cA,above left=-1pt] at (\p) {$1$};
\node[lab,text=cA,above=1pt] at (a13) {$1$}; \node[lab,text=cA,above=1pt] at (a23) {$1$};
\node[lab,text=cB,above right=-1pt] at (b13) {$2$}; \node[lab,text=cB,above right=-1pt] at (b23) {$2$};
\node[lab,text=cC,above left=-1pt] at (c12) {$3$}; \node[lab,text=cC,below right=-1pt] at (c24) {$3$};
\node[nm,below=1pt] at (a01) {$N_1$};
\node[nm,left=3pt] at (a13) {$N_1[-1]$};
\node[nm,right=3pt] at (b23) {$(N_1\otimes V_2)[-1]$};
\node[nm,above=7pt] at (a25) {$N_1[-2]$};
\node[nm,below=2pt,xshift=-9pt] at (c12) {$(N_2\otimes V_3)[-1]$};
\node[nm,above=3pt,xshift=-6pt] at (c24) {$(N_2\otimes V_3)[-2]$};
\end{tikzpicture}
\caption{The bigraded module $\mathrm{Gr}$ for the Fano plane, $B=\mathbb{R}[y_1]$ and $G=S_4$.}
\label{YAMfig1fano}
\end{figure}

Let $G'\simeq\mathbb{Z}/3$ be the subgroup generated by the permutation $(2\,4\,5)(3\,7\,6)$ of the points, which fixes $1$. The restriction of $V_2$ to $G'$ is the rotation representation $\rho$, whose endomorphism algebra is $\mathbb{C}$, and $V_3$ restricts to $\mathbf{1}\oplus\rho$. Hence the graded $B\rtimes G'$-modules $(N_1\otimes\rho)[-1]$, $(N_2\otimes\rho)[-1]$ and $(N_2\otimes\rho)[-2]$ are indecomposable summands of $M$ with endomorphism algebra $\mathbb{C}$, although all the $D_\alpha$ are $\mathbb{R}$.
\end{example}

\begin{example}\label{YAMao9f3a}
Let $B$ be generated by $y_1$ and $y_3$, so that $B$ has basis $1,y_1,y_3,y_{123}$, and let $G$ be the stabilizer of the set $\{1,3\}$, of order $8$. Let $H$ be the subgroup of $G$ fixing $1$ and $3$, of order $4$. We have $\dim P_j=0,0,6,10,16,16,16$ for $j=0,\ldots,6$. The module $\mathrm{Gr}^{\bullet,2}=P_2$ is the direct sum of $B\cdot1$ and of the lines spanned by $x_1=y_1-y_2+y_3$ and $x_2=y_4-y_5+y_6-y_7$ in degree $1$, which are annihilated by $y_1$ and $y_3$. The group $G$ fixes $x_1$ and acts on $x_2$ by a nontrivial character, whose kernel is different from $H$.

The module $\mathrm{Gr}^{\bullet,3}$ is $4$-dimensional, concentrated in degrees $1$ and $2$. Let $u$ and $u'$ be the classes of $y_4-y_5$ and $y_4-y_7$ in $\mathrm{Gr}^{1,3}$. Then $y_3u=0$ and $y_1u\neq0$, while $y_1u'=0$ and $y_3u'\neq0$. Hence $\mathrm{Gr}^{\bullet,3}=N\oplus N'$ with $N=Bu$ and $N'=Bu'$, and $N\not\simeq N'$ as graded $B$-modules. The elements of $H$ preserve $N$ and $N'$, and the elements of $G\setminus H$, which exchange $1$ and $3$, map $N$ onto $N'$. Thus $N'\simeq{}^gN$ for $g\in G\setminus H$, the stabilizer of the class of $N$ is $H$, and $\mathrm{Gr}^{\bullet,3}\simeq\mathrm{Ind}\,N$, where $N[1]\simeq N_\alpha$ for some $\alpha$, is an indecomposable graded $B\rtimes G$-module with endomorphism algebra $\mathbb{R}$, as in Propositions \ref{YAMac7r1m} and \ref{YAMah2e9w}. It carries a unique $B$-invariant and $G$-invariant symmetric form with the degree orthogonality relations, which, up to sign, gives it the structure of a Lefschetz module of degree $3$ over $(B,K_B)$, with $K_B$ the set of positive combinations of $y_1$ and $y_3$.
\end{example}

The next example shows that the obstruction class of Proposition \ref{YAMaz4b0k} can be nontrivial.

\begin{example}\label{YAMap5y7q}
Let $V$ be the space of real symmetric $2\times2$ matrices, let $A=B=\mathbb{R}\oplus V$ with $V$ in degree $1$ and $V\cdot V=0$, and let $K_A=K_B$ be the cone of positive definite matrices. Let $N=N^0\oplus N^1$ with $N^0=N^1=\mathbb{R}^2$, on which $X\in V$ acts by $(v,w)\mapsto(0,Xv)$, and let $Q_N((v,w),(v',w'))=v\cdot w'+w\cdot v'$. Then $(N,Q_N)$ is a Lefschetz module of degree $1$ over $(B,K_B)$, and $\mathrm{Hom}_B(N,N)=\mathbb{R}$. Let
\begin{align*}
\sigma_a=\begin{pmatrix}1&0\\0&-1\end{pmatrix},\qquad\sigma_b=\begin{pmatrix}0&1\\1&0\end{pmatrix},
\end{align*}
and let $H=\{1,a,b,ab\}\simeq(\mathbb{Z}/2)^2$ act on $B$ by $h(X)=\sigma_hX\sigma_h^{-1}$, with $\sigma_1=1$ and $\sigma_{ab}=\sigma_a\sigma_b$. This action preserves $K_B$. The maps $u_h=\sigma_h\oplus\sigma_h$ on $N$ satisfy $u_h(Xn)=h(X)u_h(n)$, and $u_au_b=-u_bu_a$. Since $H$ is abelian, no rescaling of the $u_h$ is a group action, so $[c]\neq1$ and $N$ is not a graded $B\rtimes H$-module. Let $W=\mathbb{R}^2$ with the maps $\sigma_h$, and let $M=N\otimes W$ with $Q=Q_N\otimes(\text{standard inner product})$. The maps $u_h\otimes\sigma_h$ define an action of $H$ on $M$, since the two signs cancel, and $(M,Q)$ is a Lefschetz module of degree $1$ over $(A,K_A)$ satisfying the hypotheses of this section with $G=H$. As a graded $B$-module, $M\simeq N\oplus N$. As a graded $B\rtimes H$-module, $M$ is indecomposable with endomorphism algebra $\mathbb{R}$, and $r_\beta=2$ in Proposition \ref{YAMac7r1m}, as forced by Proposition \ref{YAMaz4b0k}. Here $\mathbb{R}^{c^{-1}}[H]\simeq\mathrm{Mat}_2(\mathbb{R})$ and $W$ is its simple module.
\end{example}
\section{Zhang twists of Lefschetz modules}\label{YAMb054nz}

In this section, we transport the K\"ahler package and the decomposition package along Zhang twists and prove Theorem \ref{YAMintroC}. We first describe the twist of a left module. We then define twisted Lefschetz modules and show that the twist of a Lefschetz module by an automorphism preserving the cone is of this kind. Finally, we describe the perverse filtration and the decomposition package of the twisted module.

\subsection{Twisted modules}\label{YAMbevb9o}

In this subsection only, $A$ is an arbitrary graded algebra over a field and $\tau$ is a graded automorphism of $A$. The Zhang twist $A^\tau$ is the graded vector space $A$ with the product $a\star b=a\tau^{|a|}(b)$ \cite{Zha96}. It is associative, $\tau$ is a graded automorphism of $A^\tau$, and $(A^\tau)^{\tau^{-1}}=A$. A direct induction shows that, for $a_1,\dots,a_e\in A^1$,
\begin{align}\label{YAMb919ah}
a_1\star a_2\star\cdots\star a_e=a_1\,\tau(a_2)\,\tau^2(a_3)\cdots\tau^{e-1}(a_e).
\end{align}
In particular $\ell^{\star e}=\ell\,\tau(\ell)\cdots\tau^{e-1}(\ell)$ for $\ell\in A^1$.

For graded right modules, Zhang proved that $x\star b=x\tau^{|x|}(b)$ gives an equivalence between the categories of graded right modules over $A$ and over $A^\tau$ \cite[Theorem 3.1]{Zha96}. We work with left modules, where the following formula plays the same role and needs no extra data on the module.

\begin{lemma}\label{YAMb38hyf}
Let $M$ be a graded left $A$-module, and let $M_\tau$ be the graded vector space $M$ with
\begin{align*}
a\triangleright m=\tau^{-|a|-|m|}(a)\,m.
\end{align*}
\begin{enumerate}[label=(\arabic*)]
\item $M_\tau$ is a graded left $A^\tau$-module.
\item A degree-preserving linear map $f\colon M\to N$ is $A$-linear if and only if it is $A^\tau$-linear $M_\tau\to N_\tau$, and a graded subspace of $M$ is an $A$-submodule if and only if it is an $A^\tau$-submodule of $M_\tau$. The assignment $N\mapsto N_\tau$, identity on morphisms, is an isomorphism from the category of graded left $A$-modules to the category of graded left $A^\tau$-modules, with inverse $N'\mapsto N'_{\tau^{-1}}$.
\item For a graded $A^\tau$-module $N'$ and an integer $k$, let $N'\langle k\rangle$ be the graded vector space $N'[-k]$ with the action $a\cdot n=\tau^{-k}(a)\triangleright n$. Then $(N[-k])_\tau=N_\tau\langle k\rangle$ for every graded $A$-module $N$.
\item Let $\tau_M$ be a graded linear automorphism of $M$ with $\tau_M(am)=\tau(a)\tau_M(m)$, and let $M^\tau$ be $M$ with the action $a\cdot m=a\tau_M^{|a|}(m)$. Then $M^\tau$ is a graded $A^\tau$-module and $\Phi\colon M^\tau\to M_\tau$, $\Phi(x)=\tau_M^{-|x|}(x)$, is an isomorphism of graded $A^\tau$-modules. In particular, $x\mapsto\tau^{-|x|}(x)$ is an isomorphism from the regular module $A^\tau$ to $A_\tau$.
\end{enumerate}
\end{lemma}

\begin{proof}
For (1), $1\triangleright m=m$ and
\begin{align*}
a\triangleright(b\triangleright m)=\tau^{-|a|-|b|-|m|}(a)\,\tau^{-|b|-|m|}(b)\,m=\tau^{-|a|-|b|-|m|}\big(a\tau^{|a|}(b)\big)m=(a\star b)\triangleright m.
\end{align*}
For (2), if $f$ is $A$-linear then $f(a\triangleright m)=\tau^{-|a|-|m|}(a)f(m)=a\triangleright f(m)$ because $|f(m)|=|m|$. Conversely $am=\tau^{|a|+|m|}(a)\triangleright m$, and the same identity shows the statement on submodules. Twisting $N'$ by the automorphism $\tau^{-1}$ of $A^\tau$ gives a module over $(A^\tau)^{\tau^{-1}}=A$ on which $a$ acts by $m\mapsto\tau^{|a|+|m|}(a)\triangleright m$. For $N'=M_\tau$ this is $m\mapsto am$, and symmetrically $(N'_{\tau^{-1}})_\tau=N'$. For (3), let $m\in N^{i-k}$, which has degree $i$ in $N[-k]$. In $(N[-k])_\tau$ we have $a\triangleright m=\tau^{-|a|-i}(a)m$, while in $N_\tau\langle k\rangle$ we have $\tau^{-k}(a)\triangleright m=\tau^{-|a|-(i-k)}(\tau^{-k}(a))m=\tau^{-|a|-i}(a)m$. For (4), $a\cdot(b\cdot m)=a\tau^{|a|}(b)\tau_M^{|a|+|b|}(m)=(a\star b)\cdot m$, and
\begin{align*}
\Phi(a\cdot m)=\tau_M^{-|a|-|m|}\big(a\tau_M^{|a|}(m)\big)=\tau^{-|a|-|m|}(a)\,\tau_M^{-|m|}(m)=a\triangleright\Phi(m).
\end{align*}
For $M=A$ take $\tau_M=\tau$, so that $M^\tau$ is the regular module $A^\tau$.
\end{proof}

By Lemma \ref{YAMb38hyf}(3), twisting commutes with shifts up to the twisted shift. If $N$ admits an automorphism $\tau_N$ as in (4), then $\tau_N^{-k}\colon N_\tau[-k]\to N_\tau\langle k\rangle$ is an isomorphism, as the computation in (4) shows. In general $N_\tau\langle k\rangle$ and $N_\tau[-k]$ are not isomorphic. For instance, let $A=\mathbb{R}[x,y]/(x^2,y^2)$, let $\tau$ exchange $x$ and $y$, and let $N=A/(y)$. Restriction of scalars along $\tau^{-1}$ commutes with the functor $N\mapsto N_\tau$ and with shifts, so $N_\tau\langle 1\rangle\simeq (A/(x))_\tau[-1]$, which is not isomorphic to $N_\tau[-1]=(A/(y))_\tau[-1]$ by (2), since $A/(x)\not\simeq A/(y)$. Concretely, the generator of $N_\tau\langle 1\rangle$ is annihilated by $y$ and not by $x$, while the generator of $N_\tau[-1]$ is annihilated by $x$ and not by $y$.

\subsection{Twisted Lefschetz modules}\label{YAMbf1rca}

We now come back to real coefficients.

\begin{definition}\label{YAMb3yr9o}
Let $A'$ be a finite-dimensional graded algebra over $\mathbb{R}$, let $\sigma$ be a graded automorphism of $A'$, and let $K\subseteq A'^1$ be a nonempty open convex cone with $\sigma(K)=K$. Let $M'$ be a finite-dimensional graded $A'$-module and let $Q'$ be a symmetric bilinear form on $M'$. We say that $(M',Q')$ is a \emph{$\sigma$-twisted Lefschetz module of degree $d$ over $(A',\sigma,K)$} if the following hold.
\begin{enumerate}[label=(Z\arabic*)]
\item $Q'(ax,y)=Q'(x,\sigma^{|y|-|x|}(a)y)$ for all homogeneous $a\in A'$ and $x,y\in M'$.
\item (PD) holds.
\item For each nonnegative $k\leq d/2$ and $\ell\in K$, the map $M'^k\to M'^{d-k}$, $x\mapsto \ell^{d-2k}x$, is an isomorphism, the power being taken in $A'$.
\item For each nonnegative $k\leq d/2$ and $\ell\in K$, we have $(-1)^kQ'(x,\ell^{d-2k}x)>0$ for every nonzero $x\in M'^k$ with $\ell^{d-2k+1}x=0$.
\end{enumerate}
\end{definition}

When $\sigma$ is the identity and $A'$ is commutative, (Z1) is $A'$-invariance, the bilinear form $(x_1,x_2)\mapsto Q'(x_1,\ell^{d-2k}x_2)$ is symmetric, and we recover the Lefschetz modules of \cite{AHL}.

\begin{lemma}\label{YAMb3aq6l}
Let $M$ be a graded $A$-module, $\tau$ a graded automorphism of $A$, and $Q$ a bilinear form on $M$. Then $Q$ is $A$-invariant if and only if $Q$ satisfies (Z1) on $M_\tau$ with $\sigma=\tau$.
\end{lemma}

\begin{proof}
For homogeneous $a,x,y$ we have
\begin{align*}
Q(a\triangleright x,y)=Q(\tau^{-|a|-|x|}(a)x,y)\quad\text{and}\quad Q(x,\tau^{|y|-|x|}(a)\triangleright y)=Q(x,\tau^{-|a|-|x|}(a)y).
\end{align*}
As $a$ runs over $A^p$, so does $\tau^{-p-|x|}(a)$.
\end{proof}

For $\ell\in A^1$ and integers $c\leq i$, we set
\begin{align}\label{YAMb9ah8r}
\ell_{[c,i]}=\tau^{-i}(\ell)\,\tau^{-i+1}(\ell)\cdots\tau^{-c-1}(\ell)\in A^{i-c},
\end{align}
the product of the elements $\tau^{-m}(\ell)$ for $c<m\leq i$, with $\ell_{[c,c]}=1$. By \eqref{YAMb919ah}, for $x\in M^c$ and $e\geq 0$,
\begin{align*}
\ell^{\star e}\triangleright x=\tau^{-e-c}\big(\ell\,\tau(\ell)\cdots\tau^{e-1}(\ell)\big)x=\ell_{[c,c+e]}\,x.
\end{align*}
So the powers of $\ell$ in $A^\tau$ act on $M_\tau$ through products of the distinct elements $\tau^{-m}(\ell)$ of $A$.

\begin{theorem}\label{YAMb4om3w}
Let $(M,Q)$ be a Lefschetz module of degree $d$ over $(A,K_A)$ and let $\tau$ be a graded automorphism of $A$ with $\tau(K_A)=K_A$. Then $(M_\tau,Q)$ is a $\tau$-twisted Lefschetz module of degree $d$ over $(A^\tau,\tau,K_A)$. More precisely, for $\ell\in K_A$ and $k\leq d/2$, the map $\ell^{\star(d-2k)}\triangleright-$ on $M^k$ is multiplication by $\ell_{[k,d-k]}$, the bilinear form $(x_1,x_2)\mapsto Q(x_1,\ell^{\star(d-2k)}\triangleright x_2)$ on $M^k$ is symmetric, and it is $(-1)^k$ times a positive definite form on $\ker(\ell^{\star(d-2k+1)}\triangleright-)\cap M^k$. If $\tau_M$ is as in Lemma \ref{YAMb38hyf}, the same holds for $(M^\tau,Q^\tau)$, where
\begin{align*}
Q^\tau(x,y)=Q\big(\tau_M^{-|x|}(x),\tau_M^{-|y|}(y)\big).
\end{align*}
\end{theorem}

\begin{proof}
Condition (Z1) is Lemma \ref{YAMb3aq6l}, and (Z2) holds because the form and the grading are those of $M$. Let $\ell\in K_A$, let $k\leq d/2$ and set $c=d-2k$. By the computation after \eqref{YAMb9ah8r}, $\ell^{\star c}\triangleright-$ is multiplication by $\ell_{[k,d-k]}=\eta_1\cdots\eta_c$ on $M^k$, where $\eta_1,\dots,\eta_c$ are the elements $\tau^{-m}(\ell)$ for $k<m\leq d-k$. They lie in $K_A$ because $\tau(K_A)=K_A$. The mixed hard Lefschetz theorem \eqref{YAMbmhl01} gives (Z3). Similarly $\ell^{\star(c+1)}\triangleright-$ is multiplication by $\ell_{[k,d-k+1]}=\eta_0\eta_1\cdots\eta_c$ on $M^k$, with $\eta_0=\tau^{-(d-k+1)}(\ell)\in K_A$, and the mixed Hodge--Riemann relations \eqref{YAMbmhr01} give (Z4). The symmetry follows from $Q(x_1,\ell_{[k,d-k]}x_2)=Q(\ell_{[k,d-k]}x_1,x_2)=Q(x_2,\ell_{[k,d-k]}x_1)$. The last assertion follows from Lemma \ref{YAMb38hyf}(4), since $\Phi$ is an isomorphism of graded $A^\tau$-modules with $Q^\tau(x,y)=Q(\Phi(x),\Phi(y))$.
\end{proof}

Suppose that $M=A$ and $Q(x,y)=\deg(xy)$ for a linear form $\deg\colon A^d\to\mathbb{R}$. With $\tau_M=\tau$, Theorem \ref{YAMb4om3w} applies to the regular module $A^\tau$ with the symmetric form $\deg(\tau^{-|x|}(x)\tau^{-|y|}(y))$. This form is not the Frobenius form $\deg(x\star y)$ of $A^\tau$, which is not symmetric in general.

\begin{example}\label{YAMb5jmsn}
The hypothesis $\tau(K_A)=K_A$ of Theorem \ref{YAMb4om3w} is sufficient but not necessary for (Z3) and (Z4). Let $A=\mathbb{R}[x,y]/(x^2,y^2)$ with $Q(u,v)=\deg(uv)$, where $\deg\colon A^2\to\mathbb{R}$ sends $xy$ to $1$, and let $K_A$ be the cone of the elements $\alpha x+\beta y$ with $\alpha,\beta>0$. For $\mu\in\mathbb{R}^\times$, let $\tau(x)=\mu x$ and $\tau(y)=y$. Then $y\star x=\mu\,x\star y$, so $A^\tau$ is the algebra $\mathbb{R}\langle x,y\rangle/(yx-\mu xy,x^2,y^2)$. We consider (Z3) and (Z4) for the elements of $K_A$, whether or not $\tau$ preserves $K_A$. For $\ell=x+y$, we find $\ell_{[0,2]}=\tau^{-2}(\ell)\tau^{-1}(\ell)=(\mu^{-2}+\mu^{-1})xy$, and the primitive subspace of $M^1$ is spanned by $u=-\mu^{-2}x+y$, with $Q(u,u)=-2\mu^{-2}$. Hence $\ell$ satisfies (Z3) if and only if $\mu\neq-1$, and it satisfies (Z4) for $Q$ if and only if $\mu>-1$, and for $-Q$ never. When $\mu>0$, we have $\tau(K_A)=K_A$ and Theorem \ref{YAMb4om3w} applies. When $-1<\mu<0$, the same computation with $\ell=\alpha x+\beta y$ shows that (Z3) and (Z4) hold for every $\ell\in K_A$, although $\tau(K_A)\neq K_A$. When $\mu<-1$, the element $\ell$ satisfies (Z3), but (Z4) fails for every nonzero form satisfying (Z1), (Z2) and the degree orthogonality relations, since by Lemma \ref{YAMb3aq6l} such forms are the nonzero multiples of $Q$.
\end{example}

\subsection{The twisted decomposition package}\label{YAMbff5e8}

In this subsection, $(M,Q)$ is a Lefschetz module of degree $d$ over $(A,K_A)$, and $B$, $K_B$ and the notation are as in Subsection \ref{YAMil65b4}. We fix a graded automorphism $\tau$ of $A$ with $\tau(K_A)=K_A$ and $\tau(B)=B$. Since $\tau$ preserves $B^1$ and the closure of $K_A$, it preserves $K_B$. The subspace $B$ is closed under $\star$, so $B^\tau$ is a graded subalgebra of $A^\tau$, and the restriction of $M_\tau$ to $B^\tau$ is $(M|_B)_\tau$. The cone $K_{A/B}=K_A+B^1$ is also preserved by $\tau$.

The perverse filtration is defined by powers of one element, but in $M_\tau$ these powers become products of distinct elements. The following lemma handles the corresponding linear algebra. Let $V=\bigoplus_{i\in\mathbb{Z}}V^i$ be a finite-dimensional graded vector space with $V^i=0$ for $i<0$, and let $u=(u_i)_{i\in\mathbb{Z}}$ be linear maps $u_i\colon V^i\to V^{i+1}$. For $c\leq i$ we write $u_{[c,i]}=u_{i-1}\circ\cdots\circ u_c\colon V^c\to V^i$, with $u_{[c,c]}$ the identity. For an integer $s$, we say that $(V,u)$ has the hard Lefschetz property centered at $s/2$ if $u_{[c,s-c]}\colon V^c\to V^{s-c}$ is an isomorphism for every integer $c\leq s/2$. For an integer $j$, we define $P_j(V,u)=\bigoplus_iP_j^i(V,u)$ by
\begin{align*}
P_j^i(V,u)=\sum_{0\leq c\leq i,\ c+i\leq j}u_{[c,i]}(V^c)\cap\ker\big(u_{[i,j-c+1]}\colon V^i\to V^{j-c+1}\big).
\end{align*}
The condition $c+i\leq j$ encodes the convention of \eqref{YAMwpo2dr} that kernels of nonpositive powers are zero. If $V=V_1\oplus V_2$ with each $u_i$ preserving the decomposition, then $P_j(V,u)=P_j(V_1,u)\oplus P_j(V_2,u)$. When all $u_i$ are multiplication by one element $\ell$, $P_j(V,u)$ is the right-hand side of \eqref{YAMwpo2dr}.

\begin{lemma}\label{YAMb6b9m8}
Suppose that $(V,u)$ has the hard Lefschetz property centered at $s/2$. For $c\leq s/2$ let $\Pi^c=\ker(u_{[c,s-c+1]})\cap V^c$.
\begin{enumerate}[label=(\arabic*)]
\item For every $i$ we have $V^i=\bigoplus_{0\leq c\leq\min(i,s-i)}u_{[c,i]}(\Pi^c)$, and $u_{[c,i]}$ is injective on $V^c$ whenever $c\leq i\leq s-c$.
\item We have $P_j(V,u)=V$ if $j\geq s$ and $P_j(V,u)=0$ if $j<s$.
\end{enumerate}
\end{lemma}

\begin{proof}
If $s<0$, the hypothesis forces $V=0$, so we assume $s\geq 0$. If $c\leq i\leq s-c$, then $u_{[c,s-c]}=u_{[i,s-c]}\circ u_{[c,i]}$ is an isomorphism, so $u_{[c,i]}$ is injective on $V^c$. Taking $c=-1$ in the hypothesis gives $V^{s+1}=0$, hence $\Pi^0=V^0$ when $s\geq 0$. Let $1\leq i\leq s/2$ and $y\in V^i$. Since $u_{[i-1,s-i+1]}$ is an isomorphism, there is $z\in V^{i-1}$ with $u_{[i-1,s-i+1]}(z)=u_{[i,s-i+1]}(y)$, and then $y-u_{i-1}(z)\in\Pi^i$. If $u_{i-1}(z)\in\Pi^i$, then $u_{[i-1,s-i+1]}(z)=0$ and $z=0$. Hence $V^i=\Pi^i\oplus u_{i-1}(V^{i-1})$, and induction on $i$, together with the injectivity of $u_{i-1}$ on $V^{i-1}$, proves (1) for $i\leq s/2$. For $i>s/2$, the isomorphism $u_{[s-i,i]}$ carries the decomposition of $V^{s-i}$ onto the claimed decomposition of $V^i$ (both sides vanish if $i>s$).

Let $j\geq s$ and $x\in V^i$. By (1), $x=\sum_cu_{[c,i]}(p_c)$ with $p_c\in\Pi^c$ and $c\leq\min(i,s-i)$. Then $c+i\leq s\leq j$ and
\begin{align*}
u_{[i,j-c+1]}u_{[c,i]}(p_c)=u_{[s-c+1,j-c+1]}u_{[c,s-c+1]}(p_c)=0,
\end{align*}
so $u_{[c,i]}(p_c)\in P_j^i(V,u)$ and $x\in P_j(V,u)$. Now let $j<s$, let $c+i\leq j$ and let $y\in V^c$ with $u_{[c,j-c+1]}(y)=0$. If $2c\leq s$, then $j-c+1\leq s-c$ and $u_{[c,s-c]}(y)=u_{[j-c+1,s-c]}u_{[c,j-c+1]}(y)=0$, hence $y=0$. If $2c>s$, then $j\geq c+i\geq 2c>s$, which is impossible. So every summand in the definition of $P_j^i(V,u)$ vanishes.
\end{proof}

\begin{proposition}\label{YAMb6gt6m}
Let $(\lambda_m)_{m\geq 1}$ be any sequence of elements of $K_B$, and let $u_i\colon M^i\to M^{i+1}$ be multiplication by $\lambda_{i+1}$. Then $P_j(M,u)$ is the term $P_j$ of the perverse filtration of $M$ over $B$, for all $j$. In particular, for every $\ell\in K_B$ and all $i,j$,
\begin{align*}
P_j\cap M^i=\sum_{0\leq c\leq i,\ c+i\leq j}\operatorname{im}\big(M^c\xrightarrow{\ell^{\star(i-c)}\triangleright}M^i\big)\cap\ker\big(M^i\xrightarrow{\ell^{\star(j-c+1-i)}\triangleright}M^{j-c+1}\big),
\end{align*}
where the powers are taken in $B^\tau$ and act on $M_\tau$.
\end{proposition}

\begin{proof}
Choose a decomposition $M=\bigoplus S$ into graded $B$-submodules $S$, each isomorphic to some $N_\alpha[-k]$ as in \eqref{YAMfj4hbi}. By \eqref{YAMqjlvhk}, $P_j$ is the sum of the summands with $d(\alpha)+2k\leq j$. Each $S$ is stable under the $u_i$, so $P_j(M,u)=\bigoplus P_j(S,u)$. By \cite[Theorems 1.3, 1.4 and 1.5]{AHL}, $(N_\alpha,\epsilon_\alpha Q_\alpha)$ is a Lefschetz module of degree $d(\alpha)$ over $(B,K_B)$. Let $s=d(\alpha)+2k$ and $c\leq s/2$. Under $S\simeq N_\alpha[-k]$, the map $u_{[c,s-c]}$ becomes multiplication $N_\alpha^{c-k}\to N_\alpha^{d(\alpha)-(c-k)}$ by a product of $s-2c=d(\alpha)-2(c-k)$ elements of $K_B$. It is an isomorphism by the mixed hard Lefschetz theorem \eqref{YAMbmhl01} if $c\geq k$, and both spaces vanish if $c<k$. So $(S,u)$ has the hard Lefschetz property centered at $s/2$, and Lemma \ref{YAMb6b9m8}(2) gives $P_j(S,u)=S$ if $s\leq j$ and $P_j(S,u)=0$ otherwise. Hence $P_j(M,u)=P_j$. The last assertion is the case $\lambda_m=\tau^{-m}(\ell)$, which lies in $K_B$ since $\tau(K_B)=K_B$, by the formula $\ell^{\star e}\triangleright x=\ell_{[c,c+e]}x$ for $x\in M^c$.
\end{proof}

The perverse filtration of $M$ over $B$ is therefore defined intrinsically on the $B^\tau$-module $M_\tau$ by the twisted version of \eqref{YAMwpo2dr}, and it does not depend on $\ell\in K_B$. Its terms are $B$-submodules of $M$ by \cite[Corollary 4.3]{AHL}, hence $B^\tau$-submodules of $M_\tau$ by Lemma \ref{YAMb38hyf}(2). The associated graded of $M_\tau$ for this filtration is $\mathrm{Gr}_\tau$, where the twist uses the first grading of $\mathrm{Gr}$. Applying Lemma \ref{YAMb38hyf}(1) to the graded $A$-module $(\mathrm{Gr},\ast)$ graded by $i$, we obtain an $A^\tau$-module structure on $\mathrm{Gr}$, namely $a\triangleright x=\tau^{-|a|-i}(a)\ast x$ for $x\in\mathrm{Gr}^{i,j}$. It satisfies $(A^\tau)^p\triangleright\mathrm{Gr}^{i,j}\subseteq\mathrm{Gr}^{i+p,j+2p}$.

The relative hard Lefschetz property in the twisted setting requires a mixed version of \cite[Theorem 1.7]{AHL}. For $\ell\in K_B$ and $k\geq 0$ we use the notation $\mathrm{Prim}_\ell^{\bullet,[k]}$ of \cite[Corollary 1.11]{AHL}.

\begin{proposition}\label{YAMb72hpo}
Let $j\leq d$ and $\eta_1,\dots,\eta_{d-j}\in K_{A/B}$. Then $x\mapsto\eta_1\cdots\eta_{d-j}\ast x$ is an isomorphism $\mathrm{Gr}^{\bullet,j}\to\mathrm{Gr}^{\bullet+d-j,2d-j}$.
\end{proposition}

\begin{proof}
Fix $\ell\in K_B$ and write $E$ for the map $x\mapsto\eta_1\cdots\eta_{d-j}\ast x$. By \cite[Corollary 4.4]{AHL}, and since $\mathrm{Gr}^{i,j}=0$ for $i>j$ by \eqref{YAMqjlvhk}, multiplication by $\ell$ on $\mathrm{Gr}^{\bullet,j}$, graded by the first index, has the hard Lefschetz property centered at $j/2$. Lemma \ref{YAMb6b9m8}(1) gives
\begin{align*}
\mathrm{Gr}^{\bullet,j}=\bigoplus_{i\leq j/2}\ \bigoplus_{0\leq t\leq j-2i}\ell^t\,\mathrm{Prim}_\ell^{i,[j-2i]},
\end{align*}
with $\ell^t$ injective on $\mathrm{Prim}_\ell^{i,[j-2i]}$ for $t\leq j-2i$. The actions $\ast$ of $A$ and of $B$ on $\mathrm{Gr}$ are induced by multiplication by commuting elements of $A$ on $M$, so $E$ commutes with $\ell$. Hence $E$ maps $\mathrm{Prim}_\ell^{i,[k]}$ into $\mathrm{Prim}_\ell^{i+d-j,[k]}$, where $k=j-2i$. By \cite[Corollary 1.11]{AHL}, $\mathrm{Prim}_\ell^{\bullet,[k]}$ with the form $\overline{Q}(x_1,\ell^kx_2)$ is a Lefschetz module of degree $d-k$ over $(A,K_{A/B})$, and $E$ is a product of $d-j=(d-k)-2i$ elements of $K_{A/B}$. By the mixed hard Lefschetz theorem \eqref{YAMbmhl01}, $E\colon\mathrm{Prim}_\ell^{i,[k]}\to\mathrm{Prim}_\ell^{i+d-j,[k]}$ is an isomorphism. Thus $E$ maps $\ell^t\mathrm{Prim}_\ell^{i,[j-2i]}$ isomorphically onto $\ell^t\mathrm{Prim}_\ell^{i+d-j,[j-2i]}$. Writing $i'=i+d-j$, we have $j-2i=(2d-j)-2i'$, and the same decomposition of $\mathrm{Gr}^{\bullet,2d-j}$ is indexed by $i'\leq d-j/2$. The summands with $i'<d-j$ vanish, because $\mathrm{Gr}^{i',2d-j}=0$ for $i'<d-j$. Indeed, by \eqref{YAMqjlvhk}, $\mathrm{Gr}^{\bullet,2d-j}$ is isomorphic to a direct sum of modules $N_\alpha[-k]$ with $d(\alpha)+2k=2d-j$. Each of them is isomorphic to a graded $B$-submodule of $M$ and $N_\alpha^{d(\alpha)}\neq 0$, so $k+d(\alpha)\leq d$, hence $k\geq d-j$, and $N_\alpha[-k]$ vanishes in degrees less than $d-j$. Hence $E$ is an isomorphism.
\end{proof}

\begin{theorem}\label{YAMb8afpk}
Let $M\simeq\bigoplus_\alpha\bigoplus_kN_\alpha[-k]^{\oplus m(\alpha,k)}$ be a decomposition as in \eqref{YAMfj4hbi}, and set $N'_\alpha=(N_\alpha)_\tau$.
\begin{enumerate}[label=(\arabic*)]
\item As graded $B^\tau$-modules, $M_\tau\simeq\bigoplus_\alpha\bigoplus_kN'_\alpha\langle k\rangle^{\oplus m(\alpha,k)}$. The modules $N'_\alpha$ are indecomposable and pairwise nonisomorphic, and the decompositions of $M_\tau$ into indecomposable graded $B^\tau$-modules are exactly the decompositions of $M$ into indecomposable graded $B$-modules.
\item For each $\alpha$, $\operatorname{Hom}_{B^\tau}(N'_\alpha,N'_\alpha)=\operatorname{Hom}_B(N_\alpha,N_\alpha)\simeq\mathbb{R}$, $\mathbb{C}$ or $\mathbb{H}$. If $\alpha=\beta$ and $k>0$, or if $\alpha\neq\beta$ and $d(\alpha)\leq d(\beta)+2k$, then $\operatorname{Hom}_{B^\tau}(N'_\alpha,N'_\beta\langle k\rangle)=0$.
\item Up to a nonzero real multiple, $Q_\alpha$ is the unique nonzero symmetric bilinear form on $N'_\alpha$ satisfying (Z1) for $\sigma=\tau$ and the degree orthogonality relations. It is nondegenerate, and $(N'_\alpha,\epsilon_\alpha Q_\alpha)$ is a $\tau$-twisted Lefschetz module of degree $d(\alpha)$ over $(B^\tau,\tau,K_B)$.
\item The perverse filtration is given by the twisted formula of Proposition \ref{YAMb6gt6m}, and\begin{align*}P_j\simeq\bigoplus_{d(\alpha)+2k\leq j}N'_\alpha\langle k\rangle^{\oplus m(\alpha,k)}.\end{align*} For every $j$ there is a canonical decomposition of graded $B^\tau$-modules
\begin{align*}
\mathrm{Gr}^{\bullet,j}=\bigoplus_{d(\alpha)+2k=j}V_\alpha^k\otimes_{D_\alpha}N'_\alpha\langle k\rangle,\qquad V_\alpha^k=\operatorname{Hom}_{B^\tau}(N'_\alpha\langle k\rangle,\mathrm{Gr}^{\bullet,j}),
\end{align*}
where $\dim_{D_\alpha}V_\alpha^k=m(\alpha,k)$ and $D_\alpha=\operatorname{Hom}_{B^\tau}(N'_\alpha,N'_\alpha)$.
\item For $\eta\in K_{A/B}$ and $j\leq d$, the map $\mathrm{Gr}^{\bullet,j}\to\mathrm{Gr}^{\bullet+d-j,2d-j}$, $x\mapsto\eta^{\star(d-j)}\triangleright x$, is an isomorphism of vector spaces.
\end{enumerate}
\end{theorem}

\begin{proof}
By Lemma \ref{YAMb38hyf}(2), $N\mapsto N_\tau$ is an isomorphism of categories which is the identity on underlying spaces, on morphisms and on submodules. By Lemma \ref{YAMb38hyf}(3), it sends $N_\alpha[-k]$ to $N'_\alpha\langle k\rangle$. This gives (1), and (2) follows from \cite[Theorem 1.2]{AHL} because the Hom sets are literally the same. By Lemma \ref{YAMb3aq6l}, a bilinear form on $N_\alpha$ satisfies (Z1) on $N'_\alpha$ if and only if it is $B$-invariant, so the first part of (3) is \cite[Theorem 1.3]{AHL}. By \cite[Theorems 1.3, 1.4 and 1.5]{AHL}, $(N_\alpha,\epsilon_\alpha Q_\alpha)$ is a Lefschetz module of degree $d(\alpha)$ over $(B,K_B)$. Since $B$ is commutative and $\tau$ restricts to a graded automorphism of $B$ preserving $K_B$, Theorem \ref{YAMb4om3w} gives the second part of (3). The first assertion of (4) is Proposition \ref{YAMb6gt6m}, the description of $P_j$ is \eqref{YAMqjlvhk} combined with (1), and the decomposition of $\mathrm{Gr}^{\bullet,j}$ is \cite[Corollary 1.6]{AHL}, transported by Lemma \ref{YAMb38hyf}(2) and (3). For (5), the map $\eta^{\star(d-j)}\triangleright-$ on $\mathrm{Gr}^{i,j}$ is $x\mapsto\eta_{[i,i+d-j]}\ast x$, by \eqref{YAMb919ah} applied as in \eqref{YAMb9ah8r}. Here $\eta_{[i,i+d-j]}$ is a product of $d-j$ elements $\tau^{-m}(\eta)$ of $K_{A/B}$, so Proposition \ref{YAMb72hpo} applies.
\end{proof}

\begin{proof}[\normalfont\bfseries Proof of Theorem \ref{YAMintroC}]
The first assertion is Theorem \ref{YAMb4om3w}. By Theorem \ref{YAMb8afpk}(1), every indecomposable graded $B^\tau$-module summand of $M_\tau$ is isomorphic to some $N'_\alpha\langle k\rangle$, and the assertions on its form and on its endomorphism algebra are parts (3) and (2) of Theorem \ref{YAMb8afpk}. The description of the perverse filtration is Proposition \ref{YAMb6gt6m}, and the twisted relative hard Lefschetz theorem is Theorem \ref{YAMb8afpk}(5).
\end{proof}

Taking $\tau$ to be the identity in Theorem \ref{YAMb8afpk} gives back \cite[Theorems 1.2 to 1.5 and 1.7, Corollary 1.6]{AHL}, with Proposition \ref{YAMb72hpo} and Proposition \ref{YAMb6gt6m} as mixed refinements. The multiplicities $m(\alpha,k)$ are those of $M$, so they are symmetric and unimodal in $k$ by \cite[Corollary 1.8]{AHL}. The map $x\mapsto\eta^{\star e}\triangleright x$ is not $B^\tau$-linear in general, because $A^\tau$ is not commutative, and for this reason we do not formulate a twisted version of \cite[Corollary 1.8]{AHL} in terms of the spaces $V_\alpha^k$. If $N_\alpha$ admits an automorphism $\tau_N$ as in Lemma \ref{YAMb38hyf}(4), for instance if $N_\alpha$ is a cyclic module $B/I$ with $\tau(I)=I$, then $N'_\alpha\langle k\rangle\simeq N'_\alpha[-k]$ and the decomposition in (1) takes the same form as \eqref{YAMfj4hbi}.
\section{Truncated quantum affine spaces and covariant rings}\label{YAMb9j1ic}

In this section, we apply the results of Section \ref{YAMb054nz} to truncated quantum affine spaces and prove Theorem \ref{YAMintroD}. We characterize those that are Zhang twists of commutative algebras and we prove the hard Lefschetz property for a second class of parameters. We then identify truncated quantum affine spaces with the covariant rings of the abelian dual reflection groups of skew polynomial rings, and we end with the covariant ring of a nonabelian dual reflection group.

\subsection{Truncated quantum affine spaces}\label{YAMbgwwqc}

Let $\Bbbk$ be a field, $n\geq 1$, $r=(r_1,\dots,r_n)$ with $r_i\geq 2$, and $q=(q_{ij})_{1\leq i<j\leq n}$ with $q_{ij}\in\Bbbk^\times$. Set
\begin{align*}
A_q=\Bbbk\langle x_1,\dots,x_n\rangle/\big(x_jx_i-q_{ij}x_ix_j\ (i<j),\ x_1^{r_1},\dots,x_n^{r_n}\big),\qquad d=\sum_{i=1}^n(r_i-1).
\end{align*}
For $q_{ij}=1$ we obtain $A_1=\Bbbk[x_1,\dots,x_n]/(x_1^{r_1},\dots,x_n^{r_n})$. For $\beta\in\mathbb{Z}^n$ with $0\leq\beta_i<r_i$ let $x^\beta=x_1^{\beta_1}\cdots x_n^{\beta_n}$. The relations show that these ordered monomials span $A_q$. On the vector space $W$ with basis $(e_\beta)$, define operators $X_i$ by
\begin{align}\label{YAMb9sxme}
X_ie_\beta=\Big(\prod_{j<i}q_{ji}^{\beta_j}\Big)e_{\beta+e_i},
\end{align}
with $e_{\beta+e_i}=0$ if $\beta_i=r_i-1$. For $i<j$, the operator $X_j X_i$ picks up the extra factor $q_{ij}$ compared with $X_iX_j$, and $X_i^{r_i}=0$. So $W$ is an $A_q$-module, and $x^\beta e_0=e_\beta$, because when $x_i$ is applied to $e_\gamma$ with $\gamma_j=0$ for $j<i$ the coefficient in \eqref{YAMb9sxme} is $1$. Hence the ordered monomials form a basis of $A_q$, $\dim A_q=r_1\cdots r_n$, $A_q$ is graded with $A_q^d=\Bbbk x^{r-1}$, where $r-1=(r_1-1,\dots,r_n-1)$, and \eqref{YAMb9sxme} is the left multiplication by $x_i$ in this basis. For $c\in(\Bbbk^\times)^n$, the map $x_i\mapsto c_ix_i$ is a graded automorphism of $A_q$. It carries $x_1+\cdots+x_n$ to $\sum_ic_ix_i$, so the hard Lefschetz property for $\sum_ic_ix_i$ with all $c_i\neq 0$ is equivalent to the one for $x_1+\cdots+x_n$. The latter amounts to the nonvanishing of the determinants $\Delta_k(q)$ of $\ell^{d-2k}\colon A_q^k\to A_q^{d-k}$ for $\ell=x_1+\cdots+x_n$, which are polynomials in the $q_{ij}$ by \eqref{YAMb9sxme}.

For $\rho\in(\Bbbk^\times)^n$, let $\tau_\rho$ be the graded automorphism $x_i\mapsto \rho_ix_i$ of $A_1$.

\begin{proposition}\label{YAMba9tgi}
Let $A_q$ and $A_1$ be as above.
\begin{enumerate}[label=(\arabic*)]
\item For every $\rho\in(\Bbbk^\times)^n$, the assignment $x_i\mapsto x_i$ is an isomorphism of graded algebras $A_q\to A_1^{\tau_\rho}$, where $q_{ij}=\rho_i/\rho_j$.
\item For $n=2$, every $A_q$ is isomorphic to $A_1^{\tau_\rho}$ with $\rho=(q_{12},1)$.
\item For $n\geq 3$, the following are equivalent.
\begin{enumerate}[label=(\roman*)]
\item There are a commutative graded algebra $T$ and a graded automorphism $\tau$ of $T$ with $A_q\simeq T^\tau$.
\item $q_{ij}q_{jl}=q_{il}$ for all $i<j<l$.
\item $A_q\simeq A_1^{\tau_\rho}$ for some $\rho\in(\Bbbk^\times)^n$.
\end{enumerate}
\end{enumerate}
\end{proposition}

\begin{proof}
In $A_1^{\tau_\rho}$ we have $x_i\star x_j=\rho_jx_ix_j$, hence $x_j\star x_i=(\rho_i/\rho_j)\,x_i\star x_j$, and $x_i^{\star r_i}=\rho_i^{r_i(r_i-1)/2}x_i^{r_i}=0$. So $x_i\mapsto x_i$ defines a surjective graded homomorphism $A_q\to A_1^{\tau_\rho}$, which is bijective since both algebras have dimension $r_1\cdots r_n$. This proves (1), and (2) is the case $\rho=(q_{12},1)$. In (3), (iii) implies (i) trivially. If (ii) holds, set $\rho_1=1$ and $\rho_j=q_{1j}^{-1}$ for $j\geq 2$. Then $\rho_1/\rho_j=q_{1j}$, and $\rho_i/\rho_j=q_{1j}/q_{1i}=q_{ij}$ for $1<i<j$, so (iii) follows from (1). Assume (i), and let $f\colon A_q\to T^\tau$ be an isomorphism. Then $\sigma=f^{-1}\tau f$ is a graded automorphism of $A_q$, and $f$ is an isomorphism $(A_q)^{\sigma^{-1}}\to(T^\tau)^{\tau^{-1}}=T$. So $(A_q)^{\sigma^{-1}}$ is commutative, that is, $x_i\psi(x_j)=x_j\psi(x_i)$ for all $i,j$, where $\psi=\sigma^{-1}|_{A_q^1}$. Write $\psi(x_j)=\sum_ms_{mj}x_m$. Let $j$ and $k\neq j$ be given, and choose $i\notin\{j,k\}$, which is possible because $n\geq 3$. In $x_i\psi(x_j)=\sum_ms_{mj}x_ix_m$, the basis monomial $x^{e_i+e_k}$ only occurs in the term $m=k$, with a nonzero coefficient, and it does not occur in $x_j\psi(x_i)=\sum_ms_{mi}x_jx_m$ since $j\notin\{i,k\}$. Hence $s_{kj}=0$. So $\psi(x_j)=s_jx_j$ with $s_j\neq 0$, and for $i<j$ the identity $s_jx_ix_j=s_ix_jx_i=s_iq_{ij}x_ix_j$ gives $q_{ij}=s_j/s_i$. This implies (ii).
\end{proof}

For skew polynomial rings over an algebraically closed field, the equivalence of (3)(ii) and (3)(iii) is due to Nafari and Vancliff \cite[Lemma 2.2]{NV15}. Proposition \ref{YAMba9tgi} is its truncated form, with an arbitrary commutative algebra $T$ in (3)(i).

Now let $\Bbbk=\mathbb{R}$. We call $q$ a \emph{positive coboundary} if $q_{ij}>0$ and $q_{ij}q_{jl}=q_{il}$ for all $i<j<l$. Every positive $q$ is a positive coboundary when $n=2$. For a positive coboundary, the vector $\rho$ constructed in the proof of Proposition \ref{YAMba9tgi} has positive entries. Let $K\subseteq A_1^1$ be the cone of the elements $\sum_ic_ix_i$ with all $c_i>0$, and let $Q_1(u,v)=\deg(uv)$, where $\deg(x^{r-1})=1$. Since $A_1$ is the cohomology ring of $\mathbb{P}^{r_1-1}\times\cdots\times\mathbb{P}^{r_n-1}$, which is entirely of Hodge type $(p,p)$, and $K$ is contained in its K\"ahler cone, $(A_1,Q_1)$ is a Lefschetz module of degree $d$ over $(A_1,K)$ \cite[Section 1]{AHL}, \cite[Chapter 3]{Huy05}.

\begin{theorem}\label{YAMbau5bh}
Let $q$ be a positive coboundary, choose $\rho\in\mathbb{R}_{>0}^n$ with $q_{ij}=\rho_i/\rho_j$, and identify $A_q$ with $A_1^{\tau_\rho}$ by Proposition \ref{YAMba9tgi}. Let $Q_q(u,v)=\deg\big(\tau_\rho^{-|u|}(u)\,\tau_\rho^{-|v|}(v)\big)$, the product being taken in $A_1$.
\begin{enumerate}[label=(\arabic*)]
\item The regular module $A_q$ with the form $Q_q$ is a $\tau_\rho$-twisted Lefschetz module of degree $d$ over $(A_q,\tau_\rho,K)$.
\item For every subset $I\subseteq\{1,\dots,n\}$, the conclusions of Theorem \ref{YAMb8afpk} hold for the regular module $A_q$ and the subalgebra generated by $\{x_i : i\in I\}$.
\end{enumerate}
\end{theorem}

\begin{proof}
Since $\rho_i>0$, we have $\tau_\rho(K)=K$. Part (1) is Theorem \ref{YAMb4om3w} applied to $M=A_1$ with $\tau_M=\tau_\rho$, since $M^\tau$ is then the regular module $A_1^{\tau_\rho}=A_q$. For (2), the subalgebra $B$ of $A_1$ generated by the $x_i$ with $i\in I$ is generated by elements of the closure of $K$ and satisfies $\tau_\rho(B)=B$, and $B^{\tau_\rho}$ is the subalgebra of $A_q$ generated by the same elements. Theorem \ref{YAMb8afpk} applies to $(A_1)_{\tau_\rho}$, which is isomorphic to the regular module $A_q$ by Lemma \ref{YAMb38hyf}(4).
\end{proof}

\subsection{Hard Lefschetz through quantum \texorpdfstring{$\mathfrak{sl}_2$}{sl2}}\label{YAMbhbrpo}

Positive coboundaries form a subvariety of dimension $n-1$ in the space of parameters. We now prove the hard Lefschetz property for another class of parameters, which is not covered by Proposition \ref{YAMba9tgi} when $n\geq 3$. The argument rests on a single Ore extension step. For a graded algebra $R'$ and $\lambda\in\Bbbk^\times$, let $\sigma_\lambda$ be the graded automorphism $c\mapsto\lambda^{|c|}c$ of $R'$.

\begin{theorem}\label{YAMbblv0p}
Let $\Bbbk$ be a field of characteristic zero, let $R'=\bigoplus_{i=0}^{d'}R'^i$ be a finite-dimensional graded $\Bbbk$-algebra, and let $\ell'\in R'^1$ be such that $\ell'^{d'-2i}\colon R'^i\to R'^{d'-i}$ is an isomorphism for all $i\leq d'/2$. Let $\lambda\in\Bbbk^\times$ be either $1$ or not a root of unity, let $e\geq 1$, and let $R=R'[t;\sigma_\lambda]/(t^e)$ with $|t|=1$. Then for every nonzero $c\in\Bbbk$, the element $\ell=\ell'+ct$ satisfies $\ell^{D-2k}\colon R^k\xrightarrow{\sim}R^{D-k}$ for all $k\leq D/2$, where $D=d'+e-1$.
\end{theorem}

\begin{proof}
The grading of $R'$ extends to $R'[t;\sigma_\lambda]$ with $|t|=1$, since $\sigma_\lambda$ preserves degrees (Subsection \ref{YAMzkw95r}). Since $t^ea=\lambda^{e|a|}at^e$, the element $t^e$ is a homogeneous normal element of $R'[t;\sigma_\lambda]$, so $R=\bigoplus_{0\leq j<e}R't^j$. Let $W=\Bbbk[t]/(t^e)$. Under the linear isomorphism $R\simeq R'\otimes W$, $at^j\mapsto a\otimes t^j$, we have $\ell'(at^j)=(\ell'a)t^j$ and $t(at^j)=\lambda^{|a|}at^{j+1}$. Hence left multiplication by $\ell$ is
\begin{align*}
L_\ell=L_{\ell'}\otimes 1+c\,\lambda^{\deg}\otimes T,
\end{align*}
where $L_{\ell'}$ is left multiplication by $\ell'$ on $R'$, $T$ is multiplication by $t$ on $W$, and $\lambda^{\deg}$ acts on $R'^i$ by $\lambda^i$. The claim concerns ranks of matrices, so we may replace $\Bbbk$ by a finite extension and assume that $\lambda=v^2$ for some $v\in\Bbbk$, with $v=1$ if $\lambda=1$. If $\lambda\neq 1$, then $v$ is not a root of unity. By Lemma \ref{YAMb6b9m8}(1) applied to the maps $u_i=L_{\ell'}$, the space $R'$ is the direct sum of the strings $\operatorname{span}(p,\ell'p,\dots,\ell'^{m}p)$, where $p$ runs over a basis of $\ker(\ell'^{d'-2i+1})\cap R'^i$ for $i\leq d'/2$, $m=d'-2i$, and the vectors $\ell'^sp$ for $0\leq s\leq m$ are linearly independent.

Assume first that $\lambda\neq 1$. Let $U$ be the algebra $U_v(\mathfrak{sl}_2)$ with generators $E,F,K^{\pm 1}$ and relations $KEK^{-1}=v^2E$, $KFK^{-1}=v^{-2}F$ and $EF-FE=(K-K^{-1})/(v-v^{-1})$, and let $[m]=(v^m-v^{-m})/(v-v^{-1})$, which is nonzero for $m\geq 1$. On a string as above, put $w_s=\gamma_s\ell'^{m-s}p$ with $\gamma_0=1$ and $\gamma_s=[m][m-1]\cdots[m-s+1]$, so that $\ell'w_s=[m-s+1]w_{s-1}$. We let $E$ act by $L_{\ell'}$, and we set $Fw_s=[s+1]w_{s+1}$, with $w_{m+1}=0$, and $Kw_s=v^{m-2s}w_s$. The identity $[s+1][m-s]-[s][m-s+1]=[m-2s]$ shows that this defines a $U$-module structure on the string. Since $w_s$ has degree $i+m-s$ and $m=d'-2i$, the element $K$ acts on $R'^{i'}$ by $v^{2i'-d'}$ for every $i'$. The same construction for $W$ and $T$, followed by multiplying the actions of $E$ and $F$ by $c\,v^{d'}$ and by its inverse, makes $W$ a $U$-module with $E$ acting by $c\,v^{d'}T$ and $K$ acting by $v^{2j-(e-1)}$ on $t^j$. On $R'\otimes W$ the formulas
\begin{align*}
E\mapsto E\otimes 1+K\otimes E,\qquad F\mapsto F\otimes K^{-1}+1\otimes F,\qquad K^{\pm1}\mapsto K^{\pm 1}\otimes K^{\pm1}
\end{align*}
define a $U$-module structure, given by the comultiplication of $U$ \cite[Section 3.1]{Jan96}. Since $\lambda^{\deg}=v^{d'}K$ on $R'$, the element $E$ acts on $R'\otimes W$ by $L_\ell$, and $K$ acts on $R^k$ by $v^{2k-D}$. Because $v$ is not a root of unity, $R^k$ is exactly the $v^{2k-D}$-eigenspace of $K$. In particular, $R'\otimes W$ is the direct sum of its weight spaces. By \cite[Theorem 2.9]{Jan96}, it is a direct sum of simple modules, and by \cite[Theorem 2.6]{Jan96} each of them is isomorphic to some $L(n,\pm)$. Only $L(n,+)$ occurs, since the eigenvalues of $K$ are integral powers of $v$ and $-1$ is not a power of $v$. In $L(n,+)$, with the basis $m_0,\dots,m_n$ of \cite[Theorem 2.6]{Jan96}, the operator $E^{D-2k}$ maps the $v^{2k-D}$-eigenspace of $K$ to the $v^{D-2k}$-eigenspace, with a coefficient which is a product of quantum integers $[s]$ with $1\leq s\leq n$, and both eigenspaces have the same dimension $0$ or $1$. Hence $E^{D-2k}=L_\ell^{D-2k}$ maps $R^k$ isomorphically onto $R^{D-k}$.

Assume now that $\lambda=1$, so that $t$ is central and $R\simeq R'\otimes_\Bbbk W$ as graded algebras. The construction above, with the integers $m$ in place of the quantum integers $[m]$ and with $K$ replaced by an operator $h$ with $hw_s=(m-2s)w_s$, makes $R'$ and $W$ modules over the Lie algebra $\mathfrak{sl}_2$, whose raising operator, again denoted $E$, acts by $L_{\ell'}$ on $R'$ and by $cT$ on $W$. On $R'\otimes W$, the operator $E$ acts by $L_{\ell'}\otimes1+1\otimes cT=L_\ell$, and $h$ acts on $R^k$ by $2k-D$. Since finite-dimensional $\mathfrak{sl}_2$-modules are semisimple in characteristic zero, $E^{D-2k}$ maps the weight space of weight $2k-D$ isomorphically onto the weight space of weight $D-2k$. For commutative $R'$, this case is \cite[Proposition 3.4]{HW07}.
\end{proof}

\begin{corollary}\label{YAMbcbfno}
Let $\Bbbk$ be a field of characteristic zero and assume that there are $\lambda_2,\dots,\lambda_n\in\Bbbk^\times$, each equal to $1$ or not a root of unity, such that $q_{ij}=\lambda_j$ for all $i<j$. Then every $\ell=\sum_ic_ix_i$ with all $c_i\neq 0$ satisfies the hard Lefschetz property on $A_q$. This applies when all the $q_{ij}$ are equal to some $\lambda$ that is $1$ or not a root of unity, and to every $A_q$ with $n=2$ and $q_{12}$ equal to $1$ or not a root of unity.
\end{corollary}

\begin{proof}
Let $A^{(m)}$ be the subalgebra of $A_q$ generated by $x_1,\dots,x_m$. It has the ordered monomials in $x_1,\dots,x_m$ as a basis, and $x_ma=\lambda_m^{|a|}ax_m$ for $a\in A^{(m-1)}$. Hence the natural surjection $A^{(m-1)}[t;\sigma_{\lambda_m}]/(t^{r_m})\to A^{(m)}$, $t\mapsto x_m$, is bijective by comparing dimensions. By the reduction at the end of Subsection \ref{YAMbgwwqc}, it suffices to treat $\ell=x_1+\cdots+x_n$. The claim follows from Theorem \ref{YAMbblv0p} by induction on $m$, starting from $A^{(1)}=\Bbbk[x_1]/(x_1^{r_1})$.
\end{proof}

After renumbering the variables, Corollary \ref{YAMbcbfno} applies whenever the variables can be ordered so that each $x_m$ skew-commutes with all the previous ones with a common parameter. Theorem \ref{YAMbblv0p} can also be applied on top of Theorem \ref{YAMbau5bh}, adjoining to a coboundary $A_q$ a variable which $\lambda$-commutes with all the others. Over an algebraically closed field of characteristic zero, and for gradings in which every Ore variable is homogeneous, we showed in \cite[Theorem D and Proposition 6.1]{AE26} that the covariant rings of the dual reflection groups of iterated graded Ore extensions are iterated extensions of the kind considered in Theorem \ref{YAMbblv0p}. Theorem \ref{YAMbblv0p} applies to those steps in which the induced automorphism of the covariant ring is of the form $\sigma_\lambda$.

\begin{proof}[\normalfont\bfseries Proof of Theorem \ref{YAMintroD}]
Part (1) is Theorem \ref{YAMbau5bh}. Part (2) is Corollary \ref{YAMbcbfno} for $\Bbbk=\mathbb{R}$, since $1$ and $-1$ are the only real roots of unity.
\end{proof}

\begin{example}\label{YAMbcf07u}
Let $n=3$ and $r=(2,2,2)$. The coefficient of $x_1x_2x_3$ in $\ell^3$ is the sum over the orderings of $x_1,x_2,x_3$ of the products of the $q_{ij}$ over the inverted pairs, and the matrix of $\ell\colon A_q^1\to A_q^2$ in the bases $(x_1,x_2,x_3)$ and $(x_1x_2,x_1x_3,x_2x_3)$ is computed from \eqref{YAMb9sxme}. We obtain
\begin{align*}
\Delta_0(q)&=1+q_{12}+q_{23}+q_{12}q_{13}+q_{13}q_{23}+q_{12}q_{13}q_{23},\\
\Delta_1(q)&=-(q_{13}+q_{12}q_{23}).
\end{align*}
So $\ell$ satisfies the hard Lefschetz property if and only if $\Delta_0(q)\Delta_1(q)\neq 0$. This holds for all positive $q$. Among real parameters it fails, for instance, at $q_{12}=q_{23}=1$, $q_{13}=-1$. When $q_{13}=q_{23}=\lambda$, we get $\Delta_0=(1+q_{12})(1+\lambda+\lambda^2)$ and $\Delta_1=-\lambda(1+q_{12})$, which vanish exactly when $q_{12}=-1$ or $\lambda$ is a primitive cube root of unity, in accordance with Corollary \ref{YAMbcbfno}.
\end{example}

For $n=2$ and arbitrary $q=q_{12}\in\mathbb{C}^\times$, Corollary \ref{YAMbcbfno} shows that the hard Lefschetz property can only fail at roots of unity other than $1$. In degree zero the obstruction is explicit.

\begin{proposition}\label{YAMbd6fle}
Let $n=2$, $\Bbbk=\mathbb{C}$, $q=q_{12}$ and $\ell=x_1+x_2$.
\begin{enumerate}[label=(\arabic*)]
\item $\ell^d=\binom{d}{r_1-1}_qx_1^{r_1-1}x_2^{r_2-1}$, where $\binom{d}{r_1-1}_q$ is the Gaussian binomial coefficient. Hence $\ell^d=0$ if and only if $q$ is a root of the polynomial $\binom{d}{r_1-1}_q$.
\item If $q=-1$ and $r_1,r_2$ are both even, then $\ell^d=0$, and the hard Lefschetz property fails.
\end{enumerate}
\end{proposition}

\begin{proof}
In the algebra $\Bbbk\langle x_1,x_2\rangle/(x_2x_1-qx_1x_2)$, the $q$-binomial formula \cite[Section IV.2]{Kas95} gives $(x_1+x_2)^m=\sum_h\binom{m}{h}_qx_1^hx_2^{m-h}$. This proves (1). For (2), $\ell^2=x_1^2+x_2^2$ when $q=-1$, and $x_1^2,x_2^2$ are central. Since $d$ is even, $\ell^d=\sum_h\binom{d/2}{h}x_1^{2h}x_2^{d-2h}$, which has no term $x_1^{r_1-1}x_2^{r_2-1}$ because $r_1-1$ is odd.
\end{proof}

\begin{remark}\label{YAMbd8dud}
For $2\leq r_1\leq r_2\leq 6$ we computed all determinants $\Delta_k(q)$ as polynomials in $q$. In each case $\Delta_k(q)$ is, up to sign, a power of $q$ times a product of cyclotomic polynomials $\Phi_m$ with $m\geq2$. So its nonzero roots are roots of unity different from $1$, in agreement with Corollary \ref{YAMbcbfno}. The factor $\Phi_2=1+q$ occurs if and only if $r_1$ and $r_2$ are both even, so in this range the hard Lefschetz property at $q=-1$ holds exactly when $r_1$ or $r_2$ is odd. For instance $\Delta_1(q)=q^2\Phi_4(q)^2\Phi_5(q)$ for $r=(4,4)$. For real $q$ and $n=2$, Corollary \ref{YAMbcbfno} shows that the hard Lefschetz property holds for all $q\neq -1$, since $\pm1$ are the only real roots of unity, and the twisted K\"ahler package of Theorem \ref{YAMbau5bh} holds for all $q>0$ by Proposition \ref{YAMba9tgi}(2).
\end{remark}

\subsection{Covariant rings of dual reflection groups}\label{YAMbi4p40}

Following \cite[Definition 0.1]{KKZ17}, a finite group $G$ is a dual reflection group for a noetherian Artin--Schelter regular domain $S$ generated in degree one if the Hopf algebra $\Bbbk^G$ acts homogeneously and inner faithfully on $S$, and the fixed subring, which is the identity component $S_e$ of the corresponding $G$-grading, is again Artin--Schelter regular. For the action of $\Bbbk^G$, inner faithfulness \cite[Definition 1.0.1]{GKMV26} means that the $G$-degrees of homogeneous generators of $S$ generate $G$. Indeed, the Hopf quotients of $\Bbbk^G$ are the algebras $\Bbbk^{G'}$ for the subgroups $G'$ of $G$, and the action factors through $\Bbbk^{G'}$ exactly when all these degrees lie in $G'$ (see also \cite[Section 2.1]{GKMV26}). The covariant ring is $S^{\mathrm{cov}}=S/SS_e^{+}$, where $S_e^+$ is the part of positive degree of $S_e$. By \cite[Theorem 3.5(2)]{KKZ17} and its proof, $SS_e^+=S_e^+S$ is a two-sided ideal, and $S^{\mathrm{cov}}$ is a Frobenius algebra of dimension $|G|$ by \cite[Theorem 0.4(1)]{KKZ17}.

Let $S=\Bbbk_q[x_1,\dots,x_n]$ be the skew polynomial ring with relations $x_jx_i=q_{ij}x_ix_j$ for $i<j$. It is a noetherian Artin--Schelter regular domain generated in degree one, with basis the ordered monomials. Let $r_1,\dots,r_n\geq 2$, let $G=\mathbb{Z}/r_1\times\cdots\times\mathbb{Z}/r_n$ with standard generators $g_1,\dots,g_n$, and give $x^\beta$ the $G$-degree $\sum_i\beta_ig_i$.

Over an algebraically closed field of characteristic zero, we proved the next proposition in \cite[Corollary 5.9 and Example 6.8]{AE26}, where the relations are written $x_ix_j=q_{ij}x_jx_i$. We include the short argument, since it works over every field, in particular over $\mathbb{R}$.

\begin{proposition}\label{YAMbdkyay}
In this situation $G$ is a dual reflection group for $S$. The identity component $S_e$ is the skew polynomial ring generated by $x_1^{r_1},\dots,x_n^{r_n}$, with relations $x_j^{r_j}x_i^{r_i}=q_{ij}^{r_ir_j}x_i^{r_i}x_j^{r_j}$. We have $SS_e^+=\sum_iSx_i^{r_i}$, and $S^{\mathrm{cov}}$ is the truncated quantum affine space $A_q$ with $r=(r_1,\dots,r_n)$.
\end{proposition}

\begin{proof}
The relations are homogeneous for the $G$-grading, and the degrees $g_i$ of the generators generate $G$. A monomial $x^\beta$ has degree $e$ if and only if $r_i$ divides $\beta_i$ for all $i$, so $S_e$ is spanned by the ordered products of powers of the $x_i^{r_i}$. These elements satisfy the displayed relations, and the homomorphism from the skew polynomial ring on generators $y_i$ of degree $r_i$ to $S_e$ sending $y_i$ to $x_i^{r_i}$ maps the basis of ordered monomials bijectively onto that of $S_e$. The Koszul complex of the skew polynomial ring on generators $y_i$ of degree $r_i$ is a free resolution of the trivial module of length $n$, and its dual is the Koszul complex of the trivial right module shifted by $r_1+\cdots+r_n$, so this ring is Artin--Schelter regular of dimension $n$. So $G$ is a dual reflection group. Each $x_i^{r_i}$ is normal, and every monomial of positive degree in $S_e$ is divisible by some $x_i^{r_i}$, so $SS_e^+=\sum_iSx_i^{r_i}$ is the two-sided ideal generated by the $x_i^{r_i}$. The quotient is $A_q$ by definition.
\end{proof}

By Proposition \ref{YAMbdkyay}, Theorem \ref{YAMbau5bh} and Corollary \ref{YAMbcbfno} are statements about the covariant rings $S^{\mathrm{cov}}$ of these groups.

\begin{example}\label{YAMbe29gd}
Let $q$ be a positive coboundary, $\rho$ as in Theorem \ref{YAMbau5bh}, and let $B$ be the subalgebra generated by $x_1$, so that $B^{\tau_\rho}$ is the subalgebra of $A_q$ generated by $x_1$. In the regular module $A_q$, left multiplication by $x_1$ sends $x^\beta$ to $x^{\beta+e_1}$ by \eqref{YAMb9sxme}. Each homogeneous component of the grading of $A_q$ by $G=\prod_i\mathbb{Z}/r_i$ of Proposition \ref{YAMbdkyay} is spanned by a single ordered monomial, and the left multiplications by the $x_i$ act between these components with the coefficients of \eqref{YAMb9sxme}. Hence
\begin{align*}
A_q=\bigoplus_{\beta'}B^{\tau_\rho}x^{(0,\beta')},\qquad B^{\tau_\rho}x^{(0,\beta')}\simeq B^{\tau_\rho}[-|\beta'|]\simeq B^{\tau_\rho}\langle|\beta'|\rangle,
\end{align*}
where $\beta'$ runs over $\prod_{i\geq 2}\{0,\dots,r_i-1\}$. There is a single indecomposable $N'=B^{\tau_\rho}$ with $d(N')=r_1-1$, and $m(N',k)$ is the coefficient of $s^k$ in $\prod_{i\geq 2}(1+s+\cdots+s^{r_i-1})$. The perverse filtration is $P_j=\operatorname{span}\{x^\beta : r_1-1+2(\beta_2+\cdots+\beta_n)\leq j\}$, $\mathrm{Gr}^{\bullet,j}\neq 0$ exactly for $j=r_1-1+2k$ with $0\leq k\leq d-r_1+1$, and the symmetry and unimodality of $k\mapsto m(N',k)$, given by \cite[Corollary 1.8]{AHL}, is that of the coefficients of a product of polynomials $1+s+\cdots+s^{r_i-1}$. For the subalgebra $B$ generated by $x_1$ and $x_2$, the filtration is $P_j=\operatorname{span}\{x^\beta : r_1+r_2-2+2(\beta_3+\cdots+\beta_n)\leq j\}$. In this case the twisted formula of Proposition \ref{YAMb6gt6m} uses the powers $(c_1x_1+c_2x_2)^e$ computed in $A_q$, which are $q_{12}$-binomial expansions and correspond to mixed products in $A_1$. We checked in exact arithmetic, for $r\in\{(3,2,3),(2,3,2),(3,3,2),(2,4,3)\}$ and several positive $\rho$ and $c$, that this formula reproduces the filtration above.
\end{example}

\subsection{A nonabelian example}\label{YAMbi65fd}

By \cite[Example 3.7]{KKZ17}, the dihedral group $D_8=\langle g,h\rangle$ of order $8$ is a dual reflection group for
\begin{align*}
S=\Bbbk\langle x,y,z\rangle/(zx-\nu xz,\ yx-azy,\ yz-xy),\qquad \nu^2=1,\ a\in\Bbbk^\times,
\end{align*}
with $D_8$-degrees $g$, $gh$, $gh^2$ for $x$, $y$, $z$, basis $\{x^iz^jy^k\}$ and $S_e=\Bbbk[x^2,z^2][y^2;\sigma^2]$, where $\sigma(x)=az$, $\sigma(z)=x$, so that $yf=\sigma(f)y$ for $f\in\Bbbk\langle x,z\rangle$. Since $S_e$ is generated by $x^2,z^2,y^2$, we have $S^{\mathrm{cov}}=S/(x^2,y^2,z^2)$, with basis $x^iz^jy^k$ for $i,j,k\in\{0,1\}$. We write $R=S^{\mathrm{cov}}$ and take $\Bbbk=\mathbb{R}$.

\begin{proposition}\label{YAMbea3ge}
Let $R$ be as above.
\begin{enumerate}[label=(\arabic*)]
\item The assignment $\sigma(x)=az$, $\sigma(z)=x$, $\sigma(y)=y$ defines a graded automorphism of $R$, the algebra $T=R^{\sigma^{-1}}$ is commutative, and $T\simeq\mathbb{R}[x,y,z]/(xz,\ z^2-(\nu/a)x^2,\ y^2)$. Thus $R=T^\sigma$ is a Zhang twist of a commutative algebra.
\item If $\nu/a<0$, then $T$ is isomorphic to $H^{2\bullet}((\mathbb{P}^1)^3;\mathbb{R})=\mathbb{R}[h_1,h_2,h_3]/(h_1^2,h_2^2,h_3^2)$. If $\nu/a>0$, no element of $T^1$ satisfies the hard Lefschetz property and the Hodge--Riemann relations for any nonzero $T$-invariant symmetric form satisfying the degree orthogonality relations.
\item For $\ell=\alpha x+\beta y+\gamma z$, we have $\ell^3=\beta\big(a\alpha^2+(1+\nu)(1+a\nu)\alpha\gamma+\nu\gamma^2\big)xzy$, and the determinant of $\ell\colon R^1\to R^2$ in the bases $(x,y,z)$ and $(xy,xz,zy)$ is $\beta(a\alpha^2+\nu\gamma^2)$. In particular, if $\nu=1$ and $a>0$, every $\ell$ in the $\sigma$-stable cone $\{\alpha,\beta,\gamma>0\}$ satisfies the hard Lefschetz property on $R$.
\item Let $\nu=a=1$ and $\ell=x+y+z$. Up to a nonzero scalar, the only symmetric form on $R$ satisfying (Z1) for $\sigma$ and the degree orthogonality relations is $Q^\sigma(u,v)=Q_T(\sigma^{-|u|}(u),\sigma^{-|v|}(v))$, where $Q_T(u,v)$ is the coefficient of $xzy$ in the product of $u$ and $v$ in $T$. We have $Q^\sigma(1,\ell^3)=6$, and the form $-Q^\sigma(u,\ell u)$ on the primitive subspace $\ker(\ell^2)\cap R^1=\operatorname{span}(x-y,x-z)$ is indefinite. Hence the twisted Hodge--Riemann relations fail for $\ell$ and every such form.
\end{enumerate}
\end{proposition}

\begin{proof}
For (1), $\sigma$ extends to a graded automorphism of the free algebra, and it maps $zx-\nu xz$ to $a(xz-\nu zx)$, which lies in the ideal of relations since $\nu^2=1$. It maps $yx-azy$ to $a(yz-xy)$, $yz-xy$ to $yx-azy$, and $x^2,y^2,z^2$ to $a^2z^2,y^2,x^2$. So $\sigma$ induces a graded automorphism of $R$. In $T$, with product $u\star v=u\sigma^{-|u|}(v)$ and $\sigma^{-1}(x)=z$, $\sigma^{-1}(z)=a^{-1}x$, we compute
\begin{align*}
&x\star x=xz,\qquad z\star z=a^{-1}zx=(\nu/a)\,xz,\qquad y\star y=y^2=0,\qquad x\star z=a^{-1}x^2=0,\\
&z\star x=z^2=0,\qquad y\star x=yz=xy=x\star y,\qquad y\star z=a^{-1}yx=zy=z\star y.
\end{align*}
So the generators of $T$ commute, $T$ is commutative, and $T$ is a quotient of $\mathbb{R}[x,y,z]/(xz,z^2-(\nu/a)x^2,y^2)$. Both algebras have dimension $8$, hence they are isomorphic. Finally $T^\sigma=(R^{\sigma^{-1}})^\sigma=R$.

For (2), all products are taken in $T$. If $\nu/a=-\mu^2$ with $\mu>0$, the elements $h_1=(x+\mu^{-1}z)/2$, $h_2=(x-\mu^{-1}z)/2$ and $h_3=y$ satisfy $h_1^2=h_2^2=h_3^2=0$ and generate $T$, and $h_1h_2h_3\neq 0$, which gives the isomorphism by comparing dimensions. If $\lambda=\nu/a>0$, the invariant symmetric forms satisfying the degree orthogonality relations are $Q_s(u,v)=s\phi(uv)$, where $\phi$ is the coefficient of $x^2y$ and $s\in\mathbb{R}^\times$. For $u=\alpha x+\beta y+\gamma z$ and $\ell=\alpha_0x+\beta_0y+\gamma_0z$, we get $\phi(\ell^3)=3\beta_0(\alpha_0^2+\lambda\gamma_0^2)$, and $\phi(u^2\ell)$ is the quadratic form in $(\alpha,\beta,\gamma)$ with Gram matrix
\begin{align*}
\begin{pmatrix}\beta_0&\alpha_0&0\\ \alpha_0&0&\lambda\gamma_0\\ 0&\lambda\gamma_0&\lambda\beta_0\end{pmatrix},\qquad\text{of determinant }-\lambda\beta_0(\alpha_0^2+\lambda\gamma_0^2).
\end{align*}
If $\ell$ satisfies the hard Lefschetz property and the Hodge--Riemann relations for $Q_s$, then $s\phi(\ell^3)>0$, so $s\beta_0>0$. Moreover the primitive subspace $\ker(\ell^2)\cap T^1$ is the $Q_s(-,\ell-)$-orthogonal of $\ell$, and $-Q_s(u,\ell u)$ is positive definite on it while $Q_s(\ell,\ell^2)>0$. So the form $s\phi(u^2\ell)$ has signature $(1,2)$ and its determinant $-s^3\lambda\beta_0(\alpha_0^2+\lambda\gamma_0^2)$ is positive, that is, $s\beta_0<0$. This is a contradiction.

For (3), the products of the generators in $R$ are $xy$, $xz$, $yx=azy$, $yz=xy$, $zx=\nu xz$, $zy$, and $x\cdot zy=xzy$, $y\cdot xz=a\nu\,xzy$, $z\cdot xy=\nu\,xzy$, all other products of a generator with $xy,xz,zy$ being zero. Hence
\begin{align*}
\ell^2=\beta(\alpha+\gamma)xy+\beta(a\alpha+\gamma)zy+(1+\nu)\alpha\gamma\,xz,
\end{align*}
and multiplying by $\ell$ gives the formula for $\ell^3$. The matrix of $\ell\colon R^1\to R^2$ has columns $\ell x=\nu\gamma\,xz+a\beta\,zy$, $\ell y=\alpha\,xy+\gamma\,zy$, $\ell z=\beta\,xy+\alpha\,xz$, and its determinant is $\beta(a\alpha^2+\nu\gamma^2)$. For $\nu=1$ and $a>0$, both quantities are positive on the cone $\{\alpha,\beta,\gamma>0\}$, which is $\sigma$-stable since $\sigma(\alpha x+\beta y+\gamma z)=\gamma x+\beta y+a\alpha z$.

For (4), the regular module $R=T^\sigma$ is $M^\tau$ for $M=T$ and $\tau=\tau_M=\sigma$, so by Lemma \ref{YAMb38hyf}(4) and Lemma \ref{YAMb3aq6l}, the forms satisfying (Z1) correspond to the $T$-invariant forms on $T$, which satisfy the degree orthogonality relations exactly when they are multiples of $Q_T$, since $T$ is a commutative Frobenius algebra with $T^3=\mathbb{R}\,xzy$. The numerical values are an exact computation in the basis $x^iz^jy^k$.
\end{proof}

\begin{remark}\label{YAMbecve6}
Let $\nu/a<0$ and $s=|a|^{1/2}$. With the generators $h_1,h_2,h_3$ of the proof of Proposition \ref{YAMbea3ge}(2), the automorphism $\sigma$ of $T$ acts on the coefficients of $c_1h_1+c_2h_2+c_3h_3$ by $(c_1,c_2,c_3)\mapsto(-sc_2,sc_1,c_3)$ if $\nu=1$, and by $(c_1,c_2,c_3)\mapsto(sc_1,-sc_2,c_3)$ if $\nu=-1$. The elements of $T^1$ satisfying the hard Lefschetz property and the Hodge--Riemann relations for $Q_T$ form the union of the open orthants with $c_1c_2c_3$ of a fixed sign, the sign of $Q_T(1,h_1h_2h_3)$, and for $-Q_T$ the opposite sign. In both cases $\sigma$ exchanges the two sets, so there is no nonempty $\sigma$-stable cone $K_T$ for which $(T,\pm Q_T)$ is a Lefschetz module over $(T,K_T)$, and Theorem \ref{YAMb4om3w} does not apply to $R=T^\sigma$. Independently of the sign of $\nu/a$, we also tested the twisted relations in exact arithmetic. The twisted hard Lefschetz property holds for generic $\ell$ in all cases. With $\nu=-1$, the twisted Hodge--Riemann relations failed for each of the $1500$ random elements $\ell$ tested for each $a\in\{\pm 1,1/4,4\}$. On the other hand, for $\nu=a=1$ the element $\ell=x-y-z$ satisfies the twisted hard Lefschetz property and the twisted Hodge--Riemann relations for $Q^\sigma$, since $Q^\sigma(1,\ell^3)=2$ and $-Q^\sigma(u,\ell u)$ is positive definite on $\ker(\ell^2)\cap R^1$.
\end{remark}
\section{Ore-type operators and the relative \texorpdfstring{$\mathfrak{sl}_2$}{sl2}-action}\label{YAMcsect0}

In this section, we study linear operators of nonzero degree on a Lefschetz module and prove Theorem \ref{YAMintroE}. We first show that the relative hard Lefschetz theorem gives a relative $\mathfrak{sl}_2$-action on $\mathrm{Gr}$ which is linear over $B$. We then characterize the operators which shift the perverse filtration. Finally, we show that on the coinvariant algebra of a finite Coxeter group the Demazure operator of a simple reflection induces the lowering operator of this action, and we describe the algebra generated by the multiplications and the Demazure operators. Throughout, $(M,Q)$, $B$ and the notation are as in Subsection \ref{YAMil65b4}.

\subsection{The relative \texorpdfstring{$\mathfrak{sl}_2$}{sl2}-action}\label{YAMcq4n8w}

A linear operator $X$ on $\mathrm{Gr}$ has bidegree $(p,q)$ if $X(\mathrm{Gr}^{i,j})\subseteq \mathrm{Gr}^{i+p,j+q}$ for all $i$ and $j$. For $a\in A^p$ the operator $a*$ has bidegree $(p,2p)$, and an element of $B^p$ acts on $\mathrm{Gr}$ with bidegree $(p,0)$. We write $h$ for the operator of bidegree $(0,0)$ acting on $\mathrm{Gr}^{\bullet,j}$ by the scalar $j-d$.

We use the basis $e,f,h$ of $\mathfrak{sl}_2$ with $[h,e]=2e$, $[h,f]=-2f$ and $[e,f]=h$. For $m\geq 0$, let $V(m)$ be the $\mathfrak{sl}_2$-module with basis $v_0,\dots,v_m$ and
\begin{align*}
e\,v_i=v_{i+1},\qquad f\,v_i=i(m-i+1)\,v_{i-1},\qquad h\,v_i=(2i-m)\,v_i,
\end{align*}
where $v_{-1}=v_{m+1}=0$. It is irreducible, the kernel of $f$ on $V(m)$ is $\mathbb{R}v_0$, and the kernel of $e$ is $\mathbb{R}v_m$, of weight $m\geq 0$. By complete reducibility, a weight vector of negative weight in a finite-dimensional $\mathfrak{sl}_2$-module which is annihilated by $e$ is zero.

We will use the following vanishing statement, in which $\mathcal{L}^n(B,K_B)$ is the category of Definition \ref{YAMaq81zv} for $C=B$ and $\theta=\mathrm{id}$. Let $Y$ be an indecomposable object of $\mathcal{L}^{n}(B,K_B)$ with $Y^0\neq 0$, let $m\geq 1$, and let $X$ be an object of $\mathcal{L}^{n-2m}(B,K_B)$ with $n\geq 2m$. Then every graded $B$-module homomorphism $Y[m]\to X$ is zero. Indeed, such a homomorphism is the same as a graded homomorphism $Y\to X[-m]$, and $X[-m]$ lies in $\mathcal{L}^{n}(B,K_B)$ by \cite[Proposition 6.4]{AHL}. By \cite[Proposition 6.1]{AHL} and the second of the formal implications listed after it, the kernel of $Y\to X[-m]$ is a summand of the indecomposable module $Y$. So the homomorphism is zero or injective, and it is not injective because $Y^0\neq 0$ while $(X[-m])^0=X^{-m}=0$.

We use this for $X=\mathrm{Gr}^{\bullet,j}$. By \cite[Corollary 1.6]{AHL}, $\mathrm{Gr}^{\bullet,j}$ is a direct sum of copies of the modules $N_\alpha[-k]$ with $d(\alpha)+2k=j$. Each $N_\alpha$ lies in $\mathcal{L}^{d(\alpha)}(B,K_B)$ by \cite[Theorems 1.3, 1.4 and 1.5]{AHL}, so $N_\alpha[-k]$ lies in $\mathcal{L}^{j}(B,K_B)$ by \cite[Proposition 6.4]{AHL}. Hence $\mathrm{Gr}^{\bullet,j}$ is an object of $\mathcal{L}^{j}(B,K_B)$.

Part (1) of the next theorem is the Jacobson--Morozov argument of Looijenga and Lunts \cite[Section 1]{LL97}, applied to the operator $\eta*$ on $\mathrm{Gr}$, which satisfies the hard Lefschetz property by \cite[Theorem 1.7]{AHL}. We include the short proof, since it also gives the bidegree of $f_\eta$ and its linearity over $B$.

\begin{theorem}\label{YAMcb8x1f}
Let $\eta\in K_{A/B}$.
\begin{enumerate}[label=(\arabic*)]
\item There is a unique linear operator $f_\eta$ on $\mathrm{Gr}$ of bidegree $(-1,-2)$ such that $[\eta*,f_\eta]=h$. The operators $\eta*$, $h$ and $f_\eta$ satisfy the relations of $e$, $h$ and $f$ in $\mathfrak{sl}_2$, they commute with the action of $B$, and $\overline{Q}(f_\eta x_1,x_2)=\overline{Q}(x_1,f_\eta x_2)$ for all $x_1,x_2\in \mathrm{Gr}$.
\item For $0\leq j\leq d$, we have $\mathrm{Prim}^{\bullet,j}_\eta=\mathrm{Gr}^{\bullet,j}\cap \ker f_\eta$, and the map
\begin{align*}
\bigoplus_{j=0}^{d}\mathrm{Prim}^{\bullet,j}_\eta\otimes V(d-j)\longrightarrow \mathrm{Gr},\qquad x\otimes v_i\longmapsto \eta^i*x,
\end{align*}
is an isomorphism of $B\otimes U(\mathfrak{sl}_2)$-modules, where $x\otimes v_i$ is placed in bidegree $(\deg x+i,j+2i)$.
\item Postcomposition with $\eta*$, $f_\eta$ and $h$ makes $V_\alpha=\bigoplus_k V_\alpha^k$ a finite-dimensional $\mathfrak{sl}_2$-module, on which $h$ acts on $V_\alpha^k$ by $d(\alpha)+2k-d$ and which commutes with the right action of $D_\alpha$. The map
\begin{align*}
\bigoplus_\alpha V_\alpha\otimes_{D_\alpha}N_\alpha\longrightarrow \mathrm{Gr},\qquad \varphi\otimes x\longmapsto \varphi(x),
\end{align*}
is an isomorphism of $B\otimes U(\mathfrak{sl}_2)$-modules, where $B$ acts on $N_\alpha$ and $U(\mathfrak{sl}_2)$ acts on $V_\alpha$.
\end{enumerate}
\end{theorem}

\begin{proof}
For $0\leq j\leq d$ and $0\leq i\leq d-j$, the map $\eta^i*$ is injective on $\mathrm{Gr}^{\bullet,j}$, because $\eta^{d-j}*$ is injective on $\mathrm{Gr}^{\bullet,j}$ by \cite[Theorem 1.7]{AHL}. Together with the Lefschetz decomposition \eqref{YAMkauk7v}, this shows that the map $\Phi$ of (2) is a linear isomorphism. The element $\eta^i*x$ lies in $\mathrm{Gr}^{\bullet,j+2i}$, on which $h$ acts by $2i-(d-j)$. For $x\in \mathrm{Prim}^{\bullet,j}_\eta$ we have $\eta^{d-j+1}*x=0$. Hence $\Phi$ intertwines $1\otimes e$ with $\eta*$ and $1\otimes h$ with $h$. We define $f_\eta=\Phi\circ(1\otimes f)\circ \Phi^{-1}$. Then $\eta*$, $h$ and $f_\eta$ satisfy the relations of $\mathfrak{sl}_2$, and $f_\eta$ has bidegree $(-1,-2)$ by the formula for $f$ on $V(m)$. Since $B$ commutes with $\eta*$ on $\mathrm{Gr}$, each $\mathrm{Prim}^{\bullet,j}_\eta$ is a $B$-submodule and $\Phi$ is $B$-linear for the action of $B$ on the first factor. Hence $f_\eta$ commutes with $B$, and $\Phi$ is an isomorphism of $B\otimes U(\mathfrak{sl}_2)$-modules.

Let $f'$ be another operator of bidegree $(-1,-2)$ with $[\eta*,f']=h$, and set $g=f_\eta-f'$. Then $[\eta*,g]=0$, and $[h,g]=-2g$ since $g$ has bidegree $(-1,-2)$. For the adjoint action of $(\eta*,h,f_\eta)$, the algebra $\operatorname{End}(\mathrm{Gr})$ is a finite-dimensional $\mathfrak{sl}_2$-module, and $g$ is a weight vector of weight $-2$ annihilated by $\eta*$. Hence $g=0$, which proves uniqueness.

The form $\overline{Q}$ on $\mathrm{Gr}$ is nondegenerate. For an operator $X$ on $\mathrm{Gr}$, let $X^\dagger$ be the operator with $\overline{Q}(x_1,Xx_2)=\overline{Q}(X^\dagger x_1,x_2)$, so that $(XY)^\dagger=Y^\dagger X^\dagger$. Since $\overline{Q}$ is invariant for the action $*$, we have $(\eta*)^\dagger=\eta*$. Since $\overline{Q}$ pairs $\mathrm{Gr}^{\bullet,j}$ with $\mathrm{Gr}^{\bullet,2d-j}$, we have $h^\dagger=-h$, and $f_\eta^\dagger$ has bidegree $(-1,-2)$. Applying ${}^\dagger$ to $[\eta*,f_\eta]=h$ gives $[f_\eta^\dagger,\eta*]=-h$, that is, $[\eta*,f_\eta^\dagger]=h$. By uniqueness, $f_\eta^\dagger=f_\eta$. This proves (1).

In $V(m)$ the kernel of $f$ is $\mathbb{R}v_0$. Under $\Phi$, the space $\mathrm{Gr}^{\bullet,j}$ corresponds to the sum of the spaces $\mathrm{Prim}^{\bullet,j'}_\eta\otimes v_i$ with $j'+2i=j$, and $f_\eta$ is injective on the summands with $i\geq 1$. Hence $\mathrm{Gr}^{\bullet,j}\cap\ker f_\eta$ corresponds to $\mathrm{Prim}^{\bullet,j}_\eta\otimes v_0$, which proves (2).

Let $X$ be one of $\eta*$, $f_\eta$, $h$, of bidegree $(p,2p)$ with $p\in\{1,-1,0\}$. For $\varphi\in V_\alpha^k$, the composition $X\circ\varphi$ is a graded $B$-module homomorphism $N_\alpha[-k-p]\to \mathrm{Gr}^{\bullet,d(\alpha)+2(k+p)}$, that is, an element of $V_\alpha^{k+p}$ when $k+p\geq 0$. When $k+p<0$, which happens only for $X=f_\eta$ and $k=0$, the composition is a graded homomorphism $N_\alpha[1]\to \mathrm{Gr}^{\bullet,d(\alpha)-2}$, and it vanishes by the vanishing statement above, applied with $n=d(\alpha)$ and $m=1$ (the target is zero if $d(\alpha)\leq 1$). The relations of $\mathfrak{sl}_2$ hold on $V_\alpha$ because they hold on $\mathrm{Gr}$, and postcomposition commutes with precomposition by $D_\alpha$. The map of (3) is bijective by \eqref{YAMvwzzut}, and it is equivariant since $X(\varphi(x))=(X\circ\varphi)(x)$. It is $B$-linear because each $\varphi$ is.
\end{proof}

In a finite-dimensional $\mathfrak{sl}_2$-module, $e^m$ maps the weight space of weight $-m$ isomorphically onto the weight space of weight $m$. Applied to $V_\alpha$, whose weight $-m$ space is $V_\alpha^k$ with $m=d-d(\alpha)-2k$, this recovers \cite[Corollary 1.8]{AHL}. Moreover, $V_\alpha$ is the direct sum over $0\leq k\leq(d-d(\alpha))/2$ of the modules $\ker(f_\eta|_{V_\alpha^k})\otimes V(d-d(\alpha)-2k)$. For the Fano plane, $B=\mathbb{R}[y_1]$ and $\eta=y_1+\cdots+y_7$ as in Example \ref{YAMax1n8d}, we get $\mathrm{Gr}\simeq\mathrm{Prim}^{\bullet,1}_\eta\otimes V(2)\oplus\mathrm{Prim}^{\bullet,2}_\eta\otimes V(1)\oplus\mathrm{Prim}^{\bullet,3}_\eta\otimes V(0)$, where the primitive subspaces have dimensions $2$, $3$ and $4$.

\begin{remark}\label{YAMd2080o}
The enveloping algebra $U(\mathfrak{sl}_2)$ is an iterated Ore extension. Let $\delta_1$ be the derivation of $\mathbb{R}[f]$ with $\delta_1(f)=-2f$, let $\sigma_2$ be the automorphism of $\mathbb{R}[f][h;\delta_1]$ with $\sigma_2(f)=f$ and $\sigma_2(h)=h-2$, and let $\delta_2$ be the $\sigma_2$-derivation with $\delta_2(f)=h$ and $\delta_2(h)=0$. Then $\mathbb{R}[f][h;\delta_1][e;\sigma_2,\delta_2]$ is generated by $e,f,h$ with the relations $hf=fh-2f$, $ef=fe+h$ and $eh=(h-2)e$, which are the defining relations of $U(\mathfrak{sl}_2)$. With $f$, $h$ and $e$ of degrees $-1$, $0$ and $1$, both steps are graded Ore extensions in the sense of Subsection \ref{YAMzkw95r}. So Theorem \ref{YAMcb8x1f} makes $\mathrm{Gr}$ a graded module over $B\otimes\mathbb{R}[f][h;\delta_1][e;\sigma_2,\delta_2]$, with $f$, $h$ and $e$ acting by $f_\eta$, $h$ and $\eta*$.
\end{remark}

We now consider the case of relative dimension one. We say that $\mathrm{Gr}$ has amplitude one if $\mathrm{Gr}^{\bullet,j}=0$ for $j\notin\{d-1,d+1\}$. Let $\Lambda_1$ be the algebra
\begin{align*}
\Lambda_1=\bigl(\mathbb{R}[\varepsilon]/(\varepsilon^2)\bigr)[t;\sigma,\delta]/(t^2),\qquad \sigma(\varepsilon)=-\varepsilon,\quad \delta(\varepsilon)=1.
\end{align*}
It is well defined. The automorphism $\sigma$ and the $\sigma$-derivation $\delta$ of $\mathbb{R}[\varepsilon]$ preserve the ideal $(\varepsilon^2)$, since $\sigma(\varepsilon^2)=\varepsilon^2$ and $\delta(\varepsilon^2)=\delta(\varepsilon)\varepsilon+\sigma(\varepsilon)\delta(\varepsilon)=0$. The element $t^2$ is central, since $t^2\varepsilon=t(-\varepsilon t+1)=-(-\varepsilon t+1)t+t=\varepsilon t^2$. So $(t^2)$ is spanned by the elements $\varepsilon^at^b$ with $b\geq 2$, and $\Lambda_1$ has basis $1,\varepsilon,t,\varepsilon t$. Sending $\varepsilon$ to $E_{21}$ and $t$ to $E_{12}$ defines a homomorphism $\Lambda_1\to\operatorname{Mat}_2(\mathbb{R})$, because $E_{12}E_{21}=E_{11}=-E_{21}E_{12}+1$. It is surjective, hence an isomorphism $\Lambda_1\simeq\operatorname{Mat}_2(\mathbb{R})$. For a Coxeter group of type $A_1$, the algebra $\Lambda_1$ is the algebra $\Lambda_s$ of Subsection \ref{YAMct5h9m}, with $\varepsilon=\omega_s$. The composition $U(\mathfrak{sl}_2)\to \operatorname{End}(V(1))\simeq\operatorname{Mat}_2(\mathbb{R})\simeq\Lambda_1$ sends $e$ to $\varepsilon$ and $f$ to $t$.

\begin{proposition}\label{YAMck2w7s}
Suppose that $\mathrm{Gr}$ has amplitude one, and let $\eta\in K_{A/B}$. Set $t_\eta=f_\eta$.
\begin{enumerate}[label=(\arabic*)]
\item The operator $t_\eta$ vanishes on $\mathrm{Gr}^{\bullet,d-1}$ and restricts on $\mathrm{Gr}^{\bullet,d+1}$ to the inverse of $\eta*\colon\mathrm{Gr}^{\bullet,d-1}\to \mathrm{Gr}^{\bullet,d+1}$. It is the unique operator of bidegree $(-1,-2)$ with $t_\eta\circ(\eta*)=\mathrm{id}$ on $\mathrm{Gr}^{\bullet,d-1}$.
\item We have $(\eta*)^2=0$, $t_\eta^2=0$ and $t_\eta\circ(\eta*)+(\eta*)\circ t_\eta=\mathrm{id}$. Sending $\varepsilon$ to $\eta*$ and $t$ to $t_\eta$ makes $\mathrm{Gr}$ a module over $B\otimes\Lambda_1$, isomorphic to $\mathrm{Gr}^{\bullet,d-1}\otimes\mathbb{R}^2$.
\item For $\eta'\in A^1$, let $\Psi_\eta(\eta')$ be the restriction of $t_\eta\circ(\eta'*)$ to $\mathrm{Gr}^{\bullet,d-1}$, a $B$-linear endomorphism of degree zero. Then $\eta'*x=\eta*\Psi_\eta(\eta')x$ for $x\in\mathrm{Gr}^{\bullet,d-1}$, and $\eta'*$ vanishes on $\mathrm{Gr}^{\bullet,d+1}$. If $\eta'\in K_{A/B}$, then $\Psi_\eta(\eta')$ is invertible and $t_{\eta'}y=\Psi_\eta(\eta')^{-1}t_\eta y$ for $y\in \mathrm{Gr}^{\bullet,d+1}$.
\end{enumerate}
\end{proposition}

\begin{proof}
Since $\eta^2*$ maps $\mathrm{Gr}^{\bullet,d-1}$ to $\mathrm{Gr}^{\bullet,d+3}=0$, we have $\mathrm{Prim}^{\bullet,d-1}_\eta=\mathrm{Gr}^{\bullet,d-1}$, and Theorem \ref{YAMcb8x1f} gives an isomorphism $\mathrm{Gr}\simeq\mathrm{Gr}^{\bullet,d-1}\otimes V(1)$ of $B\otimes U(\mathfrak{sl}_2)$-modules. In $V(1)$ we have $fv_0=0$, $fv_1=v_0$, $e^2=f^2=0$ and $ef+fe=1$. This gives the first part of (1) and the relations of (2), and the action of $U(\mathfrak{sl}_2)$ factors through $\Lambda_1$. An operator of bidegree $(-1,-2)$ vanishes on $\mathrm{Gr}^{\bullet,d-1}$, and it is determined on $\mathrm{Gr}^{\bullet,d+1}=\eta*\mathrm{Gr}^{\bullet,d-1}$ by the condition $t\circ(\eta*)=\mathrm{id}$, which gives uniqueness. For (3), the element $\eta'*x$ lies in $\mathrm{Gr}^{\bullet,d+1}$, on which $\eta*\circ t_\eta$ is the identity. Hence $\eta'*x=\eta*t_\eta\eta'*x=\eta*\Psi_\eta(\eta')x$. The operator $\eta'*$ maps $\mathrm{Gr}^{\bullet,d+1}$ to $\mathrm{Gr}^{\bullet,d+3}=0$. If $\eta'\in K_{A/B}$, then $\Psi_\eta(\eta')$ is the composition of the isomorphisms $\eta'*\colon \mathrm{Gr}^{\bullet,d-1}\to\mathrm{Gr}^{\bullet,d+1}$ and $t_\eta\colon\mathrm{Gr}^{\bullet,d+1}\to\mathrm{Gr}^{\bullet,d-1}$. For $y\in\mathrm{Gr}^{\bullet,d+1}$, the element $t_{\eta'}y$ is the unique $x$ with $\eta'*x=y$, that is, with $\eta*\Psi_\eta(\eta')x=y$, so $x=\Psi_\eta(\eta')^{-1}t_\eta y$.
\end{proof}

In the situation of Proposition \ref{YAMck2w7s}, the operators $t_\eta$ for different $\eta$ are proportional if and only if all the endomorphisms $\Psi_\eta(\eta')$ with $\eta'\in K_{A/B}$ are scalars. This fails in general. For instance, in \cite[Example 2.6]{AHL} the module $M$ has degree $1$, and we may take $B=\mathbb{R}$, so that $\mathrm{Gr}^{k,2k}=M^k$ and $\mathrm{Gr}$ has amplitude one. Writing $T_\eta$ for the symmetric $4\times4$ matrix of $\eta\colon M^0\to M^1$, we get $\Psi_\eta(\eta')=T_\eta^{-1}T_{\eta'}$. Let $\eta$ and $\eta'$ be the elements of $A^1$ with $X=I_2$ and $X=\operatorname{diag}(1,2)$ respectively, both with vanishing coefficient of $Y$. They lie in $K_A$, and $\Psi_\eta(\eta')=\operatorname{diag}(1,2,1,2)$ is not a scalar. In Subsection \ref{YAMct5h9m} we meet a geometric situation in which all $\Psi_\eta(\eta')$ are scalars and a single operator of degree $-1$ induces all the $t_\eta$ up to positive scalars.

\subsection{Ore-type operators and the perverse filtration}\label{YAMcr7d2k}

In this subsection, we characterize the linear operators on $M$ of degree $p$ which shift the perverse filtration by $2p$, in terms of a twisted commutator with an element of $K_B$. This extends \cite[Lemma 4.1]{AHL} to operators which are not multiplications by elements of $A$. We then show that an operator of negative degree which commutes with an element of $K_{A/B}$ induces zero on $\mathrm{Gr}$, and that an Ore relation forces the induced operator to be a multiple of $t_\eta$ in amplitude one.

A linear operator $u$ on $M$ has degree $p\in\mathbb{Z}$ if $u(M^k)\subseteq M^{k+p}$ for all $k$. We allow $p<0$. For $\ell\in K_B$, $c\geq 0$ and $e\in\mathbb{Z}$, let $Z^e_c(\ell)$ be the kernel of $\ell^e\colon M^c\to M^{c+e}$ if $e\geq 1$, and $Z^e_c(\ell)=0$ if $e\leq 0$. Then \eqref{YAMwpo2dr} reads
\begin{align*}
P_j\cap M^k=\sum_{c=0}^{k}\ell^{k-c}Z_c^{j-2c+1}(\ell).
\end{align*}
Indeed, for $m\in M^c$ the element $\ell^{k-c}m$ lies in the kernel of $\ell^{j-c+1-k}$ if and only if $\ell^{j-2c+1}m=0$, as in the proof of \cite[Lemma 4.1]{AHL}. When $j-c+1-k\leq 0$ the corresponding term of \eqref{YAMwpo2dr} is zero by convention, and so is $\ell^{k-c}Z_c^{j-2c+1}(\ell)$, because either $j-2c+1\leq 0$ or $\ell^{k-c}m=\ell^{k+c-j-1}\ell^{j-2c+1}m$. In particular $Z_c^{j-2c+1}(\ell)\subseteq P_j$.

\begin{proposition}\label{YAMcm6j3e}
Let $u$ be a linear operator on $M$ of degree $p$, and let $\ell,\ell'\in K_B$. The following conditions are equivalent.
\begin{enumerate}[label=(\arabic*)]
\item $uP_j\subseteq P_{j+2p}$ for all $j$.
\item $(u\ell-\ell'u)P_j\subseteq P_{j+2p}$ for all $j$.
\end{enumerate}
In particular, $uP_j\subseteq P_{j+2p}$ for all $j$ if $u\ell=\ell'u$.
\end{proposition}

\begin{proof}
Since $\ell$ and $\ell'$ preserve each $P_j$ by \cite[Corollary 4.3]{AHL}, (1) implies (2). Assume (2) and set $w=u\ell-\ell'u$. An induction on $n$ gives
\begin{align*}
u\ell^n=\ell'^nu+\sum_{a+b=n-1}\ell'^aw\ell^b,
\end{align*}
and each operator $\ell'^aw\ell^b$ maps $P_j$ into $P_{j+2p}$. Let $m\in Z^e_c(\ell)$ with $e=j-2c+1\geq 1$. By the displayed formula for $P_j\cap M^k$, it suffices to show that $u\ell^{k-c}m\in P_{j+2p}$. As $m\in P_j$, the formula for $u\ell^{k-c}$ reduces this to $um\in P_{j+2p}$. If $c+p<0$, then $um=0$. Suppose that $um\notin P_{j+2p}$, and let $j''>j+2p$ be minimal with $um\in P_{j''}$. The class of $um$ in $\mathrm{Gr}^{c+p,j''}$ is nonzero. On the other hand,
\begin{align*}
\ell'^e um=u\ell^em-\sum_{a+b=e-1}\ell'^aw\ell^bm=-\sum_{a+b=e-1}\ell'^aw\ell^bm\in P_{j+2p}\subseteq P_{j''-1},
\end{align*}
so $\ell'^e$ annihilates this class. Since $j''-2(c+p)\geq j-2c+1=e\geq 1$, \cite[Corollary 4.4]{AHL} shows that $\ell'^{j''-2(c+p)}\colon\mathrm{Gr}^{c+p,j''}\to\mathrm{Gr}^{j''-c-p,j''}$ is an isomorphism. Its factor $\ell'^e$ is therefore injective on $\mathrm{Gr}^{c+p,j''}$, a contradiction.
\end{proof}

For $u=a\in A^p$ and $\ell'=\ell$, Proposition \ref{YAMcm6j3e} recovers \cite[Lemma 4.1]{AHL}. Condition (2) only involves one pair $(\ell,\ell')$. This is the form in which we use Ore-type relations. If $u\ell=\sigma(\ell)u+\delta_\ell$ for some $\ell\in K_B$ with $\sigma(\ell)\in K_B$, and if the operator $\delta_\ell$ of degree $p+1$ maps $P_j$ into $P_{j+2p}$ for all $j$, then $u$ shifts the perverse filtration by $2p$. This asks more of $\delta_\ell$ than of a general element of $A^{p+1}$, which shifts the perverse filtration by $2p+2$.

An operator $u$ of degree $p$ with $uP_j\subseteq P_{j+2p}$ for all $j$ induces an operator $\bar u$ on $\mathrm{Gr}$ of bidegree $(p,2p)$.

\begin{proposition}\label{YAMcs8c2y}
Let $u$ be a linear operator on $M$ of degree $p<0$ with $uP_j\subseteq P_{j+2p}$ for all $j$, and suppose that $u\eta=\eta u$ on $M$ for some $\eta\in K_{A/B}$. Then $\bar u=0$, that is, $uP_j\subseteq P_{j+2p-1}$ for all $j$.
\end{proposition}

\begin{proof}
The operators $u\eta$ and $\eta u$ have degree $p+1$ and shift the perverse filtration by $2p+2$, so the identity $u\eta=\eta u$ induces $\bar u\circ(\eta*)=(\eta*)\circ\bar u$ on $\mathrm{Gr}$. Moreover $[h,\bar u]=2p\,\bar u$, since $\bar u$ has bidegree $(p,2p)$. For the adjoint action of the triple $(\eta*,h,f_\eta)$ of Theorem \ref{YAMcb8x1f}, the algebra $\operatorname{End}(\mathrm{Gr})$ is a finite-dimensional $\mathfrak{sl}_2$-module, and $\bar u$ is a weight vector of negative weight $2p$ annihilated by $\eta*$. Hence $\bar u=0$.
\end{proof}

So an operator of negative degree which induces a nonzero operator on $\mathrm{Gr}$ cannot commute with any element of $K_{A/B}$. In Subsection \ref{YAMct5h9m}, the Demazure operator $\partial_s$ has degree $-1$ and satisfies $\partial_s\eta=s(\eta)\partial_s+\langle\eta,\alpha_s^\vee\rangle$ instead.

\begin{proposition}\label{YAMcy5t1q}
Suppose that $\mathrm{Gr}$ has amplitude one. Let $u$ be a $B$-linear operator on $M$ of degree $-1$, and suppose that there are $\eta\in K_{A/B}$, a linear operator $v$ on $M$ of degree $0$ and a scalar $c\in\mathbb{R}$ with $u\eta=vu+c$ on $M$. Then $uP_j\subseteq P_{j-2}$ for all $j$, and the induced operator satisfies $\bar u=c\,t_\eta$.
\end{proposition}

\begin{proof}
The first claim is Proposition \ref{YAMcm6j3e} with $\ell=\ell'$. Since $\mathrm{Gr}$ has amplitude one, $P_{d-3}=0$. For $x\in P_{d-1}$ we get $ux\in P_{d-3}=0$, hence $u\eta x=vux+cx=cx$. Passing to $\mathrm{Gr}$, this says $\bar u(\eta*y)=cy$ for $y\in\mathrm{Gr}^{\bullet,d-1}$. If $c\neq 0$, the operator $c^{-1}\bar u$ has bidegree $(-1,-2)$ and is a left inverse of $\eta*$ on $\mathrm{Gr}^{\bullet,d-1}$, so it equals $t_\eta$ by Proposition \ref{YAMck2w7s}. If $c=0$, then $\bar u$ vanishes on $\eta*\mathrm{Gr}^{\bullet,d-1}=\mathrm{Gr}^{\bullet,d+1}$ and on $\mathrm{Gr}^{\bullet,d-1}$.
\end{proof}

The amplitude hypothesis cannot be dropped, as the following example shows.

\begin{example}\label{YAMcz2r8h}
Let $A=M=\mathbb{R}[\eta]/(\eta^4)$, with $Q(x_1,x_2)$ the coefficient of $\eta^3$ in $x_1x_2$, $K_A=\mathbb{R}_{>0}\eta$ and $B=\mathbb{R}$. Then $(M,Q)$ is the cohomology of $\mathbb{P}^3$, a Lefschetz module of degree $3$, and $\mathrm{Gr}^{k,2k}=M^k$, so that $\mathrm{Gr}=M$ lives in the perverse degrees $0,2,4,6$. Let $\sigma$ be the involution with $\sigma(\eta)=-\eta$, and let $\delta$ be the $\sigma$-derivation of $\mathbb{R}[\eta]$ with $\delta(\eta)=1$. Then $\delta(\eta^k)=\delta(\eta^{k-1})\eta+(-1)^{k-1}\eta^{k-1}$, so that $\delta(\eta^k)=\eta^{k-1}$ for $k$ odd and $\delta(\eta^k)=0$ for $k$ even. In particular $\delta(\eta^4)=0$, so $\delta$ descends to $A$, and a direct check on the basis gives $\sigma\delta=\delta$, $\delta\sigma=-\delta$ and $Q(\delta x_1,x_2)=Q(x_1,\delta x_2)$. The operator $u=\delta$ is $B$-linear of degree $-1$ and satisfies $u\eta=\sigma(\eta)u+1$. In the basis $v_i=\eta^i$ of $\mathrm{Gr}\simeq V(3)$ we have
\begin{align*}
f_\eta v_1=3v_0,\quad f_\eta v_2=4v_1,\quad f_\eta v_3=3v_2,\qquad \bar uv_1=v_0,\quad \bar uv_2=0,\quad \bar uv_3=v_2.
\end{align*}
So $\bar u$ is not a multiple of $f_\eta$.
\end{example}

\subsection{Demazure operators on the coinvariant algebra}\label{YAMct5h9m}

In this subsection, we show that the Demazure operator of a simple reflection realizes the relative lowering operator for the coinvariant algebra of a finite Coxeter group, over the subalgebra generated by the corresponding facet of the dominant cone. The Demazure operator and the multiplications generate a rank one nil Hecke ring, isomorphic to an Ore extension modulo the central element $t^2$.

Let $W$ be a finite Coxeter group with set of simple reflections $S$, acting on its reflection representation $V$, a real vector space of dimension $|S|$. For $r\in S$, let $\alpha_r\in V$ be the simple root and $\alpha_r^\vee\in V^*$ the simple coroot, so that $r(\lambda)=\lambda-\langle\lambda,\alpha_r^\vee\rangle\alpha_r$, $\langle\alpha_r,\alpha_r^\vee\rangle=2$ and $\langle\alpha_{r'},\alpha_r^\vee\rangle=-2\cos(\pi/m_{rr'})$ for $r\neq r'$ in $S$, where $m_{rr'}$ is the order of $rr'$. The simple roots form a basis of $V$ and the simple coroots a basis of $V^*$. Let $(\omega_r)_{r\in S}$ be the basis of $V$ dual to the simple coroots. For a Weyl group, we may take $V$ to be the real span of the weight lattice, and the $\omega_r$ are the fundamental weights. Let $R=\operatorname{Sym}(V)$, graded with $V$ in degree one, let $R^W_+$ be the space of $W$-invariants of positive degree, and let $M=R/RR^W_+$ be the coinvariant algebra. Let $d$ be the number of reflections of $W$, which is the length of the longest element $w_0$, and let
\begin{align*}
K_W=\{\lambda\in V:\langle\lambda,\alpha_r^\vee\rangle>0\text{ for all }r\in S\}
\end{align*}
be the open dominant cone. Since the coroots span $V^*$, we have $V^W=0$, so $R^W$ has no element of degree one and $M^1=V$.

We regard $M$ as a module over $A=M$, and let $Q(x_1,x_2)=\int x_1x_2$, where $\int\colon M^d\to\mathbb{R}$ is the linear isomorphism normalized by $\int\rho^d>0$ for some $\rho\in K_W$. Then $(M,Q)$ is a Lefschetz module of degree $d$ over $(M,K_W)$. Indeed, by \cite[Introduction]{EW14}, the module $\overline{B_{w_0}}=B_{w_0}\otimes_R\mathbb{R}$ is the coinvariant algebra, regraded with $V$ in degree two and symmetrically about zero. The reflection representation of a finite Coxeter group is reflection faithful by \cite[Proposition 2.1]{Soe07}. For a Weyl group, the realization given by the Cartan matrix differs from the one of \cite{Soe07} by a positive rescaling of the roots and coroots, which changes neither the representation nor the cone $K_W$. So \cite[Theorems 1.3 and 1.4]{EW14} apply to $x=w_0$ and to every $\rho\in K_W$. The intersection form of \cite{EW14} on $\overline{B_{w_0}}$ is $M$-invariant and satisfies the degree orthogonality relations. Every such form is $(x_1,x_2)\mapsto\phi(x_1x_2)$ for a linear form $\phi$ on $M^d$, so it is a positive multiple of $Q$ by the normalization of \cite[Introduction]{EW14}. Under the regrading, the primitive space $P^{-i}_\rho$ of \cite{EW14} with $i=d-2k$ is the primitive subspace of $M^k$, and the sign $(-1)^{(-d+i)/2}$ of \cite[Theorem 1.4]{EW14} is $(-1)^k$, as in the Hodge--Riemann relations of \cite{AHL}. For a Weyl group, $M$ is the real cohomology of the flag variety with doubled degrees \cite{BGG73}, and the Lefschetz property also follows from K\"ahler geometry.

Fix $s\in S$, write $\alpha=\alpha_s$, and set $c_\lambda=\langle\lambda,\alpha^\vee\rangle$ for $\lambda\in V$. Let
\begin{align*}
F_s=\{\lambda\in\overline{K_W}:c_\lambda=0\}=\Bigl\{\sum_{r\neq s}a_r\omega_r:a_r\geq 0\Bigr\}
\end{align*}
be the facet of the closed dominant cone opposite to $\omega_s$, and let $B$ be the subalgebra of $M$ generated by $F_s$.

For $f\in R$, the polynomial $f-s(f)$ is divisible by $\alpha$, since $V=V^s\oplus\mathbb{R}\alpha$ and $s$ acts on $R=\operatorname{Sym}(V^s)[\alpha]$ by $\alpha\mapsto-\alpha$. The Demazure operator \cite{BGG73,Dem74} is $\partial_s(f)=(f-s(f))/\alpha$. It has the following properties.
\begin{enumerate}[label=(D\arabic*)]
\item $\partial_s(fg)=\partial_s(f)g+s(f)\partial_s(g)$, since $fg-s(f)s(g)=(f-s(f))g+s(f)(g-s(g))$.
\item $\partial_s(\lambda)=c_\lambda$ for $\lambda\in V$, since $\lambda-s(\lambda)=c_\lambda\alpha$.
\item $\ker\partial_s=R^s$ and $\partial_s(R)\subseteq R^s$. Indeed, $R$ is a domain, and $s(\partial_sf)=(s(f)-f)/s(\alpha)=\partial_sf$. Consequently $s\partial_s=\partial_s$, $\partial_ss=-\partial_s$ and $\partial_s^2=0$.
\item $\partial_s$ is $R^s$-linear by (D1) and (D3). It preserves $RR^W_+$, since $R^W_+\subseteq R^s$, and $s=1-\alpha\partial_s$.
\end{enumerate}
So $\partial_s$ is a left $s$-derivation of $R$, and $s$ and $\partial_s$ descend to $M$, where (D1), (D2), (D4) and the identities $s\partial_s=\partial_s$, $\partial_ss=-\partial_s$ and $\partial_s^2=0$ of (D3) continue to hold, except that $M$ is not a domain. In particular the Ore extension $M[t;s,\partial_s]$ is defined, and it is $\mathbb{Z}$-graded with $t$ of degree $-1$ (Subsection \ref{YAMzkw95r}), since $s$ preserves degrees and $\partial_s$ lowers them by one, and $\partial_s\circ L_a=L_{s(a)}\circ\partial_s+L_{\partial_s(a)}$ for the multiplication operators $L_a$ on $M$.

\begin{proposition}\label{YAMca7m3d}
In this setting, the following hold.
\begin{enumerate}[label=(\arabic*)]
\item The algebra $B$ is the image of $R^s$ in $M$. For every $x\in V$ with $c_x\neq 0$, we have $M=B\oplus xB$, multiplication by $x$ is injective on $B$, $B^k=0$ for $k\geq d$ and $B^{d-1}\neq 0$.
\item $K_B=\{\sum_{r\neq s}a_r\omega_r:a_r>0\}$ and $K_{A/B}=\{\eta\in V:c_\eta>0\}$.
\item $P_j=0$ for $j<d-1$, $P_{d-1}=P_d=B$, and $P_j=M$ for $j\geq d+1$. Thus $\mathrm{Gr}$ has amplitude one, with $\mathrm{Gr}^{\bullet,d-1}=B$ and $\mathrm{Gr}^{\bullet,d+1}=M/B$.
\item On $M$, the operator $\partial_s$ is $B$-linear of degree $-1$, and $\ker\partial_s=\partial_s(M)=B$.
\item The element $t^2$ is central in $M[t;s,\partial_s]$, and $a+bt\mapsto L_a+L_b\circ\partial_s$ induces an isomorphism from $M[t;s,\partial_s]/(t^2)$ onto the subalgebra $\Lambda_s$ of $\operatorname{End}_{\mathbb{R}}(M)$ generated by the operators $L_a$ and $\partial_s$. The algebra $\Lambda_s$ contains $s=1-L_\alpha\partial_s$.
\end{enumerate}
\end{proposition}

\begin{proof}
The space $V^s=\ker\alpha^\vee$ is spanned by the $\omega_r$ with $r\neq s$, and $R^s=\operatorname{Sym}(V^s)[\alpha^2]$, since $s$ fixes $V^s$ and acts on $\alpha$ by $-1$. Let $\kappa\in(\operatorname{Sym}^2V)^W$ be a $W$-invariant positive definite quadratic form on $V^*$. Write $\kappa=\kappa_0+2\alpha\mu+c\alpha^2$ with $\kappa_0\in\operatorname{Sym}^2V^s$ and $\mu\in V^s$. Invariance under $s$ gives $\mu=0$, and evaluating $\kappa$ on a nonzero element of $V^*$ vanishing on $V^s$ gives $c>0$. Since $\kappa$ vanishes in $M$, the image of $\alpha^2$ in $M$ equals that of $-\kappa_0/c$. Hence the image of $R^s$ is generated by $V^s$, which is the span of $F_s$, so it equals $B$.

Let $x\in V$ with $c_x\neq 0$. For $f\in R$, the element $f-c_x^{-1}x\partial_s(f)$ lies in $\ker\partial_s=R^s$ by (D1)--(D3), and $\partial_s(f)\in R^s$. If $g+xg'=0$ with $g,g'\in R^s$, applying $\partial_s$ gives $c_xg'=0$. Hence $R=R^s\oplus xR^s$. With $I_s=R^sR^W_+$, we get $RR^W_+=I_s\oplus xI_s$, because $R^W_+\subseteq R^s$. It follows that $R^s\cap RR^W_+=I_s$ and $M=R^s/I_s\oplus x(R^s/I_s)$, with $R^s/I_s\simeq B$ and multiplication by $x$ injective on $R^s/I_s$. Since $M^{d+1}=0$, we get $xB^d=0$, hence $B^d=0$ and $B^k=0$ for $k\geq d$. Since $M^d=B^d\oplus xB^{d-1}$ is nonzero, $B^{d-1}\neq 0$. This proves (1).

By definition, $K_B$ is the interior of $\overline{K_W}\cap B^1=F_s$ in $B^1=V^s$, which gives the first part of (2). An element $\eta$ of $K_W+V^s$ satisfies $c_\eta>0$. Conversely, if $c_\eta>0$, then $\eta=\sum_ra_r\omega_r$ with $a_s>0$, and adding an element of $V^s$ makes all coefficients positive. So $K_{A/B}=K_W+V^s=\{c_\eta>0\}$.

A graded $B$-linear endomorphism of degree zero of $B$ is multiplication by an element of $B^0=\mathbb{R}$, so $B$ is indecomposable. By (1), $M=B\oplus\omega_sB$ with $\omega_sB\simeq B[-1]$, and $B^0\neq 0$, $B^{d-1}\neq 0$ and $B^k=0$ for $k\geq d$. This is a decomposition of the form \eqref{YAMfj4hbi} with a single indecomposable module $B$, whose top degree is $d-1$, occurring once with each of the shifts $k=0$ and $k=1$. Now (3) follows from \eqref{YAMqjlvhk}.

For (4), $\partial_s$ is $B$-linear by (D4) and (1). For $b,b'\in B$ we have $\partial_s(b+xb')=c_xb'$ by (D1)--(D3), so $\ker\partial_s=B=\partial_s(M)$.

For (5), (D3) gives $t\,s(a)=at+\partial_s(s(a))=at-\partial_s(a)$, hence
\begin{align*}
t^2a=t\bigl(s(a)t+\partial_s(a)\bigr)=\bigl(at-\partial_s(a)\bigr)t+s(\partial_s(a))t+\partial_s^2(a)=at^2.
\end{align*}
The map $M[t;s,\partial_s]\to\operatorname{End}_{\mathbb{R}}(M)$ with $a\mapsto L_a$ and $t\mapsto\partial_s$ is a ring homomorphism by the universal property of Ore extensions, and its image is $\Lambda_s$. It kills $t^2$, and since $t^2$ is central, $(t^2)$ consists of the elements $\sum_{n\geq 2}a_nt^n$. So every element of the quotient is represented by some $a+bt$. If $L_a+L_b\partial_s=0$, evaluating at $1$ gives $a=0$, and evaluating at $\omega_s$ gives $b=0$. Finally $s=1-L_\alpha\partial_s$ by (D4).
\end{proof}

The operators $L_a$ and $\partial_s$ are $B$-linear, and $M$ is a free $B$-module of rank two by part (1) of Proposition \ref{YAMca7m3d}. Since $\dim\Lambda_s=2\dim M=4\dim B$ by part (5), we get $\Lambda_s=\operatorname{End}_B(M)\simeq\operatorname{Mat}_2(B)$.

\begin{theorem}\label{YAMcc6v9j}
In the setting above, let $\bar\partial$ be the operator of bidegree $(-1,-2)$ on $\mathrm{Gr}$ induced by $\partial_s$.
\begin{enumerate}[label=(\arabic*)]
\item For every $a\in M$, we have $\bar\partial\circ(a*)=(s(a)*)\circ\bar\partial+(\partial_s(a))*$ on $\mathrm{Gr}$. In particular, $\bar\partial(\eta*y)=c_\eta y$ for all $\eta\in V$ and $y\in\mathrm{Gr}^{\bullet,d-1}$.
\item For every $\eta\in K_{A/B}$, we have $c_\eta>0$ and $\bar\partial=c_\eta\,t_\eta=c_\eta f_\eta$. In other words, $(\eta*,h,c_\eta^{-1}\bar\partial)$ is the relative $\mathfrak{sl}_2$-triple of Theorem \ref{YAMcb8x1f}. The reflection $s$ induces the operator $-h$ on $\mathrm{Gr}$.
\item The operators $a*$ for $a\in M$ and $\bar\partial$ make $\mathrm{Gr}$ a graded module over $M[t;s,\partial_s]/(t^2)$, commuting with the action of $B$. This action factors through the surjective homomorphism $M[t;s,\partial_s]/(t^2)\to\Lambda_1$ which sends $\lambda\in V$ to $c_\lambda\varepsilon$, kills $M^{\geq 2}$ and sends $t$ to $t$. As a $B\otimes\Lambda_1$-module, $\mathrm{Gr}\simeq B\otimes\mathbb{R}^2$.
\item Let $\eta\in K_{A/B}$. The decomposition $M=P_{d-1}\oplus M'$ constructed in the proof of \cite[Proposition 6.6]{AHL} is $M=B\oplus s(\eta)B$, and the corresponding projection onto $B$ is $c_\eta^{-1}\partial_s\circ L_\eta$.
\item Let $\int_B\colon B^{d-1}\to\mathbb{R}$ be defined by $\int_B\partial_s(m)=\int m$ for $m\in M^d$, and let $Q_B(b_1,b_2)=\int_Bb_1b_2$. Then $Q(xb_1,b_2)=c_xQ_B(b_1,b_2)$ for all $x\in V$ and $b_1,b_2\in B$. On $\mathrm{Gr}^{\bullet,d-1}=B$, we have $\overline{Q}(y_1,\eta*y_2)=c_\eta Q_B(y_1,y_2)$, and $(B,Q_B)$ is a Lefschetz module of degree $d-1$ over $(B,K_B)$.
\end{enumerate}
\end{theorem}

\begin{proof}
For $a\in M^p$, the operators $\partial_sL_a$, $L_{s(a)}\partial_s$ and $L_{\partial_s(a)}$ map $P_j$ into $P_{j+2p-2}$ by \cite[Lemma 4.1]{AHL} and Proposition \ref{YAMca7m3d}. So the identity $\partial_sL_a=L_{s(a)}\partial_s+L_{\partial_s(a)}$ descends to $\mathrm{Gr}$, which gives the first formula of (1). For $\eta\in V$ and $y\in\mathrm{Gr}^{\bullet,d-1}$, the element $\bar\partial y$ lies in $\mathrm{Gr}^{\bullet,d-3}=0$, and $\partial_s(\eta)=c_\eta$ by (D2).

For (2), $c_\eta>0$ by Proposition \ref{YAMca7m3d}. The operator $\partial_s$ is $B$-linear of degree $-1$ and satisfies $\partial_sL_\eta=L_{s(\eta)}\partial_s+c_\eta$. By Proposition \ref{YAMcy5t1q}, $\bar\partial=c_\eta t_\eta$, and $t_\eta=f_\eta$ by Proposition \ref{YAMck2w7s}. The reflection $s$ is $B$-linear of degree zero, so it induces an operator $\bar s$ of bidegree $(0,0)$, and $\bar s=1-(\alpha*)\bar\partial$ by (D4). Since $\bar\partial$ vanishes on $\mathrm{Gr}^{\bullet,d-1}$, we get $\bar s=1$ there. Since $c_\alpha=2$, the element $\alpha$ lies in $K_{A/B}$, so every $y\in\mathrm{Gr}^{\bullet,d+1}$ is of the form $\alpha*x$ with $x\in\mathrm{Gr}^{\bullet,d-1}$, and $\bar s y=y-\alpha*(2x)=-y$. As $h=-1$ on $\mathrm{Gr}^{\bullet,d-1}$ and $h=1$ on $\mathrm{Gr}^{\bullet,d+1}$, we get $\bar s=-h$.

For (3), the relation in (1) and $\bar\partial^2=0$ give an action of $M[t;s,\partial_s]/(t^2)$ by the universal property of Ore extensions. It commutes with $B$ since $\partial_s$ is $B$-linear. The operators $a*$ with $a\in M^{\geq 2}$ vanish on $\mathrm{Gr}$, since they raise perverse degrees by at least $4$. The operators $b*$ with $b\in V^s=B^1$ vanish on $\mathrm{Gr}$, since $bP_j\subseteq P_j$. Hence $\lambda*=c_\lambda\,\omega_s*$ for $\lambda\in V$. Let $\pi\colon M\to\mathbb{R}[\varepsilon]/(\varepsilon^2)$ be the algebra homomorphism which is the identity in degree zero, sends $\lambda\in V$ to $c_\lambda\varepsilon$ and kills $M^{\geq 2}$. Then $\pi(s(a))=\sigma(\pi(a))$ since $c_{s(\lambda)}=-c_\lambda$. Moreover $\pi(\partial_s(a))=\delta(\pi(a))$, since both sides vanish for $a\in M^0\oplus M^{\geq3}$, they agree on $M^1$ by (D2), and for $a\in M^2$ the element $\partial_s(a)$ lies in $B^1=V^s$, where $c$ vanishes. By the universal property, $\pi$ and $t\mapsto t$ define a surjective homomorphism $M[t;s,\partial_s]/(t^2)\to\Lambda_1$, and the action on $\mathrm{Gr}$ is the pullback of the action of $\Lambda_1$ given by Proposition \ref{YAMck2w7s} for $\eta=\omega_s$, where $t_{\omega_s}=\bar\partial$ by (2).

For (4), we follow the proof of \cite[Proposition 6.6]{AHL}. Since $\mathrm{Gr}^{\bullet,j}=\mathrm{Gr}^{\bullet,2d-j}=0$ for $j<d-1$, the first $d-1$ steps do not change $M$. In the step $j=d-1$, the splitting of $P_{d-1}\hookrightarrow M$ sends $m$ to $(\eta*)^{-1}$ applied to the class of $\eta m$ in $\mathrm{Gr}^{\bullet,d+1}=M/B$. By (1) and (2), this is $c_\eta^{-1}\partial_s(\eta m)$, because $\partial_s$ kills $B$ and $\partial_s(\eta b)=c_\eta b$ for $b\in B$. Since $\mathrm{Gr}^{\bullet,d}=0$, the complement $M'$ is the kernel of $c_\eta^{-1}\partial_s\circ L_\eta$, and the remaining steps do not change it. The element $\eta s(\eta)$ is $s$-invariant, so it lies in $B$ by Proposition \ref{YAMca7m3d}, and $\partial_s(\eta s(\eta)b)=0$ for $b\in B$. Hence $s(\eta)B\subseteq M'$. Since $c_{s(\eta)}=-c_\eta\neq 0$, Proposition \ref{YAMca7m3d} shows that $s(\eta)B\simeq B[-1]$, which has the same dimension as $M/B\simeq M'$. So $M'=s(\eta)B$.

For (5), $\partial_s\colon M^d\to B^{d-1}$ is injective because $\ker\partial_s\cap M^d=B^d=0$, and both spaces are one-dimensional, so $\int_B$ is well defined. For $x\in V$ and $b_1,b_2\in B$, we get $Q(xb_1,b_2)=\int xb_1b_2=\int_B\partial_s(xb_1b_2)=c_x\int_Bb_1b_2$ by (D1) and (D2). The form $\overline{Q}$ pairs $\mathrm{Gr}^{i,d-1}$ with $\mathrm{Gr}^{d-i,d+1}$ through lifts to $M$, so $\overline{Q}(y_1,\eta*y_2)=Q(y_1,\eta y_2)=c_\eta Q_B(y_1,y_2)$. Since $\eta^2*$ vanishes on $\mathrm{Gr}^{\bullet,d-1}$, we have $\mathrm{Prim}^{\bullet,d-1}_\eta=\mathrm{Gr}^{\bullet,d-1}=B$. By \cite[Corollary 1.10]{AHL}, $(B,c_\eta Q_B)$ is a Lefschetz module of degree $d-1$ over $(B,K_B)$, and $c_\eta>0$.
\end{proof}

\begin{proof}[\normalfont\bfseries Proof of Theorem \ref{YAMintroE}]
The coinvariant algebra is a Lefschetz module over itself for the open dominant cone by the discussion at the beginning of Subsection \ref{YAMct5h9m}, and the operator $f_\eta$ is the one of Theorem \ref{YAMcb8x1f}. The operator $\partial_s$ is $B$-linear by Proposition \ref{YAMca7m3d}(4), so it shifts the perverse filtration by $-2$ by Proposition \ref{YAMcm6j3e}. It induces $c_\eta f_\eta$ on $\mathrm{Gr}$ by Theorem \ref{YAMcc6v9j}(2), and $c_\eta=\langle\eta,\alpha_s^\vee\rangle$. The last assertion is Proposition \ref{YAMca7m3d}(5).
\end{proof}

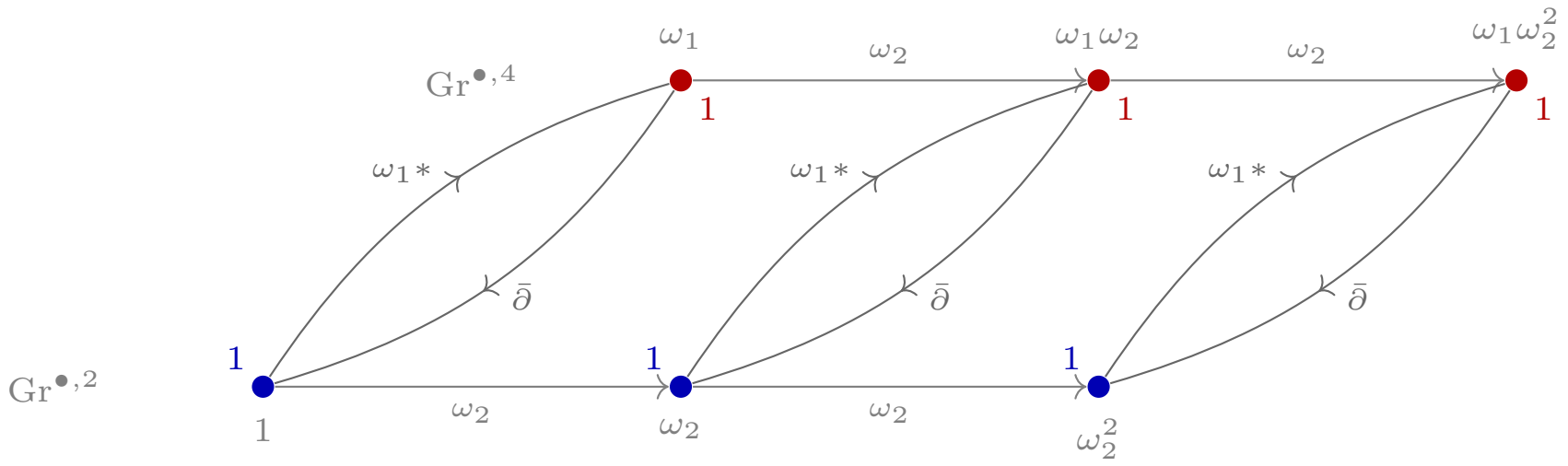
\begin{figure}[ht]
\centering
\begin{tikzpicture}[x=3cm,y=2.2cm,
  v/.style={circle,fill,inner sep=1.6pt},
  lab/.style={font=\scriptsize},
  nm/.style={font=\scriptsize,text=gray},
  mid/.style={decoration={markings,mark=at position 0.55 with {\arrow{>}}},postaction={decorate}}]
\colorlet{cB}{blue!70!black}\colorlet{cT}{red!70!black}
\foreach \k/\n in {0/1,1/\omega_2,2/\omega_2^2}{
  \node[v,cB] (b\k) at (\k,0) {};
  \node[lab,text=cB,above left=0pt] at (b\k) {$1$};
  \node[nm,below=3pt] at (b\k) {$\n$};}
\foreach \k/\n in {0/\omega_1,1/\omega_1\omega_2,2/\omega_1\omega_2^2}{
  \node[v,cT] (t\k) at (\k+1,1) {};
  \node[lab,text=cT,below right=0pt] at (t\k) {$1$};
  \node[nm,above=3pt] at (t\k) {$\n$};}
\draw[->,gray] (b0)--node[below,font=\tiny]{$\omega_2$}(b1); \draw[->,gray] (b1)--node[below,font=\tiny]{$\omega_2$}(b2);
\draw[->,gray] (t0)--node[above,font=\tiny]{$\omega_2$}(t1); \draw[->,gray] (t1)--node[above,font=\tiny]{$\omega_2$}(t2);
\foreach \k in {0,1,2}{
  \draw[gray!80!black,mid] (b\k) to[bend left=20] node[above left=-2pt,font=\tiny]{$\omega_1*$} (t\k);
  \draw[gray!80!black,mid] (t\k) to[bend left=20] node[below right=-2pt,font=\tiny]{$\bar\partial$} (b\k);}
\node[text=gray,font=\scriptsize] at (-0.5,0) {$\mathrm{Gr}^{\bullet,2}$};
\node[text=gray,font=\scriptsize] at (0.5,1) {$\mathrm{Gr}^{\bullet,4}$};
\end{tikzpicture}
\caption{The bigraded module $\mathrm{Gr}=B\oplus(M/B)$ for $W$ of type $A_2$ and $s=s_1$.}
\label{YAMfig4nilh}
\end{figure}

\begin{example}\label{YAMcd3k5n}
Let $W$ be of type $A_2$ with simple reflections $s_1,s_2$, and write $\omega_i=\omega_{s_i}$. Then $d=3$ and
\begin{align*}
M=\mathbb{R}[\omega_1,\omega_2]/(\omega_1^2-\omega_1\omega_2+\omega_2^2,\ \omega_1^2\omega_2-\omega_1\omega_2^2),
\end{align*}
with basis $1$, $\omega_1$, $\omega_2$, $\omega_1\omega_2$, $\omega_2^2$, $\omega_1\omega_2^2$. For $s=s_1$, the algebra $B$ is spanned by $1,\omega_2,\omega_2^2$, and $\omega_2^3=0$. So $B$ is the cohomology of $\mathbb{P}^2$, and $M=B\oplus\omega_1B$. The Demazure operator gives $\partial_{s_1}(\omega_1)=1$, $\partial_{s_1}(\omega_1\omega_2)=\omega_2$ and $\partial_{s_1}(\omega_1\omega_2^2)=\omega_2^2$, and it kills $B$. With $\int\omega_1\omega_2^2=1$, we get $\int_B\omega_2^2=1$. For $\eta=a_1\omega_1+a_2\omega_2$ with $a_1>0$, the relative lowering operator is $a_1^{-1}\bar\partial$, and the distinguished complement of $B$ in Theorem \ref{YAMcc6v9j} is $s_1(\eta)B$ with $s_1(\eta)=-a_1\omega_1+(a_1+a_2)\omega_2$. On $\mathrm{Gr}=B\oplus(M/B)$, the operators $\omega_1*$ and $\bar\partial$ are inverse to each other between the classes of $\omega_2^k$ and $\omega_1\omega_2^k$, since $c_{\omega_1}=1$, and both commute with the action of $\omega_2$ (Figure \ref{YAMfig4nilh}).
\end{example}

\begin{remark}\label{YAMce9s2w}
For a Weyl group, $M$ is the cohomology of the flag variety $G/B_0$ of a simply connected semisimple group $G$ with Borel subgroup $B_0$, the subalgebra $B$ is the image of the cohomology of the partial flag variety $G/P_s$, and $\partial_s$ is the operator of Bernstein, Gelfand and Gelfand, which is given up to sign by pullback after pushforward along the $\mathbb{P}^1$-bundle $G/B_0\to G/P_s$ \cite{BGG73}. In this language, Theorem \ref{YAMcc6v9j} identifies the fiberwise Lefschetz $\mathfrak{sl}_2$ with the operators $\eta*$ and $c_\eta^{-1}\pi^*\pi_*$ up to sign, and part (5) recovers the K\"ahler package of $G/P_s$ from that of $G/B_0$. The operator $\partial_s$ is the same for all $\eta\in K_{A/B}$, which corresponds to the fact that all the endomorphisms $\Psi_\eta(\eta')$ of Proposition \ref{YAMck2w7s} are the scalars $c_{\eta'}/c_\eta$. The operators of multiplication by elements of $R$ and the operators $\partial_r$ for $r\in S$ generate the nil Hecke ring of Kostant and Kumar acting on $R$, which is a free $R$-module with basis indexed by $W$ \cite[Theorem 4.6 and Remark 4.7]{KK86}. Proposition \ref{YAMca7m3d} describes the subring generated by the multiplications and a single operator $\partial_s$, acting on $M$.
\end{remark}

Let $J\subseteq S$ be arbitrary, and let $B_J$ be the subalgebra of $M$ generated by the face $\overline{K_W}\cap\bigcap_{r\in J}\ker\alpha_r^\vee$, which is spanned by the $\omega_{r'}$ with $r'\notin J$. As above, $K_{A/B_J}=\{\eta\in V:c_r(\eta)>0\text{ for }r\in J\}$, where $c_r(\eta)=\langle\eta,\alpha_r^\vee\rangle$. For $r\in J$, the operators $\partial_r$ and $r$ are $B_J$-linear, of degrees $-1$ and $0$, because each $\omega_{r'}$ with $r'\notin J$ is $r$-invariant. By Proposition \ref{YAMcm6j3e}, they induce operators $\bar\partial_r$ and $\bar r$ on $\mathrm{Gr}$ of bidegrees $(-1,-2)$ and $(0,0)$.

\begin{proposition}\label{YAMcf1b6r}
For $\eta\in K_{A/B_J}$, let $F_\eta=\sum_{r\in J}c_r(\eta)^{-1}\bar\partial_r$. Then
\begin{align*}
[\eta*,F_\eta]=-\sum_{r\in J}\bar r.
\end{align*}
Consequently $F_\eta=f_\eta$ if and only if $\sum_{r\in J}\bar r=-h$ on $\mathrm{Gr}$. This holds when $|J|=1$.
\end{proposition}

\begin{proof}
As in the proof of Theorem \ref{YAMcc6v9j}, we have $\bar\partial_r\circ(\eta*)=(r(\eta)*)\circ\bar\partial_r+c_r(\eta)$ and $(\alpha_r*)\circ\bar\partial_r=1-\bar r$ on $\mathrm{Gr}$. Since $\eta-r(\eta)=c_r(\eta)\alpha_r$, we get
\begin{align*}
[\eta*,\bar\partial_r]=c_r(\eta)\,(\alpha_r*)\bar\partial_r-c_r(\eta)=-c_r(\eta)\,\bar r.
\end{align*}
Summing over $r\in J$ gives the formula. Since $F_\eta$ has bidegree $(-1,-2)$, the uniqueness in Theorem \ref{YAMcb8x1f} shows that $F_\eta=f_\eta$ if and only if $[\eta*,F_\eta]=h$. The case $|J|=1$ is Theorem \ref{YAMcc6v9j}.
\end{proof}

\begin{remark}\label{YAMcf8q2m}
We have checked by exact computer calculations that $F_\eta=f_\eta$ for $W$ of type $A_3$ or $B_3$ and $J$ consisting of two commuting simple reflections, by checking the relation $\sum_{r\in J}\bar r=-h$, which does not depend on $\eta$. For $J=S$ in type $A_2$, for $J$ of type $A_2$ in type $A_3$ and for $J$ of type $B_2$ in type $B_3$, the operator $f_\eta$ is not a linear combination of the operators $\bar\partial_r$ with $r\in J$. So Proposition \ref{YAMcf1b6r} does not extend to arbitrary $J$, and the relation $\sum_{r\in J}\bar r=-h$ fails in these cases.
\end{remark}

\subsection{The nil Hecke action}\label{YAMcv3p6z}

In this subsection, we keep the setting of Subsection \ref{YAMct5h9m} and relate the algebras generated by multiplications and Demazure operators to the framework of Section \ref{YAMa3x9qd}. The algebra $\Lambda_s$ carries an anti-involution for which $Q$ is invariant, the algebra generated by all the Demazure operators is the full endomorphism algebra of $M$, and condition (A4) cannot be dropped for operators outside $A$.

\begin{example}\label{YAMcj7e4x}
The Ore extension $M[t;s,\partial_s]$ has a unique anti-involution $\theta$ which is the identity on $M$ and fixes $t$. Indeed, by the universal property applied to the opposite ring, such a $\theta$ exists if and only if $bt=t\,s(b)+\partial_s(b)$ for $b\in M$, and this holds since $t\,s(b)=bt+\partial_s(s(b))=bt-\partial_s(b)$. Since $\theta(t^2)=t^2$, the anti-involution descends to $\Lambda_s\simeq M[t;s,\partial_s]/(t^2)$, and $\theta(s)=-s$. The form $Q$ is $\theta$-invariant. It suffices to check this for the generator $\partial_s$, and Theorem \ref{YAMcc6v9j} gives
\begin{align*}
Q(\partial_sx_1,x_2)=\int\partial_s(x_1)x_2=\int_B\partial_s(\partial_s(x_1)x_2)=\int_B\partial_s(x_1)\partial_s(x_2),
\end{align*}
which is symmetric in $x_1$ and $x_2$. So $M$ lies in $\mathcal{L}^d(\Lambda_s,\{\eta\})$ for every $\eta\in K_W$. Its graded $\Lambda_s$-endomorphisms are the multiplications by elements of $B$. Indeed, an endomorphism commuting with all $L_a$ is $L_b$ with $b$ its value at $1$, and it commutes with $\partial_s$ if and only if $\partial_s(b)=0$, that is, $b\in B$. In degree zero this ring is $\mathbb{R}$, in accordance with Proposition \ref{YAMab2w5n}(1).

Let $\Lambda_W$ be the subalgebra of $\operatorname{End}_{\mathbb{R}}(M)$ generated by the $L_a$ and all $\partial_r$ with $r\in S$. Then $\Lambda_W=\operatorname{End}_{\mathbb{R}}(M)$. Indeed, an element $m\in M$ killed by all $\partial_r$ is fixed by $W$, since $r=1-\alpha_r\partial_r$. The $W$-invariants of $M$ are $M^0$, because $RR^W_+$ is $W$-stable and averaging a lift of an invariant class gives an element of $R^W=\mathbb{R}\oplus R^W_+$ with the same class. Let $U$ be a nonzero $\Lambda_W$-submodule of $M$, and let $u\in U$ be nonzero with homogeneous component $u_k\neq0$ of largest degree $k$. If $k>0$, then $u_k\notin M^0$, so $\partial_ru_k\neq0$ for some $r\in S$, and $\partial_ru\in U$ is nonzero with homogeneous component $\partial_ru_k$ of largest degree $k-1$. By induction on $k$, the submodule $U$ contains a nonzero element of $M^0$, hence $1\in U$ and $U=M$. So $M$ is a simple $\Lambda_W$-module. As above, its $\Lambda_W$-endomorphisms are the $L_b$ with $b$ killed by all $\partial_r$, that is, $b\in\mathbb{R}$. The Jacobson density theorem gives $\Lambda_W=\operatorname{End}_{\mathbb{R}}(M)$. So the full nil Hecke action leaves no room for a decomposition theory.
\end{example}

\begin{remark}\label{YAMcl2n6p}
The conclusions of Theorem \ref{YAMat7n4c} do not extend to graded subalgebras $C$ of $\operatorname{End}_{\mathbb{R}}(M)$ which contain $B$, consist of $B$-linear maps and preserve the perverse filtration, but do not satisfy (A4). Assume $|S|\geq 2$, so that $B^1\neq 0$, and let $C$ be generated by $B$ and either $\partial_s$ or $L_{b_1}\circ\partial_s$ with $0\neq b_1\in B^1$. Both generators are $B$-linear and preserve the perverse filtration, of degrees $-1$ and $0$. A graded $B$-linear endomorphism of $M=B\oplus\omega_sB$ of degree zero has a matrix $\begin{pmatrix}\lambda&b\\0&\mu\end{pmatrix}$ with $\lambda,\mu\in\mathbb{R}$ and $b\in B^1$, where $b$ is the component $\omega_sB\to B$. The generator $\partial_s$, respectively $L_{b_1}\partial_s$, has matrix $\begin{pmatrix}0&1\\0&0\end{pmatrix}$, respectively $\begin{pmatrix}0&b_1\\0&0\end{pmatrix}$. Commuting with it forces $\lambda=\mu$. So the graded endomorphism ring of the $C$-module $M$ in degree zero is $\mathbb{R}\oplus B^1$, with $B^1$ of square zero. It is a local ring, so $M$ is an indecomposable $C$-module, but it is not a division algebra. Here (A3) holds and (A4) fails, and the splitting of Proposition \ref{YAMar5k8e} does not exist. Indeed, both generators shift the perverse filtration by $-2$, so the induced action on $\mathrm{Gr}$ which preserves perverse degrees is zero, while their action on $M$ is not. Hence $M$ and $\mathrm{Gr}$ are not isomorphic as graded $C$-modules.
\end{remark}
\settocdepth{part}

\bibliographystyle{amsplain}
\bibliography{noncommlef}

\end{document}